\documentclass[11pt]{article}
\usepackage{amsmath, amssymb, amsthm}
\usepackage[dvipsnames]{xcolor}
\usepackage[margin=3.5cm]{geometry}
\usepackage[backend=biber,style=alphabetic,citestyle=alphabetic,isbn=false,doi=false,url=false,maxbibnames=10]{biblatex}
\usepackage[colorlinks=true,linkcolor=black,citecolor=magenta,urlcolor=blue]{hyperref}

\newtheorem{thm}{Theorem}[subsection]
\numberwithin{equation}{subsection}
\newtheorem{thmlet}{Theorem}

\newtheorem{corlet}[thmlet]{Corollary}

\newtheorem{definition}[thm]{Definition}
\newtheorem{prop}[thm]{Proposition}
\newtheorem{lemma}[thm]{Lemma}
\newtheorem{cor}[thm]{Corollary}
\newtheoremstyle{customremark}{\topsep}{\topsep}{}{}{\bfseries}{.}{.5em}{}
\theoremstyle{customremark}
\newcommand{\newdiamondtheorem}[2]{\newtheorem{#1_no_diamond}[thm]{#2}\newenvironment{#1}{\begin{#1_no_diamond}}{\hfill$\Diamond$\end{#1_no_diamond}}}
\newdiamondtheorem{rmk}{Remark}
\newdiamondtheorem{example}{Example}
\newdiamondtheorem{convention}{Convention}
\newdiamondtheorem{notation}{Notation}

\usepackage{tikz}
\usepackage{needspace}
\usetikzlibrary{arrows.meta, positioning, calc}
\tikzset{
  node/.style={circle, draw, inner sep=4pt, font=\small},
  arr/.style={-{Stealth[length=6pt]}, thick},
  dot/.style={circle, fill, inner sep=1.1pt}
}
\newcommand{\btree}[5]{%
  \ifnum#4>0\relax
    \begingroup
    \pgfmathsetmacro{\btxl}{#1-#5}%
    \pgfmathsetmacro{\btxr}{#1+#5}%
    \pgfmathsetmacro{\bty}{#2+#3*(0.16+0.06*#4)}%
    \pgfmathsetmacro{\bth}{#5*0.5}%
    \pgfmathtruncatemacro{\btd}{#4-1}%
    \draw (#1,#2) -- (\btxl,\bty) (#1,#2) -- (\btxr,\bty);
    \fill (\btxl,\bty) circle (0.7pt) (\btxr,\bty) circle (0.7pt);
    \edef\btnext{\noexpand\btree{\btxl}{\bty}{#3}{\btd}{\bth}\noexpand\btree{\btxr}{\bty}{#3}{\btd}{\bth}}%
    \btnext
    \endgroup
  \fi}

\definecolor{darkmagenta}{rgb}{0.55, 0.0, 0.55}
\newcommand{\hl}[1] {{\boldmath\textbf{{\color{darkmagenta}#1}}}}
\newcommand{\op}[1]{{\operatorname{#1}}}
\newcommand{\Z}{\mathbb{Z}}
\newcommand{\Gaut}{{\Gamma_\op{ut}}}
\newcommand{\Gatm}{{\Gamma_\op{tm}}}
\newcommand{\Quiv}{\op{Quiv}}
\newcommand{\Gaex}{{\Gamma_\op{ex}}}
\newcommand{\calN}{\mathcal{N}}
\newcommand{\Fib}{\mathrm{Fib}}
\newcommand{\rem}{\mathrm{rem}}
\newcommand{\C}{\mathbb{C}}
\newcommand{\R}{\mathbb{R}}
\newcommand{\CC}{\mathcal{C}}
\newcommand{\calJ}{\mathcal{J}}
\newcommand{\calM}{\mathcal{M}}
\newcommand{\tormod}{\mathcal{T}}
\newcommand{\vecD}{\vec{\Ddiv}}
\DeclareSymbolFont{bbold}{U}{bbold}{m}{n}
\DeclareMathSymbol{\Langle}{\mathopen}{bbold}{`<}
\DeclareMathSymbol{\Rangle}{\mathclose}{bbold}{`>}
\renewcommand{\lll}{\Langle}
\newcommand{\rrr}{\Rangle}
\newcommand{\res}{{\op{res}}}
\newcommand{\resprod}{\mathbin{*_{\res}}}
\newcommand{\frakp}{\mathfrak{p}}
\newcommand{\pp}{\frakp}
\newcommand{\Ddiv}{\mathbf{D}}
\newcommand{\NI}{{\noindent}}
\newcommand{\de}{\delta}
\newcommand{\wt}{\widetilde}
\newcommand{\wh}{\widehat}

\title{Unicuspidal curves and cluster exchange graphs}
\author{Dusa McDuff \and Kyler Siegel\thanks{K.S. is partially supported by NSF grants DMS-2506639 and DMS-2617222, and by a Travel Support for Mathematicians award from the Simons Foundation International (SFI-MPS-TSM-00014331).}}
\date{}

\begin{document}
\maketitle
\begin{abstract}
Sesquicurves are a class of singular rational curves which conjecturally fully determine the stabilized ellipsoid embedding function of any closed symplectic four-manifold.
In this paper we consider the important special subclass of unicurves, and we show that they are naturally classified via cluster algebras.
For a broad class of rational surfaces, including most del Pezzo surfaces, we first show that the possible combinatorial types of unicurves (i.e. cusp type and homology class) coincide in the symplectic and algebraic categories.
We then associate a quiver to each such surface, and we show that these types correspond bijectively to its cluster variables, in such a way that the cluster exchange graph encodes their intersection patterns.
This is a first step in a program to classify the sesquicurves in rational surfaces and then use these to read off the conjectural stabilized ellipsoid embedding function (the subsequent steps are taken up in sequel papers).
\end{abstract}
\tableofcontents

\section{Introduction}\label{sec:intro}

\subsection{Brief summary}\label{sec:intro_summary}

Unicuspidal rational curves of index zero, or unicurves for short, give obstructions to stabilized symplectic embeddings of ellipsoids, and in this paper we study their combinatorial types (i.e. cusp types and homology classes) in rational surfaces.
In the first Hirzebruch surface $F_1$, their classification is already known in a different language, but the resulting description is quite complicated (see Remark~\ref{rmk:intro_F1_history}).
The main point of the present paper is to reformulate this classification in terms of the cluster exchange graph of an associated quiver, and to extend it far beyond $F_1$ in an essentially uniform way.
For a broad class of rational surfaces $X$, including most del Pezzo surfaces,\footnote{Recall that a \hl{del Pezzo surface} is a smooth complex projective surface $X$ whose anticanonical class $-K_X$ is ample, and that its \hl{degree} is $K_X \cdot K_X$. Apart from $\C P^1 \times \C P^1$, which has degree $8$, these are the blowups of $\C P^2$ at $k \leq 8$ points in general position, of degree $9-k$ (see e.g. \cite[Thm.~8.1.15 and Prop.~8.1.25]{dolgachev2012classical}).} we first show in Theorem~\ref{thm:uni_are_wp} that every combinatorial type of a symplectic unicurve in $X$ is realized by an algebraic unicurve.
We then associate to $X$ a quiver $Q_X$, and we show in Theorem~\ref{thm:quiver} that these combinatorial types correspond bijectively to the cluster variables of its cluster algebra, in such a way that a natural graph recording their intersection patterns (which we dub the ``unitype graph'') becomes the cluster exchange graph of $Q_X$.

This paper is the first of three in which we study these curves.
Here we classify the combinatorial types of unicurves, and in the sequels we will study those of sesquicurves, which may have further singularities away from their distinguished cusp, along with the resulting embedding obstructions.
The classification of unicurves turns out to be governed by cluster algebras, and that of sesquicurves by quiver representation theory.

\subsection{Motivation}\label{sec:intro_motivation}\label{sec:intro_curves}\label{sec:intro_embeddings}

For the following, fix a smooth complex projective surface $X$.
Fix coprime integers $p,q \geq 1$.
An (algebraic or symplectic) \hl{$(p,q)$-sesquicurve} in $X$ is a rational (algebraic, or symplectic for a K\"ahler form) curve in $X$ with a $(p,q)$-cusp, lying in a homology class $A \in H_2(X)$ such that $p+q = c_1(A)$ (here $c_1(A) = -K_X \cdot A$ denotes the pairing of $A$ with the first Chern class of $X$).\footnote{This is the index zero condition, which says that such a curve becomes rigid, at least virtually, after imposing a maximal order jet constraint at its cusp, i.e. that the corresponding moduli space has expected dimension zero (see \cite[Rmk.~1.0.3]{sesqui} and the references therein).}
Its \hl{combinatorial type} is the tuple $(p,q;A)$.
We call it a \hl{$(p,q)$-unicurve} if moreover $A \cdot A - pq + 1 = 0$, which by the adjunction formula means that it has no further singularities.\footnote{For convenience we also allow $(p,q) = (1,0)$, which we identify with $(0,1)$. An algebraic $(1,0)$-unicurve is simply an exceptional curve, i.e. a smooth rational curve with $c_1(A) = 1$, and a symplectic $(1,0)$-unicurve is a symplectic exceptional curve, i.e. a symplectically embedded sphere with $c_1(A) = 1$ (see Convention~\ref{conv:one_zero}).}
We refer to \S\ref{sec:sesquicurves} for the precise definitions, in both the algebraic and the symplectic setting.

A unicuspidal rational curve is a rational curve whose only singularity is a single cusp.
Such curves, and rational cuspidal curves more generally, are a classical subject in algebraic geometry and low-dimensional topology (see e.g. \cite{orevkov2002rational,fernandez2006classification,Borod_Living_semigroup,palka2017classification,golla2019symplectic,golla2024rational,devleming2023rational,moe2013rational,borodzik2014topological}).
We use the term unicurve as a shorthand for a $(p,q)$-unicuspidal rational curve of index zero, where index zero refers to the condition $p+q = c_1(A)$.
Among the $(p,q)$-unicuspidal rational curves in $\C P^2$ with $p > q > 1$, classified by Fern\'andez de Bobadilla, Luengo, Melle Hern\'andez and N\'emethi (see \cite[Thm.~1.1]{fernandez2006classification}), the unicurves form a single series given in terms of Fibonacci numbers, which goes back to Miyanishi and Sugie and to Kashiwara (see \cite{Miyanishi-Sugie} and \cite[Cor.~11.4]{kashiwara_hiroko}, and \cite[Thm.~C]{orevkov2002rational} for a different construction).
By contrast, the unicurves in the first Hirzebruch surface $F_1$ already form a much richer set (see \cite[\S6.5]{mcduff2024singular} and Example~\ref{ex:intro_F1} below).

Our main motivation comes from quantitative symplectic geometry.
For a closed connected symplectic four-manifold $M$, the \hl{stabilized ellipsoid embedding function} is
\[
c^{\op{st}}_M(a) := \inf \big\{ \mu \;\big|\; E(\tfrac{1}{\mu},\tfrac{a}{\mu}) \times \C \overset{s}{\hookrightarrow} M \times \C \big\} \quad \text{for } a \geq 1,
\]
where $E(a,b) := \{ \pi|z_1|^2/a + \pi|z_2|^2/b \leq 1 \} \subset \C^2$.\footnote{One can also stabilize by $\C^N$ for any $N \geq 1$. In all examples where these functions have been computed, the answer is the same for every $N \geq 1$ (see e.g. \cite[Thms.~A and~E(a)]{sesqui}), so for simplicity we take $N = 1$ throughout. For $N \geq 2$, \cite[Cor.~2.0.2]{sesqui} proves the bound \eqref{eq:sesqui_bound} below only when $M$ is monotone.}
By \cite[Cor.~2.0.2]{sesqui}, applied after perturbing the remaining singularities into positive double points, every symplectic $(p,q)$-sesquicurve $C$ in $M$ with $p \geq q \geq 1$ gives the lower bound
\begin{equation}\label{eq:sesqui_bound}
c^{\op{st}}_M(p/q) \geq \frac{p}{\op{area}(C)}.
\end{equation}
Since $c^{\op{st}}_M(a)$ is nondecreasing and $c^{\op{st}}_M(a)/a$ is nonincreasing, it follows that we have $c^{\op{st}}_M \geq c^{\op{sesqui}}_M$, where
\begin{equation}\label{eq:csesqui}
c^{\op{sesqui}}_M(a) := \sup_C \frac{\min(p,qa)}{\op{area}(C)} \quad \text{for } a \geq 1,
\end{equation}
and the supremum is over all coprime $p \geq q \geq 1$ and all symplectic $(p,q)$-sesquicurves $C$ in $M$.\footnote{It is an exercise to check that $c^{\op{sesqui}}_M$ is the smallest function $f \colon [1,\infty) \to \R_{\geq 0}$ such that $f(a)$ is nondecreasing, $f(a)/a$ is nonincreasing, and $f(p/q) \geq p/\op{area}(C)$ for every symplectic $(p,q)$-sesquicurve $C$ in $M$ with $p \geq q \geq 1$. If $M$ contains no such curves, e.g. if $M$ is symplectically aspherical, then we put $c^{\op{sesqui}}_M \equiv 0$, and \eqref{eq:sesqui_conj} below posits that $E(a,b) \times \C \overset{s}{\hookrightarrow} M \times \C$ for all $a,b > 0$.}
We conjecture that this lower bound is sharp, i.e. that we have
\begin{equation}\label{eq:sesqui_conj}
c^{\op{st}}_M = c^{\op{sesqui}}_M
\end{equation}
for every closed connected symplectic four-manifold $M$ (cf.~\cite[Theorem/\allowbreak Conjecture~5.6]{siegel_lesmarecottes} for the unimonotone case).\footnote{This conjecture is motivated by Eliashberg's ``holomorphic curves or nothing'' metaprinciple, together with formal considerations based on index and action which suggest that no other pseudoholomorphic curves give stronger obstructions to stabilized ellipsoid embeddings (see \cite[Rmk.~2.0.4]{sesqui} for the unimonotone case). Note that in this paper and its sequels we only study the lower bound $c^{\op{sesqui}}_M$, and proving the conjecture would in addition require constructing the corresponding stabilized ellipsoid embeddings.}

For $M = \C P^2$, the coprime pairs $p > q > 1$ for which there is a $(p,q)$-sesquicurve are determined in \cite[Thm.~B]{sesqui}, where the adjunction formula turns out to be the only obstruction.
Namely, such a curve has degree $d = \tfrac13(p+q)$, and it exists if and only if $d$ is an integer and the algebraic count $\tfrac12(d^2 - pq + 1)$ of its remaining singularities is nonnegative (see Remark~\ref{rmk:adjunction}).
This leads to a computation of $c^{\op{st}}_{\C P^2}$ (see \cite[Thms.~A and~E(a)]{sesqui}).
The other monotone del Pezzo surfaces of degree at least $6$ are treated by the same method (see \cite[Thm.~E(a)]{sesqui}), since for a monotone form the area of $C$ is proportional to $c_1(A) = p+q$, so the bound \eqref{eq:sesqui_bound} depends only on $(p,q)$.
In particular, \eqref{eq:sesqui_conj} holds in these cases.
The situation is much more complicated for a nonmonotone form, for example on $F_1$ or $\C P^1 \times \C P^1$, since curves with the same $(p,q)$ can then have different areas, and hence the bound depends on the full combinatorial type $(p,q;A)$.
One expects to read off these types from a refined scattering diagram of a toric model, with one formal variable for each blown up point as in \cite[\S5.4]{gross2010tropical}, since the exponents of these variables record the class $A$ (cf.~\cite[Rmk.~5.7]{siegel_lesmarecottes}).
For two incoming directions (e.g. $\C P^1 \times \C P^1$) there are results in this direction (see e.g. \cite[Thms.~1.2 and~9.5]{burcroff2025positivity} and \cite[Thm.~1]{grafnitz2023scattering}), but for three or more incoming directions (e.g. $F_1$) we are not aware of an explicit description of which refined coefficients are nonzero.

The same curves also give obstructions to stabilized embeddings into ellipsoids.
For instance, compactifying $E(1,3)$ to the weighted projective space $\mathbb{P}(1,1,3)$ and resolving its singular point gives a manifold symplectomorphic to $F_1$ with a nonmonotone form, in which the classes $L$ and $E$ of a line and of the exceptional curve have areas close to $2$ and $1$ respectively.
Hence a symplectic $(p,q)$-sesquicurve in $F_1$ in the class $dL - mE$ with $p \geq q \geq 1$ gives $c^{\op{st}}_{E(1,3)}(p/q) \geq p/(2d-m)$, where $c^{\op{st}}_{E(1,3)}$ is defined as above with $E(1,3)$ in place of $M$.
For example, the values $c^{\op{st}}_{E(1,3)}(a) = 2a/(a+2)$ at even integers $a \geq 4$ from \cite[Thm.~1.1]{cristofaro2022higher} are exactly the bounds given by the $(a,1)$-unicurves in the classes $\tfrac{a}{2}L - \tfrac{a-2}{2}E$.

We are thus led to the problem of determining which combinatorial types $(p,q;A)$ are realized by symplectic sesquicurves in a given symplectic four-manifold $M$.
In a sequel we will show that, at least for del Pezzo surfaces of degree at least $5$, a tuple $(p,q;A)$ with $p,q \geq 1$ coprime and $c_1(A) = p+q$ is the combinatorial type of a sesquicurve if and only if it pairs nonnegatively with every other combinatorial type of a unicurve, for the resolution pairing defined below.
Thus, at least for these surfaces, the sesquicurves are governed by the unicurves, and we now turn our attention to the latter.

\subsection{Main results}\label{sec:intro_results}

In the following, we take $X$ to be a smooth complex projective surface without smooth rational $(-2)$-curves\footnote{By $(-2)$-curve we mean a curve with self-intersection number $-2$.} which admits a uninodal anticanonical curve $\calN$ (i.e. $\calN$ is irreducible with a single node).

\begin{thmlet}\label{thm:uni_are_wp}
Let $X$ be a smooth complex projective surface without smooth rational $(-2)$-curves which admits a uninodal anticanonical curve.
We have
\begin{equation*}
\left\{\begin{gathered}
\text{combinatorial types of}\\
\text{symplectic unicurves in } X
\end{gathered}\right\}
=
\left\{\begin{gathered}
\text{combinatorial types of}\\
\text{algebraic unicurves in } X
\end{gathered}\right\}.
\end{equation*}
\end{thmlet}
\NI By Lemma~\ref{lem:classification}, a surface $X$ without smooth rational $(-2)$-curves admits a uninodal anticanonical curve $\calN$ if and only if $X$ is either
\begin{itemize}
\item a del Pezzo surface of degree at least $2$, i.e. the blowup of $\C P^2$ at $k \leq 7$ points in general position\footnote{That is, no three of the points lie on a line and no six lie on a conic.} or $\C P^1 \times \C P^1$, or
\item the blowup of $\C P^2$ at $k \geq 8$ distinct smooth points of an irreducible nodal cubic.
\end{itemize}
In particular, this hypothesis holds for every del Pezzo surface except for certain special degree $1$ cases (see Remark~\ref{rmk:special_degree_1}).

\begin{rmk}\label{rmk:intro_known_cases}
Some cases of Theorem~\ref{thm:uni_are_wp} were previously known.
In $\C P^2$, Golla and Starkston showed that every symplectic rational unicuspidal curve with one Puiseux pair is symplectically isotopic to a complex curve (see \cite[Thm.~1.2]{golla2019symplectic}).
In $F_1$, Theorem~\ref{thm:uni_are_wp} for $p > q \geq 1$ is \cite[Thm.~F]{mcduff2024singular}.
\end{rmk}

We refer to the combinatorial type of a sesquicurve as a \hl{sesquitype}, and to that of a unicurve as a \hl{unitype} (these come in algebraic and symplectic flavors).
With this shorthand, Theorem~\ref{thm:uni_are_wp} can be stated more succinctly as
\[
\{\text{symplectic unitypes in } X\} = \{\text{algebraic unitypes in } X\}.
\]

For two (algebraic or symplectic) sesquitypes $T = (p,q;A)$ and $T' = (p',q';A')$, we define their \hl{resolution pairing} by
\[
T \resprod T' := A \cdot A' - \min(pq',\ p'q).
\]
This is the homological intersection number corrected by a term coming from the two cusps (see \S\ref{sec:resolution_pairing} for more details).
We show in Proposition~\ref{prop:pairing_nonneg} that it is nonnegative as long as $T \neq T'$.

Put $\ell := b_2(X) + 1$.\footnote{Equivalently, we have $\ell = 11 - K_X \cdot K_X$, since $b_2(X) + K_X \cdot K_X = 10$ holds for $\C P^2$ and for $\C P^1 \times \C P^1$, and a blowup raises $b_2(X)$ by one and lowers $K_X \cdot K_X$ by one.}
In \S\ref{sec:unitype_graph}, we define the \hl{unitype graph} $\Gaut(X)$ as follows.
\begin{itemize}
\item Its vertices are the sets $\{T_1,\dots,T_\ell\}$, where $T_1,\dots,T_\ell$ are pairwise distinct unitypes\footnote{Here we regard $(p,q;A)$ and $(q,p;A)$ as distinct unitypes if $p \neq q$ and $p,q \geq 1$.} in $X$ such that $T_i \resprod T_j = 0$ for all $i \neq j$.
\item Two vertices are joined by an edge if and only if their corresponding sets differ in exactly one element.
\end{itemize}
\NI Note that by Theorem~\ref{thm:uni_are_wp} we do not need to distinguish between symplectic and algebraic unitypes here.

A quiver $Q$ with $\ell$ vertices gives rise to a cluster algebra $\mathcal{A}(Q)$ and its exchange graph $\Gaex(Q)$.
Roughly speaking, the vertices of $\Gaex(Q)$ are the seeds, each consisting of a quiver (obtained from $Q$ by mutations) and an $\ell$-tuple of cluster variables, which are Laurent polynomials in formal variables $x_1,\dots,x_\ell$.
The edges correspond to seed mutations, which are given by the standard mutation formula for quivers and the so-called exchange relation for the cluster variables (see \S\ref{sec:cluster} for a brief review of the relevant cluster algebra concepts).
The cluster algebra $\mathcal{A}(Q)$ is the subalgebra of $\C(x_1,\dots,x_\ell)$ generated by all of the cluster variables.
The set of cluster variables of a seed is called its cluster, and it determines the seed (see Theorem~\ref{thm:clusters_determine_seeds}).

\begin{thmlet}\label{thm:quiver}
Let $X$ be a smooth complex projective surface without smooth rational $(-2)$-curves which admits a uninodal anticanonical curve.
Then there is a quiver $Q_X$ with $\ell = b_2(X) + 1$ vertices and a bijection between the unitypes in $X$ and the cluster variables of $\mathcal{A}(Q_X)$, which induces an isomorphism between the unitype graph $\Gaut(X)$ and the cluster exchange graph $\Gaex(Q_X)$.
\end{thmlet}

\NI More explicitly, if $T \mapsto x_T$ denotes this bijection, then the isomorphism sends each vertex $\{T_1,\dots,T_\ell\}$ of $\Gaut(X)$ to the seed whose cluster is $\{x_{T_1},\dots,x_{T_\ell}\}$.

By Theorem~\ref{thm:quiver}, $\Gaut(X)$ is a standard object of cluster algebra theory.
For readers unfamiliar with cluster algebras, we note that exchange graphs have been fully computed in some cases.
For instance, Warkentin showed that exactly ten isomorphism classes of exchange graphs arise from quivers with three vertices (see \S\ref{sec:rank3} below), and these include the unitype graphs of $F_1$ and $\C P^1 \times \C P^1$ (see Examples~\ref{ex:intro_F1} and~\ref{ex:intro_P1P1}).
For the quivers $Q_X$ with more than three vertices, i.e. for $b_2(X) \geq 3$, we know of no comparable explicit description of their exchange graphs, although some of the methods of \cite{warkentin} should still be useful.

The quiver $Q_X$ is defined as follows.
The uninodal Looijenga pair $(X,\calN)$ (see \S\ref{sec:corner_blowups}) has a toric model with $\ell$ edge blowups in directions $v_1,\dots,v_\ell \in \Z^2$ (see \S\ref{sec:toric_models}).
Then $Q_X$ has one vertex for each edge blowup, and the signed number of arrows from vertex $i$ to vertex $j$ is $\det(v_i,v_j)$.
The bijection $T \mapsto x_T$ which we construct satisfies $x_{T_i} = x_i$ for all $i$, where $T_i$ is the unitype of the image in $X$ of the exceptional curve of the $i$th edge blowup.
A different toric model of $(X,\calN)$ gives a mutation equivalent quiver, and hence an isomorphic exchange graph (see \S\ref{sec:proof_thm_B}).\footnote{Strictly speaking, the unitypes $T_i$ depend on an ordering of the two branches of $\calN$ at its node, which determines which of $(p,q;A)$ and $(q,p;A)$ is the unitype of a given curve.}

Theorem~\ref{thm:quiver} also computes the graph of symplectic unitypes for any symplectic form on $\C P^1 \times \C P^1$ or on a blowup of $\C P^2$.
To state this, for a closed symplectic four-manifold $(M,\omega)$ let $\Gaut(M,\omega)$ denote the graph defined in the same way as $\Gaut(X)$, with $\ell := b_2(M) + 1$ and with the symplectic unitypes in $(M,\omega)$ in place of the unitypes in $X$.

\begin{corlet}\label{cor:symplectic_B}
Let $(M,\omega)$ be a closed symplectic four-manifold which is diffeomorphic to $\C P^1 \times \C P^1$ or to a blowup of $\C P^2$ at $k \geq 0$ points.
Then we have $\Gaut(M,\omega) \cong \Gaex(Q_X)$, where $X$ is $\C P^1 \times \C P^1$, respectively the blowup of $\C P^2$ at $k$ very general smooth points of an irreducible nodal cubic.
\end{corlet}

\NI We emphasize that here the number $k$ of blowups is arbitrary (in particular $M$ need not be diffeomorphic to a del Pezzo surface), and that $\omega$ can be any symplectic form on $M$, so that the graph does not depend on the sizes of the blowups.
Indeed, any two symplectic forms on such a manifold are deformation equivalent after applying a diffeomorphism (see \cite[Thm.~3.5]{li2008space}), and symplectic unitypes do not change when the symplectic form is deformed (see Proposition~\ref{prop:deformation_invariance}).
By contrast, algebraic unitypes do depend on the positions of the blown up points.
For example, for the blowup of $\C P^2$ at three points the algebraic unitypes are different if the three points are collinear (see Example~\ref{ex:collinear}).

\begin{rmk}\label{rmk:intro_mutation}
The mutation between neighboring vertices of $\Gaut(X)$ is explicit.
According to Lemma~\ref{lem:primitive_relation} and Proposition~\ref{prop:mutation_formula}, given a vertex $\{T_1,\dots,T_\ell\}$ with $T_i = (p_i,q_i;A_i)$ and an index $j$, the classes $A_i$ with $i \neq j$ and $-K_X$ satisfy, up to sign, a unique linear relation
\[
\sum_{i \neq j} b_i A_i = b_0 (-K_X)
\]
whose coefficient vector $(b_0,(b_i)_{i \neq j}) \in \Z^\ell$ is primitive, and we fix the sign by $b_0 \geq 0$, and in case $b_0 = 0$ by
\[
\sum_{i \neq j} b_i p_i > 0.
\]
The mutation in direction $j$ replaces $T_j$ by the unitype $T_j'$ determined by
\[
T_j + T_j' = \sum_{i \neq j} [b_i]_+ \, T_i,
\]
where $[a]_+ := \max(a,0)$, types are added componentwise, and a type with $\{p,q\} = \{0,1\}$ is written as $(1,0;A)$.
\end{rmk}

\subsection{Examples}\label{sec:intro_examples}

We now illustrate Theorems~\ref{thm:uni_are_wp} and~\ref{thm:quiver} in the simplest cases, namely $\C P^2$ and the two del Pezzo surfaces of degree $8$ (to which we return in \S\ref{sec:examples}), for which the quiver $Q_X$ has two or three vertices.

\begin{example}\label{ex:intro_CP2}
For $X = \C P^2$ we have $\ell = 2$, and $Q_X$ is the generalized Kronecker quiver with three arrows.\footnote{Note that reversing all of the arrows of a quiver does not affect its exchange graph (or its cluster algebra for that matter), since this only exchanges the two terms of each exchange relation (see \S\ref{sec:exchange_graphs}).}
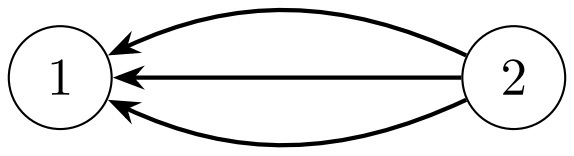
\[
\begin{tikzpicture}
  \node[node] (1) at (0,0) {$1$};
  \node[node] (2) at (3,0) {$2$};
  \draw[arr] (2) to[bend left=25] (1);
  \draw[arr] (2) -- (1);
  \draw[arr] (2) to[bend right=25] (1);
\end{tikzpicture}
\]
Write $L$ for the class of a line, so that $-K_X = 3L$, and let $T_1 = (1,2;L)$ and $T_2 = (2,1;L)$ be the types of the two lines tangent to the branches of $\calN$ at its node.
Then the mutation rule of Remark~\ref{rmk:intro_mutation} reads $T_{n+1} = 3T_n - T_{n-1}$, and it gives the unitypes
\[
\dots,\ \underbrace{(1,5;2L)}_{T_0},\ \underbrace{(1,2;L)}_{T_1},\ \underbrace{(2,1;L)}_{T_2},\ \underbrace{(5,1;2L)}_{T_3},\ \underbrace{(13,2;5L)}_{T_4},\ \dots,
\]
whose entries are Fibonacci numbers with odd indices.
On the cluster side, with $x_n := x_{T_n}$, the exchange relations read $x_{n+1} x_{n-1} = x_n^3 + 1$ (see Figure~\ref{fig:three_graphs}).
The unitype graph $\Gaut(\C P^2) \cong \Gaex(Q_X)$ is a bi-infinite chain, whose vertices are the pairs of consecutive unitypes in this sequence.
\end{example}

\begin{example}\label{ex:intro_F1}
For $X = F_1$ we have $\ell = 3$, and $Q_X$ is the quiver
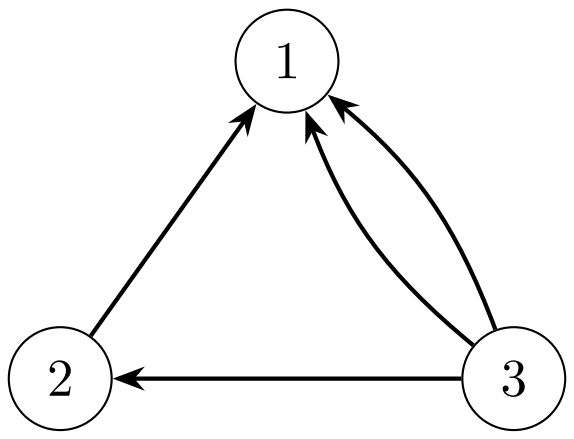
\[
\begin{tikzpicture}
  \node[node] (1) at (1.5,1.3)  {$1$};
  \node[node] (2) at (0,-0.8)   {$2$};
  \node[node] (3) at (3,-0.8)   {$3$};
  \draw[arr] (2) -- (1);
  \draw[arr] (3) -- (2);
  \draw[arr] (3) to[bend left=15]  (1);
  \draw[arr] (3) to[bend right=15] (1);
\end{tikzpicture}
\]
The unitype graph $\Gaut(F_1) \cong \Gaex(Q_X)$ is a chain of pentagons with infinite binary trees attached, part of which looks as follows (see \cite[Fig.~10.3]{warkentin}).
\[
\begin{tikzpicture}[x=0.58cm, y=0.64cm]
  \foreach \j in {-8,...,8} {
    \pgfmathsetmacro{\sy}{0.3*(1-2*mod(abs(\j),2))}
    \pgfmathsetmacro{\cy}{1.3*(1-2*mod(abs(\j),2))}
    \coordinate (s\j) at (\j,\sy);
    \coordinate (c\j) at (\j,\cy);
  }
  \draw[very thick] (s-8) \foreach \j in {-7,...,8} { -- (s\j) };
  \draw[very thick, dotted] (s-8) -- ++(-0.6,-0.36);
  \draw[very thick, dotted] (s8) -- ++(0.6,-0.36);
  \foreach \j in {-8,...,8} { \draw (s\j) -- (c\j); }
  \foreach \a/\b in {-8/-6, -6/-4, -2/0, 0/2, 4/6, 6/8, -5/-3, -3/-1, 1/3, 3/5} { \draw (c\a) -- (c\b); }
  \draw[dotted] (c-7) -- ++(-1.1,0);
  \draw[dotted] (c7) -- ++(1.1,0);
  \foreach \j/\s in {-8/1, -4/1, -2/1, 2/1, 4/1, 8/1, -7/-1, -5/-1, -1/-1, 1/-1, 5/-1, 7/-1} {
    \pgfmathsetmacro{\yy}{1.3*\s}
    \pgfmathsetmacro{\yt}{\yy+0.4*\s}
    \draw (\j,\yy) -- (\j,\yt);
    \fill (\j,\yt) circle (0.9pt);
    \btree{\j}{\yt}{\s}{4}{0.42}
  }
  \foreach \j in {-8,...,8} { \node[dot] at (s\j) {}; \node[dot] at (c\j) {}; }
\end{tikzpicture}
\]
\NI See Figure~\ref{fig:ex_F1} in \S\ref{sec:examples} below for a more detailed picture, with selected faces labeled by their unitypes.
\end{example}

\begin{rmk}\label{rmk:intro_F1_history}
For $X = F_1$, Magill and McDuff \cite{magillmcd2021} and Magill, McDuff and Weiler \cite{magill2022staircase} worked out the perfect exceptional classes in their study of infinite staircases for the symplectic forms on $F_1$.
We showed in \cite[Thm.~G and Cor.~4.5.1]{cusps_and_ellipsoids} that for coprime $p > q \geq 1$ a class $A$ is $(p,q)$-perfect exceptional exactly when $(p,q;A)$ is a symplectic unitype in $F_1$, and in \cite[Thm.~F]{mcduff2024singular} that each such unitype is realized by an algebraic curve.
\end{rmk}

\begin{example}\label{ex:intro_P1P1}
For $X = \C P^1 \times \C P^1$ we have $\ell = 3$, and $Q_X$ is the quiver
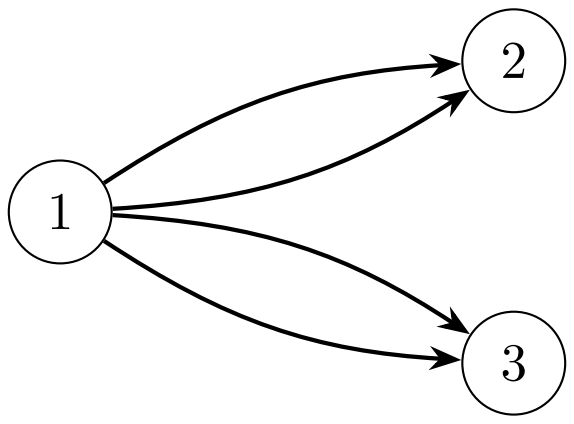
\[
\begin{tikzpicture}
  \node[node] (1) at (0,0)    {$1$};
  \node[node] (2) at (3, 1)   {$2$};
  \node[node] (3) at (3,-1)   {$3$};
  \draw[arr] (1) to[bend left=15]  (2);
  \draw[arr] (1) to[bend right=15] (2);
  \draw[arr] (1) to[bend left=15]  (3);
  \draw[arr] (1) to[bend right=15] (3);
\end{tikzpicture}
\]
The unitype graph $\Gaut(\C P^1 \times \C P^1) \cong \Gaex(Q_X)$ is a chain of squares with infinite binary trees attached, part of which looks as follows (see \cite[Fig.~10.4]{warkentin}).
\[
\begin{tikzpicture}[x=0.68cm, y=0.64cm]
  \foreach \k in {-2,...,2} {
    \pgfmathsetmacro{\xc}{2.9*\k}
    \coordinate (L\k) at (\xc-0.75,0);
    \coordinate (R\k) at (\xc+0.75,0);
    \coordinate (T\k) at (\xc,0.75);
    \coordinate (B\k) at (\xc,-0.75);
    \draw[very thick] (L\k) -- (T\k) -- (R\k) -- (B\k) -- cycle;
    \foreach \s in {1,-1} {
      \pgfmathsetmacro{\yy}{0.75*\s}
      \pgfmathsetmacro{\yt}{\yy+0.4*\s}
      \draw (\xc,\yy) -- (\xc,\yt);
      \fill (\xc,\yt) circle (0.9pt);
      \btree{\xc}{\yt}{\s}{4}{0.66}
    }
    \foreach \P in {L,R,T,B} { \node[dot] at (\P\k) {}; }
  }
  \foreach \k/\m in {-2/-1, -1/0, 0/1, 1/2} { \draw[very thick] (R\k) -- (L\m); }
  \draw[very thick, dotted] (L-2) -- ++(-0.7,0);
  \draw[very thick, dotted] (R2) -- ++(0.7,0);
\end{tikzpicture}
\]
\NI See Figure~\ref{fig:ex_P1P1} in \S\ref{sec:examples} below for a more detailed picture, with selected faces labeled by their unitypes.
\end{example}

\begin{rmk}\label{rmk:intro_squares}
Readers familiar with cluster algebras will recognize the squares and pentagons in these graphs.
Namely, if two vertices of the quiver of a seed are joined by no arrows, then the mutations at these two vertices commute, which gives a square in the exchange graph, while if they are joined by exactly one arrow, then alternating between these two mutations gives a pentagon (see Lemma~\ref{lem:squares_pentagons}).
These are the so-called square and pentagon relations.
\end{rmk}

\begin{rmk}\label{rmk:intro_faces}
In the pictures of $\Gaut(X)$ above, the unitypes themselves are also visible, namely as the faces (see Figures~\ref{fig:ex_F1} and~\ref{fig:ex_P1P1} in \S\ref{sec:examples}, where selected faces are labeled by their unitypes).
More precisely, for $X = F_1$ or $X = \C P^1 \times \C P^1$, the vertices of $\Gaut(X)$ which contain a given unitype $T$ form a cycle or a bi-infinite path, which is defined without reference to any drawing, and in the pictures above these cycles and paths are exactly the boundaries of the faces.
This gives a bijection between the unitypes in $X$ (or equivalently the cluster variables) and the faces, and each vertex is the set of the three unitypes on the faces around it (see \S\ref{sec:examples_F1}).
\end{rmk}

\begin{rmk}\label{rmk:intro_faces_general}
For general $\ell$, the bijection $T \mapsto x_T$ of Theorem~\ref{thm:quiver} identifies the simplicial complex whose maximal simplices are the vertices of $\Gaut(X)$ with the cluster complex of $Q_X$ (see \cite[Def.~7.1]{warkentin}).
Gross, Hacking, Keel and Kontsevich realize the cluster complex as a simplicial fan in $\R^\ell$, with one ray for each cluster variable and one maximal cone for each cluster, whose dual graph is $\Gaex(Q_X)$ (see \cite[Thm.~0.8]{GHKK2018}).
The unitypes in $X$ thus correspond to the rays of this fan, and the vertices of $\Gaut(X)$ to its maximal cones.
For instance, when $X$ is the blowup of $\C P^2$ at two points we have $\ell = 4$, and this fan cuts a region of the sphere $S^3$ into tetrahedra, one for each vertex of $\Gaut(X)$, whose four corners are the unitypes of this vertex.
Similarly, for $\ell = 3$ we get triangles whose corners are unitypes, and passing to the dual graph turns these corners into the faces of Remark~\ref{rmk:intro_faces}.
\end{rmk}

\subsection{Outline of the proofs}\label{sec:intro_outline}

The proofs of our two main results both use a fixed uninodal anticanonical curve $\calN \subset X$, with the two branches at its node $\pp$ ordered.
The starting point is that a well-placed unicurve, say one with its cusp at $\pp$ and contact orders $p$ and $q$ with the two branches, becomes an exceptional curve after the blowups at nodes of the total transform of $\calN$ which resolve its cusp (see Proposition~\ref{lem:unicurves_are_exceptional}).

For Theorem~\ref{thm:uni_are_wp} (\S\ref{sec:sesqui_prelim} to \S\ref{sec:unitypes_algebraic}), we represent a symplectic unitype by a well-placed $J$-holomorphic curve, whose resolution gives a symplectic exceptional class in an iterated blowup of $X$.
Since $X$ has no smooth rational $(-2)$-curves, this class is represented by an algebraic exceptional curve, whose image in $X$ is an algebraic unicurve of the same type.
This identifies the unitypes with certain exceptional curves, and the resolution pairing with their intersection number (see Corollary~\ref{cor:unitypes_exceptional_curves}).

For Theorem~\ref{thm:quiver} (\S\ref{sec:toric_model_graph} to \S\ref{sec:thm_B}), we show that
\[
\Gaut(X) \cong \Gatm(X,\calN) \cong \Gaex(Q_X),
\]
where the toric model graph $\Gatm(X,\calN)$ has the toric models of $(X,\calN)$ up to equivalence as its vertices and elementary transformations as its edges.
The first isomorphism holds because a toric model is determined by its exceptional curves, which form a maximal set of disjoint curves as above, and an elementary transformation replaces one of them.
For the second, we attach to each toric model its quiver and a tuple of rational functions recording the positions of its centers, which elementary transformations mutate by the rules for quivers and $Y$-seeds.
After moving the centers so that these functions are algebraically independent over $\mathbb{Q}$, the synchronicity theorem of Nakanishi identifies toric models with seeds.

We note that the second isomorphism does not involve unicurves, and that it holds for any generic Looijenga pair (see Corollary~\ref{cor:tm_is_ex_uninodal}).
The quiver of a toric model and the description of elementary transformations as mutations are due to Gross, Hacking and Keel (see \cite[\S5]{GHK_cluster} and \cite[\S3.2]{hacking2018mirror}),\footnote{Strictly speaking, \cite[Constr.~5.3]{GHK_cluster} assumes that the edge blowup directions span $\Z^2$, which is not the case e.g. for $\C P^2$, but the quiver is defined in the same way in general.} and the connectivity of the toric model graph is due to Hacking and Keating, with a detailed proof by Lutz in the appendix to their paper (see \cite[Prop.~3.27 and Thm.~A.4]{hacking_keating_2022}).
Although it is likely known to experts, we include in \S\ref{sec:thm_B} a proof of the fact that on a single generic surface two sequences of elementary transformations give equivalent toric models exactly when the corresponding mutations give the same seed, since we could not find it in the literature.
In \cite[\S5.5]{hacking2018mirror} the exchange graph is built instead from a family of surfaces, and related statements and questions appear in \cite[Thm.~2.2]{bousseau2026geometric}, in the proof of \cite[Thm.~4.7]{mandel2019classification} and in \cite[Problem~1.20]{shende2016combinatorics}.

\section{Sesquicurves and their intersections}\label{sec:sesqui_prelim}

In this section we introduce sesquicurves and their combinatorial types, and we define the resolution pairing.
In \S\ref{sec:sesquicurves} we define sesquicurves and unicurves, in both the algebraic and the symplectic setting, and in \S\ref{sec:sesquitypes} we discuss their combinatorial types, i.e. sesquitypes and unitypes.
In \S\ref{sec:spanning_pairs} we discuss curves which are locally well-placed with respect to a spanning pair, i.e. an ordered pair of transverse smooth local divisors, and in \S\ref{sec:pseudoholomorphic} we recall their pseudoholomorphic counterparts from \cite{cusps_and_ellipsoids}, which provide the symplectic input for Theorem~\ref{thm:uni_are_wp}.
Finally, in \S\ref{sec:resolution_pairing} we show that the resolution pairing of two curves which are locally well-placed with respect to the same spanning pair, with the contact orders of their combinatorial types, is the intersection number of their proper transforms after a prescribed sequence of blowups resolving their cusps, and that the resolution pairing of two distinct symplectic sesquitypes is nonnegative.

\subsection{Sesquicurves and unicurves}\label{sec:sesquicurves}

We first define the basic objects of this paper, namely rational curves with one distinguished cusp, in both the algebraic and the symplectic setting.

\begin{definition}\label{defn:sesquicurves}
Let $X$ be a smooth complex projective surface, and let $p, q \geq 1$ be coprime.
\begin{itemize}
\item An \hl{algebraic $(p,q)$-sesquicurve} in $X$ is a rational algebraic curve\footnote{By Chow's theorem, algebraic curves in $X$ are the same as closed holomorphic curves, i.e. closed curves which are holomorphic for the integrable complex structure of $X$, and we will use these terms interchangeably throughout.} $C$ in $X$ with a $(p,q)$-cusp\footnote{As in \cite[p.~4, footnote~2]{sesqui}, we consider singularities up to topological (as opposed to analytic) equivalence, so a $(p,q)$ cusp is a point near which $C$ is homeomorphic, as a pair, to $\{x^p + y^q = 0\} \subset \C^2$ near the origin.} whose class $A \in H_2(X;\Z)$ satisfies $c_1(A) = p + q$.
\item An \hl{algebraic $(p,q)$-unicurve} is an algebraic $(p,q)$-sesquicurve with $\delta_\rem(C) := \tfrac12\big(A\cdot A - pq + 1\big) = 0$.
\end{itemize}
\end{definition}

\NI Similarly, a \hl{symplectic $(p,q)$-sesquicurve} in a closed symplectic four-manifold $M$ is a rational symplectic curve $C$ in $M$ with a $(p,q)$ cusp whose class $A = [C]$ satisfies $c_1(A) = p + q$.
Here a symplectic curve is a symplectic submanifold away from finitely many singular points, near which it is modeled on complex curve singularities (cf.~\cite[Def.~3.5.1]{cusps_and_ellipsoids} and \cite[Def.~2.5]{golla2019symplectic}).\footnote{Strictly speaking, in the language of \cite[\S2]{sesqui}, these are {\em weakly} $(p,q)$-sesquicuspidal rational curves of index zero, since we do not require the extra singularities to be ordinary double points, but since this distinction will not play much role here we will drop this qualifier (cf.~\cite[\S2]{sesqui}). Note that the extra singularities can always be perturbed into positive double points, without changing the homology class or the distinguished cusp.}
Note that an algebraic sesquicurve in $X$ is also a symplectic sesquicurve with respect to any K\"ahler form on $X$, up to a small perturbation.\footnote{The perturbation is needed because the definition of a symplectic sesquicurve asks for holomorphic coordinates near each singular point in which the symplectic form is standard, and a K\"ahler form need not be standard in holomorphic coordinates (see the proof of Theorem~E in \cite[\S2]{sesqui}).}
Symplectic unicurves are defined similarly.
From now on we will often just say ``sesquicurve'' or ``unicurve'' when the distinction between the two settings is clear from the context or immaterial, and similarly for the notions of sesquitype, unitype and spanning pair below.

\begin{rmk}\label{rmk:adjunction}
By the adjunction formula, a $(p,q)$-sesquicurve in the homology class $A$ has algebraic singularity count
$\tfrac12\big(A \cdot A - c_1(A) + 2\big)$.
Using $c_1(A) = p+q$ and the fact that the $(p,q)$ cusp contributes $\tfrac12(p-1)(q-1)$ (cf.~\cite[Rem.~1.2(1)]{fernandez2006classification}),
the count of remaining singularities is precisely $\de_\rem$ as defined above.
\end{rmk}

\begin{rmk}\label{rmk:pq_swap}
Under Definition~\ref{defn:sesquicurves}, a $(p,q)$-sesquicurve is the same thing as a $(q,p)$-sesquicurve.
A $(p,q)$-sesquicurve has a distinguished point which is a $(p,q)$-cusp, and when $p = 1$ or $q=1$ this is just a smooth point.
\end{rmk}

\begin{convention}\label{conv:one_zero}
It will be convenient to further extend Definition~\ref{defn:sesquicurves} by allowing $(p,q) = (1,0)$ or $(p,q) = (0,1)$.
For these, an algebraic (resp. symplectic) $(p,q)$-sesquicurve is defined simply as a nonsingular rational algebraic curve (resp. a symplectically embedded sphere) with $c_1(A) = 1$, no longer with any distinguished cusp point.
By the adjunction formula such a curve has $A \cdot A = -1$, i.e. it is an (algebraic) \hl{exceptional curve} (resp. a \hl{symplectic exceptional curve}), and in particular every $(1,0)$-sesquicurve is a unicurve (see Example~\ref{ex:1_0_unicurve} below).
We call the homology class of a symplectic exceptional curve a \hl{symplectic exceptional class}.
\end{convention}
\NI Note that for a smooth complex projective surface $X$ with a K\"ahler form, a symplectic exceptional class in $X$ need not be the class of an algebraic exceptional curve (see Example~\ref{ex:collinear}).

\subsection{Sesquitypes}\label{sec:sesquitypes}

Since we are mostly interested in which sesquicurves exist, rather than in the literal curves themselves, we will usually only keep track of their combinatorial types.

\begin{definition}\label{defn:topological_type}
The \hl{combinatorial type} of an algebraic (resp. symplectic) $(p,q)$-sesquicurve in the homology class $A \in H_2(X;\Z)$ (resp. $A \in H_2(M;\Z)$) is the tuple $(p,q;A)$.
\end{definition}

\begin{example}
Let $F_1$ denote the first Hirzebruch surface, the blowup of $\C P^2$ at one point.
The second integral homology group $H_2(F_1;\Z)$ has basis $L, E$, where $L$ is the class of the proper transform of a line avoiding the blown-up point, and $E$ is the class of the exceptional curve, which we also denote by $E$.
We have intersection numbers $L \cdot L = 1$, $E \cdot E = -1$, $L \cdot E = 0$, and Chern numbers $c_1(L) = 3$ and $c_1(E) = 1$.
For a homology class $A = dL - mE$, we will often write the combinatorial type $(p,q;A)$ as $(p,q;d,m)$, with the index condition being
$3d - m = p+q$.
\end{example}

\begin{example}\label{ex:1_0_unicurve}
The exceptional curve $E$ in $F_1$ is a $(1,0)$-unicurve, of combinatorial type $(1,0;0,-1)$, or equivalently a $(0,1)$-unicurve of combinatorial type $(0,1;0,-1)$.
\end{example}

Since our goal is to understand the set of all combinatorial types of sesquicurves, it will be convenient to have a language for those candidate combinatorial types which may or may not be realized by an actual curve.
\begin{definition}\label{defn:candidate_sesquitype}
A \hl{candidate sesquitype} in $X$ is a tuple $(p,q;A)$ with $p, q \in \Z_{\geq 0}$ coprime\footnote{Our convention is that e.g. $(1,0)$ are coprime, since $\gcd(1,0) = 1$, but not $(0,0)$, since $\gcd(0,0) = 0 \neq 1$.} and $A \in H_2(X;\Z)$ such that $c_1(A) = p + q$.
\end{definition}

\begin{definition}\label{defn:sesquitypes}
Let $X$ be a smooth complex projective surface.
An \hl{algebraic sesquitype} in $X$ is a candidate sesquitype $(p,q;A)$ for which there exists an algebraic sesquicurve in $X$ with combinatorial type $(p,q;A)$.
\end{definition}

\NI Similarly, if $M$ is a closed symplectic four-manifold, we say that a candidate sesquitype $(p,q;A)$ in $M$ is a \hl{symplectic sesquitype} if there exists a symplectic sesquicurve in $M$ with combinatorial type $(p,q;A)$.
We will sometimes refer to an (algebraic or symplectic) sesquitype $(p,q;A)$ with $\tfrac12\big(A \cdot A - pq + 1\big) = 0$ as a \hl{unitype}, since any sesquicurve with combinatorial type $(p,q;A)$ is necessarily a unicurve.

It turns out that whether a given candidate sesquitype is represented by a symplectic sesquicurve does not change when the symplectic form is deformed through symplectic forms.

\begin{prop}[{\cite[Thm.~3.3.2 and Thm.~E]{cusps_and_ellipsoids}}]\label{prop:deformation_invariance}
Let $\omega$ and $\omega'$ be symplectic forms on a closed four-manifold $M$ which are joined by a path of symplectic forms, and let $(p,q;A)$ be a candidate sesquitype.
Then there exists a symplectic sesquicurve of combinatorial type $(p,q;A)$ with respect to $\omega$ if and only if there exists one with respect to $\omega'$.\footnote{For $(p,q) = (1,0)$ or $(0,1)$ this is the standard fact that symplectic exceptional classes persist under deformations of the symplectic form (see e.g. \cite[Lem.~4.4.3]{cusps_and_ellipsoids}).}
\end{prop}

\NI Note that if $X$ is a smooth complex projective surface, then any two K\"ahler forms on $X$ are joined by the linear path between them, which consists of K\"ahler forms.
Hence we can speak unambiguously about the symplectic sesquitypes of $X$, understood with respect to any choice of K\"ahler form.

\begin{example}\label{ex:F1_kahler}
The complex surface $F_1$ carries a K\"ahler form $\omega_b$ with $\omega_b(L) = 1$ and $\omega_b(E) = b$ for each $0 < b < 1$, where $b$ represents the size of the blowup.
These symplectic forms are pairwise non-symplectomorphic, and yet by Proposition~\ref{prop:deformation_invariance} the symplectic sesquitypes and unitypes are the same for all of them.
\end{example}

\begin{rmk}\label{rmk:alg_vs_symp}
While every algebraic sesquitype is a symplectic one (recall \S\ref{sec:sesquicurves}), the converse is not clear a priori.
Roughly, a symplectic sesquitype is represented by a $J$-holomorphic curve for a generic tame almost complex structure $J$, whereas an algebraic sesquitype is represented by a curve which is holomorphic for the given integrable complex structure.
In general, questions about whether a fixed integrable almost complex structure behaves like a generic tame one can be quite subtle.
\end{rmk}

\needspace{6\baselineskip}
\subsection{Spanning pairs}\label{sec:spanning_pairs}

Let $X$ be a smooth complex projective surface.

\begin{definition}[{cf.~\cite[\S1.3]{cusps_and_ellipsoids}}]\label{defn:spanning_pair}
An \hl{algebraic spanning pair} at a point $\pp \in X$ is a pair $\vecD = (\Ddiv_1,\Ddiv_2)$ of smooth local algebraic divisors\footnote{By a local algebraic divisor through $\pp$ we mean an irreducible component of the intersection of an algebraic curve in $X$ with a small neighborhood of $\pp$. Strictly speaking, only its germ at $\pp$ will matter for our purposes. Note that Chow's theorem has no analogue for local divisors, so a local holomorphic divisor need not be algebraic, but local algebraic divisors will suffice for us.} through $\pp$ which intersect transversely at $\pp$.
\end{definition}

\begin{definition}\label{defn:well_placed_germs}
Fix coprime $p,q \geq 1$ and an algebraic spanning pair $(\Ddiv_1,\Ddiv_2)$ at a point $\pp \in X$.
We will say that an algebraic curve $C$ in $X$ is \hl{locally $(p,q)$-well-placed with respect to $(\Ddiv_1,\Ddiv_2)$} if $C$ is locally irreducible near $\pp$ and has local intersection numbers $(C \cdot \Ddiv_1)_\pp = p$ and $(C \cdot \Ddiv_2)_\pp = q$.
\end{definition}

Definition~\ref{defn:well_placed_germs} is a local version of the notion of well-placed curve from \cite[\S3]{sesqui}, which is based on a uninodal anticanonical curve rather than a spanning pair.
It is also closely related to the multidirectional tangency constraints of \cite{cusps_and_ellipsoids}, as we explain in \S\ref{sec:pseudoholomorphic} below.

\begin{convention}\label{conv:well_placed_germs}
In the case $(p,q) = (1,0)$ or $(p,q) = (0,1)$, we will say that a curve $C$ is locally $(p,q)$-well-placed with respect to a spanning pair $(\Ddiv_1,\Ddiv_2)$ at $\pp = \Ddiv_1 \cap \Ddiv_2$ if simply $\pp \notin C$.
\end{convention}

\begin{rmk}\label{rmk:well_placed_germs}
For $p,q \geq 1$, a locally $(p,q)$-well-placed curve $C$ necessarily has a $(p,q)$-cusp at $\pp$ (see \cite[Lem.~3.5.3(a)]{cusps_and_ellipsoids}), and hence $C$ is an algebraic $(p,q)$-sesquicurve if it is rational and $c_1([C]) = p+q$.
Conversely, for $p,q \geq 1$ every algebraic $(p,q)$-sesquicurve is locally well-placed with respect to some spanning pair $(\Ddiv_1,\Ddiv_2)$ at its distinguished point, and if say $p > q$ then we can take $\Ddiv_2$ to be any smooth local divisor transverse to $\Ddiv_1$ (see \cite[Lem.~3.5.3 and Rmk.~3.5.4]{cusps_and_ellipsoids}).\footnote{The local divisors provided by \cite[Lem.~3.5.3(b)]{cusps_and_ellipsoids} are holomorphic. To make them algebraic, we replace their local equations by their Taylor polynomials of degree $\max(p,q)$ in algebraic local coordinates at the distinguished point. The difference vanishes to order greater than $\max(p,q)$ along the branch of $C$ there, so the contact orders and the transversality are unchanged.}
\end{rmk}

\subsection{Pseudoholomorphic sesquicurves}\label{sec:pseudoholomorphic}

With a little care, the notions of \S\ref{sec:spanning_pairs} extend from algebraic curves to pseudoholomorphic curves in a symplectic four-manifold.
Following \cite{cusps_and_ellipsoids}, this makes precise the rough description of symplectic sesquitypes in Remark~\ref{rmk:alg_vs_symp}.

Fix a closed connected symplectic four-manifold $M$.
A \hl{symplectic spanning pair} at a point $\pp \in M$ is a pair $\vecD = (\Ddiv_1,\Ddiv_2)$ of smooth local symplectic divisors through $\pp$ which intersect positively and transversely at $\pp$.

Let $\calJ(M,\vecD)$ denote the space of tame almost complex structures on $M$ which are integrable near $\pp$ and preserve $\Ddiv_1$ and $\Ddiv_2$ (cf.~\cite[\S1.3]{cusps_and_ellipsoids}).
For $J \in \calJ(M,\vecD)$, Definition~\ref{defn:well_placed_germs} (along with Convention~\ref{conv:well_placed_germs}) naturally extends to give a notion of $J$-holomorphic curves in $M$ which are \hl{locally $(p,q)$-well-placed with respect to $(\Ddiv_1,\Ddiv_2)$}.
As in Remark~\ref{rmk:well_placed_germs}, for $p,q \geq 1$ such a curve has a $(p,q)$-cusp at $\pp$.

The multidirectional tangency constraints of \cite[\S1.3]{cusps_and_ellipsoids} are imposed on maps rather than on their images.
Fix $p, q \geq 1$ and $J \in \calJ(M,\vecD)$, and let $f_1$ and $f_2$ be local $J$-holomorphic equations for $\Ddiv_1$ and $\Ddiv_2$ near $\pp$.
A $J$-holomorphic map $u \colon \C P^1 \to M$ with $u(z) = \pp$ satisfies the \hl{multidirectional tangency constraint} $\lll \CC_{\vecD}^{(p,q)} \pp \rrr$ at $z$ if $f_1 \circ u$ and $f_2 \circ u$ vanish at $z$ to orders at least $p$ and at least $q$, respectively.
It satisfies the constraint strictly if these orders are exactly $p$ and $q$.
Note that these conditions concern the single point $z$, and they do not preclude other points of $\C P^1$ from being mapped to $\pp$.
If $u$ is simple, then these orders are the contact orders (i.e. local intersection numbers at $\pp$) with $\Ddiv_1$ and $\Ddiv_2$ of the local branch of its image which $u$ parametrizes near $z$.
By contrast, for a multiple cover they are those of the underlying simple map, multiplied by the local degree of the covering at $z$.
Thus the image of a simple map $u$ is locally $(p,q)$-well-placed with respect to $(\Ddiv_1,\Ddiv_2)$ if and only if $u$ strictly satisfies $\lll \CC_{\vecD}^{(p,q)} \pp \rrr$ at $z$ and, in addition, $z$ is the only point mapped to $\pp$ (otherwise the image would have a second local branch through $\pp$).
For a class $A \in H_2(M;\Z)$ with $p + q = c_1(A)$ and $p, q$ coprime, we denote by $\calM_{M,A}^J\lll \CC_{\vecD}^{(p,q)} \pp \rrr$ the moduli space of $J$-holomorphic maps $u \colon \C P^1 \to M$ in the class $A$ with a marked point at which they satisfy this constraint, modulo reparametrization (see \cite[\S1.3]{cusps_and_ellipsoids}).

\begin{prop}[{cf.~\cite[Thms.~B and E]{cusps_and_ellipsoids}}]\label{prop:well_placed_J}
Let $\vecD = (\Ddiv_1,\Ddiv_2)$ be a spanning pair at a point $\pp \in M$, and let $(p,q;A)$ be a symplectic sesquitype in $M$ with $p, q \geq 1$.
Then for generic $J \in \calJ(M,\vecD)$ the moduli space $\calM_{M,A}^J\lll \CC_{\vecD}^{(p,q)} \pp \rrr$ is nonempty, and each of its elements is a simple map whose image is locally $(p,q)$-well-placed with respect to $(\Ddiv_1,\Ddiv_2)$.\footnote{Strictly speaking, \cite[\S1.3]{cusps_and_ellipsoids} assumes that the two divisors have a symplectic normal crossing at $\pp$, and the last assertion requires in addition some standard dimension counts. We leave the details to the interested reader.}
\end{prop}
\begin{rmk}\label{rmk:counting}
For generic $J$ the moduli space $\calM_{M,A}^J\lll \CC_{\vecD}^{(p,q)} \pp \rrr$ is moreover finite and regular (see \cite[Thm.~B]{cusps_and_ellipsoids}), so that these curves are rigid and can be counted.
This counting problem is set up rigorously in \cite{cusps_and_ellipsoids}, where the counts are identified with ellipsoidal superpotentials (see \cite[Thm.~D]{cusps_and_ellipsoids}), and these are computed recursively in \cite{SDEP}.
\end{rmk}

\subsection{The resolution pairing}\label{sec:resolution_pairing}

We now define the resolution pairing, and we relate it to the intersection numbers of proper transforms under blowups at the cusp point.

\begin{definition}\label{defn:res_pairing}
For candidate sesquitypes $T = (p,q;A)$ and $T' = (p',q';A')$, we define the \hl{resolution pairing} by
\begin{align}\label{eq:resprod}
T \resprod T' \;:=\; A \cdot A' - \min(pq',\ p'q),
\end{align}
and for sesquicurves $C$ and $C'$ of combinatorial types $T$ and $T'$ we put $C \resprod C' := T \resprod T'$.
\end{definition}

\NI Note that, strictly speaking, $C \resprod C'$ can depend on whether we take the combinatorial type of $C$ to be $(p,q;A)$ or $(q,p;A)$ (recall Remark~\ref{rmk:pq_swap}), and similarly for $C'$, although reversing both at once does not change it.
Note also that we allow the two types to be equal, in which case the pairing is $A \cdot A - pq$, and for a unicurve this is $-1$.

The name comes from the following fact (see Definition~\ref{defn:joint_nc_resolution} and Lemma~\ref{lem:res_pairing_blowup} below).
For curves which are locally well-placed with respect to the same spanning pair, with the contact orders of the chosen combinatorial types, the resolution pairing is the homological intersection number after resolving both distinguished cusps (in a normal crossings sense) by a prescribed sequence of blowups.\footnote{For candidate unitypes in $F_1$, called quasi-perfect classes there, this quantity appears in \cite[Def.~2.1.1 and Lemma~2.1.2(ii)]{magill2022staircase}, where its vanishing is part of the condition for two of them to be adjacent.}

\begin{example}
For (candidate) sesquitypes in $F_1$, we have
\[
(p,q;d,m) \resprod (p',q';d',m') = dd' - mm' - \min(pq',\ p'q).
\]
\end{example}

We now recall how the distinguished cusp of a locally well-placed curve is resolved by a sequence of blowups (cf.~\cite[\S4.1]{cusps_and_ellipsoids}).
Let $C$ be an algebraic $(p,q)$-sesquicurve with $p, q \geq 1$ in a smooth complex projective surface $X$, which is locally $(p,q)$-well-placed with respect to a spanning pair $(\Ddiv_1,\Ddiv_2)$ at $\pp$, and let $E$ be the exceptional curve of the blowup of $X$ at $\pp$.
If $(p,q) \neq (1,1)$, then the proper transform $C^{(1)}$ of $C$ in this blowup is a $(p^{(1)},q^{(1)})$-sesquicurve which is locally well-placed with respect to $(\Ddiv_1^{(1)},\Ddiv_2^{(1)})$, where
\[
       (p^{(1)},q^{(1)};\, \Ddiv_1^{(1)},\Ddiv_2^{(1)}) =
       \begin{cases}
              (p-q,\ q;\ \wt{\Ddiv}_1,\ E) & \text{if}\;\; p > q, \\
              (p,\ q-p;\ E,\ \wt{\Ddiv}_2) & \text{if}\;\; p < q,
       \end{cases}
\]
and $\wt{\Ddiv}_i$ denotes the proper transform of $\Ddiv_i$ for $i=1,2$ (note that we again have $p^{(1)},q^{(1)} \geq 1$).
If instead $(p,q) = (1,1)$, then the proper transform of $C$ meets $E$ transversely in a single point, which lies on neither $\wt{\Ddiv}_1$ nor $\wt{\Ddiv}_2$.
If the cusp of $C$ is not smooth, we blow up at $\pp$, then at the distinguished point of $C^{(1)}$, and so on, until we obtain a sesquicurve whose cusp is smooth, i.e. of the form $(k,1)$ or $(1,k)$ for some $k \geq 1$.
This sesquicurve, which is $C$ itself if its cusp is already smooth, is called the \hl{minimal resolution} of (the distinguished cusp of) $C$.
Continuing for $k$ more blowups, the last of which is at a $(1,1)$ cusp, we arrive at an iterated blowup $\wt{X}$ of $X$.
In $\wt{X}$ the proper transform $\wt{C}$ of $C$ meets the preimage of $\pp$ in a single point, which lies on the last exceptional curve and on no other component of the preimage of $\Ddiv_1 \cup \Ddiv_2$.
There $\wt{C}$ is smooth and transverse to the last exceptional curve.
Since the preimage of $C$ in $\wt{X}$ is then a normal crossings divisor over a neighborhood of $\pp$, we call $\wt{C}$ the \hl{normal crossings resolution} of (the distinguished cusp of) $C$.

This construction only involves the germ of $C$ at $\pp$, so it also applies to any locally $(p,q)$-well-placed germ.
Its centers are the points $\Ddiv_1 \cap \Ddiv_2$, $\Ddiv_1^{(1)} \cap \Ddiv_2^{(1)}$, and so on, so they are determined by $(p,q)$ and $(\Ddiv_1,\Ddiv_2)$, and in particular they do not depend on $C$ (cf.~\cite[Lem.~4.2.1]{cusps_and_ellipsoids}).
The multiplicity $\mu_j$ of the proper transform of $C$ at the $j$th center is the smaller of its two contact orders with the pair of divisors there, and these multiplicities satisfy
\begin{equation}\label{eq:resolution_weights}
\sum_j \mu_j = p+q-1 \qquad \text{and} \qquad \sum_j \mu_j^2 = pq
\end{equation}
(see \cite[Lem.~1.2.6]{McDuff-Schlenk_embedding}).\footnote{In the notation of \cite[Lem.~1.2.6]{McDuff-Schlenk_embedding}, the numbers $\mu_j / \min(p,q)$ are the entries of the weight expansion of $\max(p,q)/\min(p,q)$. The $\mu_j$ themselves form the weight sequence of \cite[\S4.1]{cusps_and_ellipsoids}.}
Indeed, each blowup except the last is at a germ with contact orders $(a,b)$, where say $a > b$, and it lowers $a + b$ by $\mu_j = b$ and $ab$ by $b^2$, while the last one is at a germ with contact orders $(1,1)$, where $\mu_j = 1$.
\begin{rmk}\label{rmk:nc_resolution}
The curve $C$ may have other singularities away from $\pp$ (typically $\de_\rem(C) \in \Z_{\geq 0}$ ordinary double points), which play no role in this construction.
They persist in $\wt{C}$, so $\wt{C}$ is embedded, and hence a $(1,0)$-unicurve (i.e. an exceptional curve) in the sense of Convention~\ref{conv:one_zero}, exactly when $C$ is a $(p,q)$-unicurve.
\end{rmk}

We now resolve the distinguished cusps of two locally well-placed curves simultaneously.

\begin{definition}\label{defn:joint_nc_resolution}
Let $C$ and $C'$ be algebraic sesquicurves in $X$ of combinatorial types $(p,q;A)$ and $(p',q';A')$ which are locally $(p,q)$-well-placed and locally $(p',q')$-well-placed, respectively, with respect to the same spanning pair $(\Ddiv_1,\Ddiv_2)$.
Let $\wt{X}$ be the iterated blowup of $X$ whose centers are those of the normal crossings resolution of $C$ together with those of $C'$, where a center which is common to both is blown up only once.
(There are no centers for a curve of type $(1,0)$ or $(0,1)$.)
We will refer to the proper transforms $\wt{C},\wt{C}' \subset \wt{X}$ of $C,C' \subset X$ respectively as the \hl{joint normal crossings resolution} of (the distinguished cusps of) $C$ and $C'$.
\end{definition}

\begin{rmk}
If $p,q,p',q' \geq 1$, then the distinguished cusps of $C$ and $C'$ lie at the same point $\pp \in X$.
If moreover $(p,q) \neq (p',q')$, then after some number of blowups either the distinguished cusps of the two proper transforms lie at distinct points, or one of the two normal crossings resolutions is already complete.
After that, the further blowups proceed separately for each of the two residual cusps, along the lines of their respective normal crossings resolutions.
In this case $\wt{C}$ and $\wt{C}'$ are disjoint near the preimage of $\pp$.
By contrast, if $(p,q) = (p',q')$ then the two normal crossings resolutions have the same centers, and $\wt{C}$ and $\wt{C}'$ may still meet.
For instance, if $C$ and $C'$ are locally $(1,1)$-well-placed and tangent to each other at $\pp$, then $\wt{X}$ is a single blowup and $\wt{C}$ and $\wt{C}'$ meet on its exceptional curve.
\end{rmk}

\begin{lemma}\label{lem:res_pairing_blowup}
Let $C$ and $C'$ be algebraic sesquicurves in $X$ of combinatorial types $(p,q;A)$ and $(p',q';A')$ which are locally $(p,q)$-well-placed and locally $(p',q')$-well-placed, respectively, with respect to the same spanning pair $(\Ddiv_1,\Ddiv_2)$ at a point $\pp \in X$.
Let $\wt{C}, \wt{C}' \subset \wt{X}$ be their joint normal crossings resolution.
We have
\begin{align}
C \resprod C' = \wt{C} \cdot \wt{C}'.
\end{align}
\end{lemma}
\NI This includes the types $(1,0)$ and $(0,1)$ (recall Convention~\ref{conv:well_placed_germs}) and the case $C = C'$, in which $\wt{C} \cdot \wt{C}'$ is the self-intersection number of $\wt{C}$.
\begin{proof}[Proof of Lemma~\ref{lem:res_pairing_blowup}]
Blowing up a point lowers the intersection number of two curves by the product of their multiplicities at that point.
Hence $\wt{C} \cdot \wt{C}' = [C] \cdot [C'] - S$, where $S$ is the sum of these products over all the centers, and we will show $S = \min(pq',\ p'q)$ by induction on $p + q + p' + q'$.

If $(p',q')$ is $(1,0)$ or $(0,1)$, then $C'$ avoids $\pp$, over which all the centers lie, so $S = 0 = \min(pq',\ p'q)$, and similarly for $C$.
Otherwise the first center is $\pp$, where $C$ and $C'$ have multiplicities $\min(p,q)$ and $\min(p',q')$.
Let $E$ be the exceptional curve of this blowup, and $\wt{\Ddiv}_i$ the proper transform of $\Ddiv_i$ for $i = 1,2$.
If $(p,q) = (1,1)$, then the proper transform of $C$ misses the points $\wt{\Ddiv}_1 \cap E$ and $E \cap \wt{\Ddiv}_2$, over which all the later centers lie, so $S = \min(p',q') = \min(pq',\ p'q)$, and similarly if $(p',q') = (1,1)$.
Otherwise, after possibly exchanging $\Ddiv_1$ and $\Ddiv_2$ we may assume $p > q$.
If also $p' > q'$, both proper transforms are locally well-placed with respect to $(\wt{\Ddiv}_1, E)$, with cusps of types $(p - q, q)$ and $(p' - q', q')$, so by induction
\[
S = qq' + \min\big((p-q)q',\ (p'-q')q\big) = \min(pq',\ p'q).
\]
If instead $p' < q'$, then after this blowup the cusps of the proper transforms of $C$ and $C'$ lie at the distinct points $\wt{\Ddiv}_1 \cap E$ and $E \cap \wt{\Ddiv}_2$ respectively, so no later center lies on both proper transforms.
Therefore $S = qp' = \min(pq',\ p'q)$, where the last equality holds because $pq' > qq' > qp'$.
\end{proof}

\begin{rmk}\label{rmk:res_pairing_J}
Although we have stated them for algebraic curves, the normal crossings resolution, Definition~\ref{defn:joint_nc_resolution} and Lemma~\ref{lem:res_pairing_blowup} only use the complex structure of $X$ near $\pp$.
They therefore hold verbatim, with the same proof, for $J$-holomorphic curves $C, C'$ in a closed symplectic four-manifold $M$ with $J \in \calJ(M,\vecD)$, where $\vecD = (\Ddiv_1,\Ddiv_2)$ (cf.~\cite[\S4.1]{cusps_and_ellipsoids}).
\end{rmk}

For distinct algebraic sesquicurves $C$ and $C'$ which are locally well-placed with respect to the same spanning pair, with the contact orders of their combinatorial types, we have ${C \resprod C'} = \wt{C} \cdot \wt{C}' \geq 0$ by Lemma~\ref{lem:res_pairing_blowup} and positivity of intersections.
A priori two sesquitypes need not be represented by such curves, but in the symplectic setting Proposition~\ref{prop:well_placed_J} provides them for a generic almost complex structure, which gives the following.

\begin{prop}\label{prop:pairing_nonneg}
Let $(p,q;A)$ and $(p',q';A')$ be distinct\footnote{We consider $(p,q;A)$ and $(q,p;A)$ to be distinct if $p \neq q$ and $p, q \geq 1$, whereas we consider $(1,0;A)$ and $(0,1;A)$ to be the same, in line with the identification $(j,0) \sim (0,j)$ in \cite[Prop.~4.2.1]{sesqui}.} symplectic sesquitypes in a closed connected symplectic four-manifold $M$.
Then $(p,q;A) \resprod (p',q';A') \geq 0$.
\end{prop}

\NI We note that this proposition is not needed for our main results, since for unitypes in the surfaces of Theorem~\ref{thm:uni_are_wp} it also follows from Corollary~\ref{cor:unitypes_exceptional_curves}, but we include it to give some intuition for the resolution pairing, and because it will play an important role in the sequel.
For example, it shows that $(19,3;9,5)$ is a ``fake unitype'' in $F_1$, i.e. a candidate sesquitype with $\de_\rem = 0$ which is not a sesquitype, since its resolution pairing with the unitype $(6,1;3,2)$ is $27 - 10 - 18 = -1$ (cf.~\cite[Rmk.~3.0.6]{sesqui}).

\begin{proof}[Proof of Proposition~\ref{prop:pairing_nonneg}]
Fix a spanning pair $\vecD = (\Ddiv_1,\Ddiv_2)$ at a point $\pp \in M$.
By Proposition~\ref{prop:well_placed_J}, for generic $J \in \calJ(M,\vecD)$ there is a rational $J$-holomorphic curve $C$ in the class $A$ which is locally $(p,q)$-well-placed with respect to $(\Ddiv_1,\Ddiv_2)$ if $p,q \geq 1$, and similarly a locally $(p',q')$-well-placed curve $C'$ in the class $A'$ if $p', q' \geq 1$.
If instead $(p',q')$ is $(1,0)$ or $(0,1)$, then $A'$ is a symplectic exceptional class, so for generic $J$ it is represented by an embedded $J$-holomorphic sphere $C'$ (see \cite[Lem.~4.4.3]{cusps_and_ellipsoids}).
For generic $J$ this sphere does not pass through $\pp$, so it is locally $(p',q')$-well-placed, and similarly for $C$ if $(p,q)$ is $(1,0)$ or $(0,1)$.\footnote{In more detail, by \cite[Lem.~4.4.3]{cusps_and_ellipsoids} the class $A'$ is represented by a stable $J$-holomorphic map for every tame $J$. For generic $J \in \calJ(M,\vecD)$, every simple $J$-holomorphic sphere has positive $c_1$ by a dimension count, so since $c_1(A') = 1$ this stable map has a single nonconstant component, which is not multiply covered, and hence it is an embedded sphere by the adjunction formula. Passing through $\pp$ would cut the expected dimension of such spheres from $0$ to $-2$. All of these conditions, together with those of Proposition~\ref{prop:well_placed_J}, hold for $J$ in one residual set.}
Evidently $C$ and $C'$ must be distinct curves, since $(p,q;A)$ and $(p',q';A')$ are distinct.\footnote{This is clear if exactly one of them passes through $\pp$. If both do, then the type of each is determined by its class and by the contact orders of its single branch through $\pp$ with $\Ddiv_1$ and $\Ddiv_2$, while if neither does, then $A \neq A'$, since we consider $(1,0;A)$ and $(0,1;A)$ to be the same.}
Let $\wt{C}, \wt{C}' \subset \wt{M}$ be the joint normal crossings resolution of $C$ and $C'$ as in Lemma~\ref{lem:res_pairing_blowup}, which by Remark~\ref{rmk:res_pairing_J} also applies to $J$-holomorphic curves.
Then we have $(p,q;A) \resprod (p',q';A') = \wt{C} \cdot \wt{C}'$, where the blowup $\wt{M}$ of $M$ carries an almost complex structure $\wt{J}$ for which $\wt{C}$ and $\wt{C}'$ are holomorphic, since all the blowups take place where $J$ is integrable.
This is nonnegative by positivity of intersections for the distinct $\wt{J}$-holomorphic curves $\wt{C}$ and $\wt{C}'$ (see e.g. \cite[Thm.~2.6.3]{JHOL}).
\end{proof}

\begin{rmk}\label{rmk:pairing_nonneg_alg}
Proposition~\ref{prop:pairing_nonneg} in particular holds for two algebraic sesquicurves of distinct combinatorial types in a smooth complex projective surface $X$.
\end{rmk}

\section{Bijection between well-placed unicurves and exceptional curves}\label{sec:looijenga}

We now fix a uninodal anticanonical curve $\calN \subset X$, and we relate the curves in $X$ which are (globally) well-placed with respect to $\calN$ to curves in the surfaces obtained from $X$ by repeatedly blowing up nodes.
After recalling some basic notions about uninodal Looijenga pairs in \S\ref{sec:corner_blowups}, we explain in \S\ref{sec:resolved_classes} how corner blowups resolve the cusp of a well-placed curve.
The main result is Proposition~\ref{lem:unicurves_are_exceptional} in \S\ref{sec:proper_transforms}, a variant of \cite[Prop.~4.2.1]{sesqui}, which identifies well-placed unicurves in $X$ with exceptional curves in iterated corner blowups of $X$ which are not components of the reduced total transform of $\calN$.
Note that this whole section takes place in the algebraic category.

\subsection{Uninodal Looijenga pairs}\label{sec:corner_blowups}

Here we fix our conventions for Looijenga pairs, mostly following \cite[\S4.1]{sesqui}, and we determine which surfaces admit a uninodal anticanonical curve.

\begin{definition}[{\cite[\S4.1]{sesqui}, cf.~\cite[Def.~1.1]{gross2015mirror}}]
A \hl{Looijenga pair} $(X, D)$ is a smooth complex projective surface $X$ together with a connected nodal anticanonical divisor $D$ with at least one node.
It is \hl{uninodal} if $D$ has exactly one node, or equivalently if $D$ is irreducible.
\end{definition}

\NI For a uninodal Looijenga pair we usually write $\calN$ for $D$.
A \hl{corner blowup} of $(X,D)$ is the blowup of $X$ at a node of $D$, with $D$ replaced by its reduced total transform (cf.~\cite[Def.~1.2]{gross2015mirror}).
An \hl{edge blowup} is defined in the same way, except that we blow up a smooth point of $D$ and replace $D$ by its proper transform (see \cite[\S4.1]{sesqui}, and also \cite[\S3.1]{siegel_lesmarecottes}).
In both cases the result is again a Looijenga pair, and by a component of $D$ we will always mean an irreducible component.
Given an iterated corner blowup $\wt{X}$ of $(X,D)$, we will denote by $\wt{D} \subset \wt{X}$ the reduced total transform of $D$, so that $(\wt{X},\wt{D})$ is the resulting Looijenga pair, and in the uninodal case we write $\wt{\calN}$ in place of $\wt{D}$.
In the literature on Looijenga pairs, $D$ is often called the boundary of $(X,D)$ (see e.g. \cite[\S2]{gross2015moduli}).

Recall that an exceptional curve in a smooth complex projective surface $Y$ is a smooth rational curve with self-intersection number $-1$, or equivalently, by the adjunction formula, with $c_1 = 1$ (see Convention~\ref{conv:one_zero}).
A homology class $B \in H_2(Y;\Z)$ is a symplectic exceptional class with respect to some K\"ahler form on $Y$ if and only if it is one with respect to any K\"ahler form (see \S\ref{sec:sesquitypes} and \cite[\S4.4]{cusps_and_ellipsoids}).
Note that the class of an algebraic exceptional curve is a symplectic exceptional class, since the curve itself is a symplectic exceptional curve for any K\"ahler form.

The following lemma characterizes the surfaces to which Theorems~\ref{thm:uni_are_wp} and~\ref{thm:quiver} apply.
Its proof reduces to the minimal rational surfaces by blowing down exceptional curves.

\begin{lemma}\label{lem:classification}
Let $X$ be a smooth complex projective surface without smooth rational $(-2)$-curves.
Then $X$ admits a uninodal anticanonical curve if and only if $X$ is either
\begin{enumerate}
\item[\textup{(1)}] a del Pezzo surface of degree at least $2$, or
\item[\textup{(2)}] the blowup of $\C P^2$ at $k \geq 8$ distinct smooth points of an irreducible nodal cubic.
\end{enumerate}
\end{lemma}

\begin{proof}
Suppose first that $X$ admits a uninodal anticanonical curve $\calN$.
Then $X$ is rational (see \cite[\S1]{gross2015moduli}), and any exceptional curve $E \subset X$ meets $\calN$ once, transversely, at a smooth point, since $E \cdot \calN = c_1([E]) = 1$.
Blowing down $E$ therefore gives a surface which again has a uninodal anticanonical curve and no smooth rational $(-2)$-curves (such a curve would be disjoint from the anticanonical curve, hence from the point blown up, and would lift to $X$), and by iterating this procedure we eventually arrive at a minimal rational surface, i.e. $\C P^2$ or a Hirzebruch surface $F_n$ with $n \neq 1$ (cf.~\cite[Thm.~2.4]{friedman2015geometry}).
Here we must have $n = 0$, since for $n \geq 2$ the negative section of $F_n$ is either a smooth rational $(-2)$-curve or a curve other than the anticanonical curve which has negative intersection number with it, which is impossible.
Since a blowup of $\C P^1 \times \C P^1$ at one or more points is also a blowup of $\C P^2$, it follows that $X$ is either $\C P^1 \times \C P^1$ or the blowup of $\C P^2$ at $k$ smooth points of an irreducible nodal cubic, and these points are distinct, since otherwise $X$ would contain a smooth rational $(-2)$-curve.
In the latter case, if $k \geq 8$ then we are in case (2).
Otherwise we have $\calN \cdot \calN \geq 2$.
Since $X$ is rational, the intersection form on $H_2(X;\R)$ has signature $(1,b_2(X)-1)$, so an irreducible curve $C$ which is disjoint from $\calN$ would have $C \cdot C < 0$.
Since $c_1([C]) = C \cdot \calN = 0$, the adjunction formula would then make $C$ a smooth rational $(-2)$-curve, which is impossible.
Hence $\calN$ meets every curve positively, so that $\calN$ is ample by the Nakai-Moishezon criterion and we are in case (1).

Conversely, in case (2) the proper transform of the cubic is a uninodal anticanonical curve.
In case (1), blowing up general points gives a del Pezzo surface of degree $2$, and as above a uninodal anticanonical curve on it descends to $X$, so we can assume that $X$ has degree $2$.
Then the sections of $-K_X$ define a double cover $X \to \C P^2$ branched along a smooth quartic curve (see \cite[(21)]{Kol}), and the preimage of a general tangent line to the quartic is a uninodal anticanonical curve (cf.\ the proof of \cite[Thm.~2.1]{avilov2024coregularity}).
\end{proof}

\begin{rmk}\label{rmk:classification_cases}\label{rmk:special_degree_1}
For every $k \geq 0$, the blowup of $\C P^2$ at $k$ smooth points of a fixed irreducible nodal cubic has no smooth rational $(-2)$-curves as long as the points are very general on the cubic (cf.~\cite[Cor.~3.5]{gross2015moduli}), so case (2) of Lemma~\ref{lem:classification} occurs for every $k \geq 8$.
Note that for $k \geq 9$ the points cannot be general in $\C P^2$, since the unique cubic through nine general points is smooth.
For $k = 8$ such an $X$ is a del Pezzo surface of degree $1$.
A del Pezzo surface has no smooth rational $(-2)$-curves, since $-K_X$ is ample, and one of degree $1$ admits a uninodal anticanonical curve unless it is of the form $w^2 = z^3 + f_6(x,y)$ in $\mathbb{P}(1,1,2,3)$, with $f_6$ a squarefree binary sextic (see \cite[Prop.~1.1, Rem.~3.9 and Table~2]{loginov2026coregularity}).
\end{rmk}

\subsection{Resolving the cusp at the node}\label{sec:resolved_classes}

Let $(X,\calN)$ be a uninodal Looijenga pair with node $\pp$, and fix an ordering $\Ddiv_1,\Ddiv_2$ of the two branches of $\calN$ at $\pp$.
These form a spanning pair at $\pp$ (recall Definition~\ref{defn:spanning_pair}), and we will say that a curve in $X$ is \hl{$(p,q)$-well-placed} if it is locally $(p,q)$-well-placed with respect to $(\Ddiv_1,\Ddiv_2)$ (recall Definition~\ref{defn:well_placed_germs} and Convention~\ref{conv:well_placed_germs}).
For curves $C$ with $c_1([C]) = p + q$, which are the ones of interest to us, this is the notion of well-placed curve from \cite[\S3]{sesqui}.
From now on, whenever we consider a uninodal Looijenga pair, we implicitly fix an ordering of the two branches at its node, without mentioning it in our statements.

Fix coprime integers $p,q \geq 1$.
Recall from \S\ref{sec:resolution_pairing} that the cusp of a $(p,q)$-well-placed curve is resolved by a sequence of blowups which depends only on $(p,q)$ and on the ordered pair $(\Ddiv_1,\Ddiv_2)$, and here each of them is centered at a node of the reduced total transform of $\calN$, i.e. is a corner blowup.
Let $\pi_{p,q} \colon \wt{X}_{p,q} \to X$ denote the resulting iterated corner blowup, and let $F_{p,q} \subset \wt{X}_{p,q}$ denote the exceptional curve of its last blowup.
The proper transform of a $(p,q)$-well-placed curve $C$ then meets the preimage of $\pp$ in a single point of $F_{p,q}$, which is not a node of $\wt{\calN} \subset \wt{X}_{p,q}$, and it is smooth and transverse to $F_{p,q}$ there.
If moreover $c_1([C]) = p + q$, then it meets $\wt{\calN}$ nowhere else, since in that case $C$ meets $\calN$ only at $\pp$.
For $(p,q) = (1,0)$ we put $\wt{X}_{1,0} := X$ and $F_{1,0} := \calN$.

\begin{definition}\label{defn:resolves}
An iterated corner blowup $\wt{X} \to X$ of $(X,\calN)$ \hl{resolves $(p,q)$-cusps} if it factors through $\pi_{p,q}$, i.e. if $\wt{X}$ is obtained from $\wt{X}_{p,q}$ by further corner blowups.
In this case we continue to write $F_{p,q}$ for the proper transform of $F_{p,q}$ in $\wt{X}$.
For a candidate sesquitype $T = (p,q;A)$, we will also say that $\wt{X}$ \hl{resolves $T$} if it resolves $(p,q)$-cusps.
\end{definition}

\NI Note that every iterated corner blowup resolves $(1,0)$-cusps, and that further corner blowups do not affect the proper transform of a $(p,q)$-well-placed curve once its cusp is resolved, since this proper transform then misses the nodes of $\wt{\calN}$.

Since we will want to read off the cusp of a curve in $X$ from the component of $\wt{\calN}$ which its proper transform meets (see Proposition~\ref{lem:unicurves_are_exceptional}), it will be convenient to describe these components in the language of toric geometry.
Near $\pp$ the pair $(X,\calN)$ looks like $\C^2$ with its two coordinate axes, and iterated corner blowups are toric blowups in this local model.
In terms of fans, we start with the first quadrant in $\R^2$, whose two rays are generated by $(1,0)$ and $(0,1)$ and correspond to $\Ddiv_1$ and $\Ddiv_2$, and each corner blowup inserts the ray generated by the sum of the primitive generators of two adjacent rays (see e.g. \cite[Prop.~3.3.15]{cox2011toric}, and in terms of moment polygons, the rays are generated by the inward normals to the edges and a corner blowup cuts off a corner).
Each component of $\wt{\calN}$ which is contracted to $\pp$ thus corresponds to a ray, whose primitive generator $(r,s)$ has coprime entries $r,s \geq 1$.
For instance, for $(p,q) = (3,2)$ the blowups of $\pi_{3,2}$ insert the rays generated by $(1,1)$, $(2,1)$ and $(3,2)$ in this order (see \cite[Fig.~3.1.1]{mcduff2024singular} for the corresponding moment map pictures).

\begin{lemma}\label{lem:components_of_N}
Let $\wt{X}$ be an iterated corner blowup of $(X,\calN)$.
Then the components of $\wt{\calN}$ which are contracted to $\pp$ are the curves $F_{r,s}$ for those coprime $r,s \geq 1$ such that $\wt{X}$ resolves $(r,s)$-cusps, and $F_{r,s}$ corresponds to the ray generated by $(r,s)$.
Moreover, if $x_1,x_2$ are local equations for $\Ddiv_1,\Ddiv_2$ at $\pp$, then their pullbacks vanish along $F_{r,s}$ to orders $r$ and $s$ respectively.
\end{lemma}

\NI The rough idea is that the blowups of $\pi_{r,s}$ are exactly those needed to insert the ray generated by $(r,s)$, as one sees by running the Euclidean algorithm on $(r,s)$, while the orders of vanishing of $x_1$ and $x_2$ along a toric divisor are the entries of the primitive generator of its ray (see e.g. \cite[Prop.~4.1.2]{cox2011toric}).
Since any two iterated corner blowups of $(X,\calN)$ are dominated by a third, obtained by blowing up the centers of both, we can always resolve finitely many cusp types at once.

\begin{definition}\label{defn:resolved_class}
Let $T = (p,q;A)$ be a candidate sesquitype in $X$, and let $\pi \colon \wt{X} \to X$ be an iterated corner blowup of $(X,\calN)$ which resolves $T$.
The \hl{resolved class} of $T$ is
\[
\wt{A} := \pi^* A - \sum_j \mu_j e_j \in H_2(\wt{X};\Z),
\]
where $e_j$ is the class of the total transform of the exceptional curve of the $j$th blowup of $\pi$, and $\mu_j$ is the multiplicity of the proper transform of a locally $(p,q)$-well-placed germ at the center of the $j$th blowup.
\end{definition}

\NI Here $\mu_j = 0$ unless the $j$th blowup is one of those of $\pi_{p,q}$, and in particular $\wt{A} = \pi^* A$ if $(p,q) = (1,0)$.
By construction, the proper transform of a $(p,q)$-well-placed curve in the class $A$ lies in the class $\wt{A}$.
We record the following properties of the resolved class for later purposes.

\begin{lemma}\label{lem:resolved_class_numerics}
Let $T = (p,q;A)$ be a candidate sesquitype in $X$, and let $(\wt{X},\wt{\calN})$ be an iterated corner blowup of $(X,\calN)$ which resolves $T$.
Then we have
\begin{itemize}
\item $c_1(\wt{A}) = 1$,
\item $\wt{A} \cdot \wt{A} = A \cdot A - pq$,
\item $\wt{A} \cdot [F_{p,q}] = 1$, and $\wt{A} \cdot [D] = 0$ for every other component $D$ of $\wt{\calN}$.
\end{itemize}
In particular, we have $\wt{A} \cdot \wt{A} = -1$ if and only if $A \cdot A - pq + 1 = 0$.
\end{lemma}

\NI The first two items follow from \eqref{eq:resolution_weights} and $c_1(A) = p+q$.
As for the last one, if $p,q \geq 1$ then for a component $D$ of $\wt{\calN}$ which is contracted to $\pp$, $\wt{A} \cdot [D]$ is the intersection number of $D$ with the proper transform of a locally $(p,q)$-well-placed germ, which meets the preimage of $\pp$ only on $F_{p,q}$, once and transversely (recall \S\ref{sec:resolution_pairing}, and cf.~\cite[Lem.~4.1.3]{cusps_and_ellipsoids}), while if $(p,q) = (1,0)$ then $\wt{A} = \pi^*A$ pairs trivially with every such $D$.
In both cases the pairing with the proper transform of $\calN$ then follows from the first item, since $\wt{\calN}$ is anticanonical.
We leave the details to the interested reader.

\subsection{Proper transforms of well-placed curves}\label{sec:proper_transforms}

The following proposition says roughly that after enough corner blowups, well-placed curves become curves which meet $\wt{\calN}$ transversely in a single point (see also the discussion before \cite[Cor.~8]{Kol} for a closely related description).
Its proof combines Lemmas~\ref{lem:components_of_N} and~\ref{lem:resolved_class_numerics}.

\needspace{8\baselineskip}
\begin{prop}[{cf.~\cite[Prop.~4.2.1]{sesqui}}]\label{lem:unicurves_are_exceptional}
Let $(\wt{X},\wt{\calN})$ be an iterated corner blowup of $(X,\calN)$.
Then taking proper transforms gives a bijection between
\begin{itemize}
\item rational curves $C \subset X$ which are $(p,q)$-well-placed and satisfy $c_1([C]) = p + q$, for some $(p,q)$ such that $\wt{X}$ resolves $(p,q)$-cusps, and
\item rational curves $Z \subset \wt{X}$ which are not components of $\wt{\calN}$ and satisfy $Z \cdot \wt{\calN} = 1$.
\end{itemize}
Under this bijection, $Z$ meets $\wt{\calN}$ on $F_{p,q}$, and it lies in the resolved class of $(p,q;[C])$.
Moreover, $C$ is a $(p,q)$-unicurve if and only if $Z$ is an exceptional curve, and every exceptional curve in $\wt{X}$ which is not a component of $\wt{\calN}$ arises in this way.
\end{prop}

\begin{proof}
Let $C$ be as in the first item, and put $A := [C]$.
If $p,q \geq 1$, then $C$ has a single branch through $\pp$, and it meets $\calN$ nowhere else, since its contact orders at $\pp$ already account for $C \cdot \calN = p + q$.
If $(p,q) = (1,0)$, then $C$ misses $\pp$ and meets $\calN$ once, transversely, at a smooth point.
In both cases, its proper transform $Z$ lies in the class $\wt{A}$ and meets $\wt{\calN}$ in a single point of $F_{p,q}$, transversely, and hence we have $Z \cdot \wt{\calN} = 1$.

Conversely, let $Z$ be as in the second item.
Since $Z \cdot \wt{\calN} = 1$, the two curves meet in a single point, transversely, and by Lemma~\ref{lem:components_of_N} this point lies on $F_{p,q}$ for a unique $(p,q)$ such that $\wt{X}$ resolves $(p,q)$-cusps (recall that $F_{1,0}$ is the proper transform of $\calN$).
Let $C \subset X$ be the image of $Z$.
If $(p,q) = (1,0)$, then $C$ misses $\pp$ and we have $c_1([C]) = C \cdot \calN = 1$.
Otherwise $C$ meets $\calN$ only at $\pp$, in a single branch, and since the pullbacks of the local equations $x_1$ and $x_2$ of $\Ddiv_1$ and $\Ddiv_2$ vanish along $F_{p,q}$ to orders $p$ and $q$, this branch has contact orders $p$ and $q$ with $\Ddiv_1$ and $\Ddiv_2$ respectively.
It follows that $C$ is $(p,q)$-well-placed, and that $c_1([C]) = C \cdot \calN = p + q$.
Evidently these two constructions are inverse to each other.

Now $Z$ is a rational curve with $c_1([Z]) = Z \cdot \wt{\calN} = 1$, so by the adjunction formula it is an exceptional curve if and only if $Z \cdot Z = -1$.
By Lemma~\ref{lem:resolved_class_numerics} this holds if and only if $A \cdot A - pq + 1 = 0$, i.e. if and only if $C$ is a $(p,q)$-unicurve.
Finally, an exceptional curve $E \subset \wt{X}$ which is not a component of $\wt{\calN}$ has $E \cdot \wt{\calN} = c_1([E]) = 1$, so it is as in the second item.
\end{proof}

\section{\texorpdfstring{Theorem~\ref{thm:uni_are_wp}: symplectic unitypes are algebraic}{Theorem A: symplectic unitypes are algebraic}}\label{sec:unitypes_algebraic}\label{sec:unitypes_to_classes}\label{sec:exceptional_classes}\label{sec:proof_thm_A}

The main goal of this section is to prove Theorem~\ref{thm:uni_are_wp}, in the more general form of Theorem~\ref{thm:unitypes_exceptional}, using the following basic outline.
\begin{enumerate}
\item[\textup{(1)}] Resolve the cusp of a well-placed $J$-holomorphic unicurve in an iterated corner blowup $\wt{X}$, which gives a symplectic exceptional class in $\wt{X}$ (see Lemma~\ref{lem:unitype_exceptional_class}).
\item[\textup{(2)}] Represent this class by an exceptional curve for the integrable complex structure of $\wt{X}$ (see Lemma~\ref{lem:exceptional_class_curve}).
\item[\textup{(3)}] Blow down again to obtain an algebraic unicurve in $X$, which has the same combinatorial type as the $J$-holomorphic unicurve we started with (see Proposition~\ref{lem:unicurves_are_exceptional}).
\end{enumerate}
\NI We carry out the first two steps in \S\ref{sec:exceptional_classes_blowups}, and in \S\ref{sec:criterion_algebraic} we combine them with the third to prove Theorem~\ref{thm:unitypes_exceptional}.
Only the second step uses that $X$ contains no smooth rational $(-2)$-curves, and for an arbitrary uninodal Looijenga pair, Theorem~\ref{thm:unitypes_exceptional} says that a symplectic unitype $(p,q;A)$ is algebraic if and only if $A$ pairs nonnegatively with every such curve.
In \S\ref{sec:exceptional_curve_of_unitype} we deduce that, in the absence of such curves, the unitypes in $X$ correspond bijectively to the exceptional curves in iterated corner blowups of $(X,\calN)$ which are not components of the reduced total transform of $\calN$, in such a way that the resolution pairing becomes the intersection number.

\subsection{Symplectic exceptional classes in corner blowups}\label{sec:exceptional_classes_blowups}

Throughout this section, $(X,\calN)$ is a uninodal Looijenga pair with node $\pp$ (recall from \S\ref{sec:resolved_classes} that the two branches of $\calN$ at $\pp$ are ordered).
The first step of the above outline is the following lemma.

\begin{lemma}[{cf.~\cite[Thm.~G]{cusps_and_ellipsoids}}]\label{lem:unitype_exceptional_class}
Let $T = (p,q;A)$ be a symplectic unitype in $X$, and let $\wt{X}$ be an iterated corner blowup of $(X,\calN)$ which resolves $T$.
Then the resolved class $\wt{A}$ is a symplectic exceptional class.
\end{lemma}

\NI The basic idea is that for $p,q \geq 1$ the proper transform in $\wt{X}$ of a $J$-holomorphic unicurve of combinatorial type $T$ which is locally $(p,q)$-well-placed with respect to the two branches of $\calN$ at $\pp$ (see Proposition~\ref{prop:well_placed_J}) is a symplectically embedded sphere in the class $\wt{A}$ (see Remarks~\ref{rmk:nc_resolution} and~\ref{rmk:res_pairing_J}), with $\wt{A} \cdot \wt{A} = -1$ by Lemma~\ref{lem:resolved_class_numerics}.
Here the corner blowups of $\wt{X}$ are performed with respect to $J$, and the symplectic form is obtained from a K\"ahler form on $X$ by blowups of sufficiently small size, as in the proof of \cite[Thm.~G]{cusps_and_ellipsoids} (see also the discussion after \cite[Not.~4.2.2]{cusps_and_ellipsoids}).
For $(p,q) = (1,0)$ we can simply lift a symplectic exceptional curve in the class $A$ which misses $\pp$.

A priori, since the integrable complex structure of $\wt{X}$ is far from generic, a symplectic exceptional class might be represented only by a reducible algebraic curve.
The next lemma, which is the main algebraic input of this section, shows that this cannot occur provided that the class pairs nonnegatively with the components of $\wt{\calN}$ and with the smooth rational $(-2)$-curves disjoint from it.

\begin{lemma}\label{lem:exceptional_class_curve}
Let $(\wt{X},\wt{\calN})$ be an iterated corner blowup of $(X,\calN)$, and let $B \in H_2(\wt{X};\Z)$ be a symplectic exceptional class.
Suppose that we have $B \cdot [D] \geq 0$ for every component $D$ of $\wt{\calN}$, and $B \cdot [R] \geq 0$ for every smooth rational $(-2)$-curve $R \subset \wt{X}$ which is disjoint from $\wt{\calN}$.
Then $B$ is the class of an algebraic exceptional curve in $\wt{X}$ which is not a component of $\wt{\calN}$.
\end{lemma}

\NI Note that the second condition is vacuous if $X$ contains no smooth rational $(-2)$-curves, since a curve in $\wt{X}$ which is disjoint from $\wt{\calN}$ maps isomorphically onto a curve in $X$ with the same self-intersection number.

\begin{proof}[Proof of Lemma~\ref{lem:exceptional_class_curve}]
By \cite[Lem.~4.4.3]{cusps_and_ellipsoids}, the class $B$ is represented by a stable map for the integrable complex structure of $\wt{X}$, so we have $B = \sum_i a_i [Z_i]$ for some distinct irreducible algebraic curves $Z_i \subset \wt{X}$ and integers $a_i \geq 1$.
Since $\sum_i a_i \, B \cdot [Z_i] = B \cdot B = -1$, we must have $B \cdot [Z] < 0$ for some component $Z = Z_i$.
We then have
\begin{align*}
B \cdot [Z] = a_i \, (Z \cdot Z) + \sum_{j \neq i} a_j \, (Z_j \cdot Z) \geq a_i \, (Z \cdot Z),
\end{align*}
and hence $Z \cdot Z < 0$.
Since $B \cdot [Z] < 0$ while $B$ pairs nonnegatively with every component of $\wt{\calN}$, $Z$ is not one of these components, so we have $c_1([Z]) = Z \cdot \wt{\calN} \geq 0$.
By the adjunction formula, $Z \cdot Z - c_1([Z])$ is even and at least $-2$, with equality exactly when $Z$ is smooth and rational.
Thus $Z$ is smooth and rational, and either $Z \cdot Z = -1$ and $c_1([Z]) = 1$, or $Z \cdot Z = -2$ and $c_1([Z]) = 0$ (cf.~\cite[Lem.~4.5]{friedman2015geometry}).
In the latter case $Z$ is a smooth rational $(-2)$-curve which is disjoint from $\wt{\calN}$, and this contradicts our hypothesis, since $B \cdot [Z] < 0$.
We conclude that $Z$ is an exceptional curve.

It remains to show that $[Z] = B$.
For a generic tame almost complex structure on $\wt{X}$, every symplectic exceptional class is represented by an embedded pseudoholomorphic sphere (see \cite[Lem.~4.4.3]{cusps_and_ellipsoids}), so by positivity of intersections any two distinct such classes have nonnegative intersection number (see also \cite[Lem.~3.5(3)]{li2001uniqueness}).
Since $[Z]$ is the class of an algebraic exceptional curve, it is one of these classes (recall \S\ref{sec:corner_blowups}), and since $B \cdot [Z] < 0$ it follows that $[Z] = B$, as needed.
\end{proof}

\subsection{A criterion for symplectic unitypes to be algebraic}\label{sec:criterion_algebraic}

Combining Proposition~\ref{lem:unicurves_are_exceptional} with Lemmas~\ref{lem:unitype_exceptional_class} and~\ref{lem:exceptional_class_curve}, we obtain the following criterion, which extends Theorem~\ref{thm:uni_are_wp} to surfaces with smooth rational $(-2)$-curves.

\begin{thm}\label{thm:unitypes_exceptional}
Let $(X,\calN)$ be a uninodal Looijenga pair, and let $T = (p,q;A)$ be a symplectic unitype in $X$.
Then $T$ is an algebraic unitype if and only if we have $A \cdot [R] \geq 0$ for every smooth rational $(-2)$-curve $R \subset X$.
\end{thm}

\NI The main step in the proof is the following lemma, which shows moreover that every algebraic unitype $(p,q;A)$ in $X$ is represented by a unique algebraic unicurve which is $(p,q)$-well-placed with respect to $\calN$.

\begin{lemma}\label{lem:well_placed_representative}
Let $(X,\calN)$ be a uninodal Looijenga pair, and let $T = (p,q;A)$ be a symplectic unitype in $X$ such that $A \cdot [R] \geq 0$ for every smooth rational $(-2)$-curve $R \subset X$.
Then there is a unique $(p,q)$-well-placed algebraic unicurve $C_T \subset X$ in the class $A$.
\end{lemma}

\begin{proof}
Let $\pi \colon \wt{X} \to X$ be an iterated corner blowup of $(X,\calN)$ which resolves $T$.
By Lemma~\ref{lem:unitype_exceptional_class}, the resolved class $\wt{A}$ is a symplectic exceptional class, and by Lemma~\ref{lem:resolved_class_numerics} it pairs nonnegatively with every component of $\wt{\calN}$.
Moreover, as noted after Lemma~\ref{lem:exceptional_class_curve}, a smooth rational $(-2)$-curve in $\wt{X}$ which is disjoint from $\wt{\calN}$ maps isomorphically onto a smooth rational $(-2)$-curve $R \subset X$, and its intersection number with $\wt{A}$ is $A \cdot [R] \geq 0$, since $\wt{\calN}$ contains every curve contracted by $\pi$.
Lemma~\ref{lem:exceptional_class_curve} therefore shows that $\wt{A}$ is the class of an algebraic exceptional curve $Z \subset \wt{X}$ which is not a component of $\wt{\calN}$.
Note that $Z$ is the only irreducible curve in the class $\wt{A}$, since it has negative self-intersection number.
By Proposition~\ref{lem:unicurves_are_exceptional}, $Z$ is the proper transform of a well-placed algebraic unicurve $C_T \subset X$, and since $Z$ meets the component $F_{p,q}$ of $\wt{\calN}$ and we have $[C_T] = \pi_*\wt{A} = A$, this curve is a $(p,q)$-well-placed $(p,q)$-unicurve in the class $A$.
It is the only one, since the proper transform of any such curve is an irreducible curve in the class $\wt{A}$, and hence coincides with $Z$.
\end{proof}

\begin{proof}[Proof of Theorem~\ref{thm:unitypes_exceptional}]
If $A \cdot [R] \geq 0$ for every smooth rational $(-2)$-curve $R \subset X$, then $T$ is algebraic by Lemma~\ref{lem:well_placed_representative}.
Conversely, suppose that $T$ is an algebraic unitype, represented by an algebraic unicurve $C$, and let $R \subset X$ be a smooth rational $(-2)$-curve.
Then $C$ is an irreducible curve different from $R$, since $c_1([C]) = p + q \geq 1$ whereas $c_1([R]) = 0$ by the adjunction formula, and hence we have $A \cdot [R] = C \cdot R \geq 0$.
\end{proof}

\begin{proof}[Proof of Theorem~\ref{thm:uni_are_wp}]
Every algebraic unitype is a symplectic unitype (see Remark~\ref{rmk:alg_vs_symp}).
Conversely, since $X$ contains no smooth rational $(-2)$-curves, every symplectic unitype in $X$ is algebraic by Theorem~\ref{thm:unitypes_exceptional}, applied to any uninodal anticanonical curve $\calN \subset X$.
\end{proof}

\NI The following example shows that Theorem~\ref{thm:uni_are_wp} fails without its hypothesis on smooth rational $(-2)$-curves.

\begin{example}\label{ex:collinear}
Let $X_0$ be the blowup of $\C P^2$ at three collinear points which are smooth points of an irreducible nodal cubic, so that the proper transform of the cubic is a uninodal anticanonical curve in $X_0$, and let $L$ and $E_1,E_2,E_3$ be the classes of a line and of the exceptional curves.
The proper transform $R$ of the line through the three points is a smooth rational $(-2)$-curve in the class $L - E_1 - E_2 - E_3$, which meets the exceptional curve over the third point transversely in one point.
Smoothing this intersection gives a symplectically embedded sphere in the class $L - E_1 - E_2$ for any K\"ahler form on $X_0$, so $(1,0;L-E_1-E_2)$ is a symplectic unitype.
However, by Theorem~\ref{thm:unitypes_exceptional} it is not an algebraic one, since $(L - E_1 - E_2) \cdot [R] = -1$.
The same happens for the Hirzebruch surface $F_2$, which is diffeomorphic to $\C P^1 \times \C P^1$.
If $S$ and $F$ denote the classes of its $(-2)$-curve and of a fiber, then smoothing the intersection point of these two curves shows that $(1,1;S+F)$ is a symplectic unitype (see \cite[\S3]{mcduff_symington1996}), but it is not an algebraic one, since $(S+F) \cdot S = -1$, so that any algebraic curve in this class contains the $(-2)$-curve.
\end{example}

\subsection{The exceptional curve of a unitype}\label{sec:exceptional_curve_of_unitype}

Now suppose, as in Theorem~\ref{thm:uni_are_wp}, that $X$ contains no smooth rational $(-2)$-curves.
Then the hypothesis of Lemma~\ref{lem:well_placed_representative} holds for every unitype $T = (p,q;A)$ in $X$, so $T$ is represented by a unique $(p,q)$-well-placed algebraic unicurve $C_T$.
Hence $T \mapsto C_T$ is a bijection from the unitypes in $X$ to the algebraic curves in $X$ which are $(p,q)$-well-placed $(p,q)$-unicurves for some $(p,q)$, with inverse $C \mapsto (p,q;[C])$.
Given an iterated corner blowup $\wt{X}$ of $(X,\calN)$ which resolves $T$, we denote by $Z_T \subset \wt{X}$ the proper transform of $C_T$.
Composing the above bijection with the one of Proposition~\ref{lem:unicurves_are_exceptional}, which takes a curve to its proper transform, and using Lemma~\ref{lem:res_pairing_blowup} for the intersection numbers, we obtain the following corollary.

\needspace{8\baselineskip}
\begin{cor}\label{cor:unitypes_exceptional_curves}
Let $(X,\calN)$ be a uninodal Looijenga pair such that $X$ contains no smooth rational $(-2)$-curves, and let $(\wt{X},\wt{\calN})$ be an iterated corner blowup of $(X,\calN)$.
Then $T \mapsto Z_T$ is a bijection from the unitypes in $X$ which $\wt{X}$ resolves to the exceptional curves in $\wt{X}$ which are not components of $\wt{\calN}$.
Moreover, for any two distinct such unitypes $T$ and $T'$ we have
\[
T \resprod T' = Z_T \cdot Z_{T'}.
\]
\end{cor}

\begin{proof}
By Proposition~\ref{lem:unicurves_are_exceptional}, for every unitype $T$ in $X$ which $\wt{X}$ resolves, $Z_T$ is an exceptional curve which is not a component of $\wt{\calN}$.
Conversely, let $E \subset \wt{X}$ be such a curve.
By the same proposition, $E$ is the proper transform of a $(p,q)$-well-placed algebraic $(p,q)$-unicurve $C \subset X$, where $F_{p,q}$ is the component of $\wt{\calN}$ which $E$ meets.
Then $T := (p,q;[C])$ is a unitype which $\wt{X}$ resolves, and we have $C = C_T$ by the uniqueness in Lemma~\ref{lem:well_placed_representative}, and hence $E = Z_T$.
Moreover, $T$ is uniquely determined by $E$, since $(p,q)$ is determined by this component and $[C]$ is the class of the image of $E$ in $X$.

As for the last claim, since $C_T$ and $C_{T'}$ are locally well-placed with respect to the same spanning pair, the blowup centers of their joint normal crossings resolution are among those of $\wt{X} \to X$.
The remaining centers do not lie on the proper transforms of $C_T$ and $C_{T'}$, so they do not affect their intersection number, and the claim follows from Lemma~\ref{lem:res_pairing_blowup}.
\end{proof}

\NI In particular, for distinct unitypes $T$ and $T'$ we have $T \resprod T' \geq 0$ (cf.\ Proposition~\ref{prop:pairing_nonneg}), with equality if and only if the exceptional curves $Z_T$ and $Z_{T'}$ are disjoint.
Note also that these bijections are compatible with further corner blowups, since $Z_T$ in a corner blowup of $\wt{X}$ is the proper transform of $Z_T \subset \wt{X}$.
Hence the unitypes in $X$ correspond bijectively to the exceptional curves in iterated corner blowups of $(X,\calN)$ which are not components of $\wt{\calN}$, where two such curves in different iterated corner blowups are identified if they have the same proper transform in an iterated corner blowup which dominates both.

\section{The toric model graph}\label{sec:toric_model_graph}

In this section we introduce the toric model graph $\Gatm(X,D)$ of a generic Looijenga pair $(X,D)$, whose vertices are the toric models of $(X,D)$ up to equivalence and whose edges are the elementary transformations between them.
It serves as an intermediary in the proof of Theorem~\ref{thm:quiver}, where we identify it with the unitype graph in \S\ref{sec:unitype_graph}, in the uninodal case, and with a cluster exchange graph in \S\ref{sec:thm_B}.
We recall toric models in \S\ref{sec:toric_models} and elementary transformations in \S\ref{sec:elementary}, following \cite[\S1]{gross2015mirror} and \cite[\S3.4.4]{hacking_keating_2022}, and in \S\ref{sec:toric_models_from_curves} we describe $\Gatm(X,D)$ in terms of disjoint exceptional curves.

\subsection{Toric models}\label{sec:toric}\label{sec:toric_models}

A \hl{toric pair} $(V^{\mathrm{tor}}, D^{\mathrm{tor}})$ is a smooth compact toric surface with its toric boundary divisor, and an \hl{edge toric pair} (cf.~\cite[Terminology~3.9]{siegel_lesmarecottes}) is obtained from a toric pair by finitely many edge blowups, i.e. by repeatedly blowing up a smooth point of the divisor and replacing the divisor by its proper transform (recall \S\ref{sec:corner_blowups}).
Roughly, a toric model presents a Looijenga pair, after corner blowups, as a toric pair blown up at smooth points of its toric boundary.

\begin{definition}[{cf.~\cite[Def.~1.2]{gross2015mirror} and \cite[Def.~2.2]{hacking_keating_2022}}]
A \hl{toric model} $\tormod$ of a Looijenga pair $(X,D)$ is a diagram
\[
(V^{\mathrm{tor}}, D^{\mathrm{tor}}) \xleftarrow{\ \pi_e\ } (\wt{X}, \wt{D}) \xrightarrow{\ \pi_c\ } (X, D),
\]
where $(V^{\mathrm{tor}}, D^{\mathrm{tor}})$ is a toric pair, $\pi_c$ is the blowdown map of finitely many corner blowups of $(X,D)$, and $\pi_e$ is the blowdown map of finitely many edge blowups of $(V^{\mathrm{tor}}, D^{\mathrm{tor}})$.
\end{definition}

\NI More explicitly, $(\wt{X}, \wt{D})$ is obtained by blowing up a node of $D$, then a node of its reduced total transform, and so on, finitely many times.

Note that $(\wt{X},\wt{D})$ is an edge toric pair, where the center of an edge blowup may be infinitely near, i.e. it may lie on the exceptional curve of an earlier one.
Conversely, every edge toric pair $(X,D)$ has a toric model with $\wt{X} = X$, i.e. one without corner blowups.

Since $\pi_e$ only blows up points over $D^{\mathrm{tor}}$ and $\pi_c$ is an isomorphism over $X \setminus D$, the map $\pi_c \circ \pi_e^{-1}$ identifies the torus $V^{\mathrm{tor}} \setminus D^{\mathrm{tor}} \cong (\C^*)^2$ with an open subset of $X \setminus D$, which we call the \hl{toric chart} of $\tormod$ (we will also refer to it simply as the torus of $\tormod$ when we use its characters or coordinates).
In the approach of Gross, Hacking and Keel to cluster varieties, toric charts play the role of cluster charts (cf.~\cite[\S5]{GHK_cluster} for the case of surfaces), and we return to this at the end of \S\ref{sec:elementary}.

\begin{thm}[{\cite[Prop.~1.3]{gross2015mirror}}]\label{thm:toric_models_exist}
Every Looijenga pair has a toric model.\footnote{Here $X$ is rational, as \cite[Def.~1.1]{gross2015mirror} requires, since $D$ is connected (see \cite[\S1]{gross2015moduli}).}
\end{thm}

A \hl{corner blowup} of a toric model blows up a node of $\wt{D}$ and the corresponding node of $D^{\mathrm{tor}}$ (this is called a toric blowup in \cite[Def.~3.23]{hacking_keating_2022}).
Since $\pi_e$ is an isomorphism near the nodes of $\wt{D}$, every corner blowup of $\wt{X}$ arises in this way.
An \hl{isomorphism} between two toric models of $(X,D)$ is a commutative diagram
\[
\begin{array}{ccccc}
(V^{\mathrm{tor}}, D^{\mathrm{tor}}) & \xleftarrow{\ \pi_e\ } & (\wt{X}, \wt{D}) & \xrightarrow{\ \pi_c\ } & (X, D) \\
\big\downarrow{\scriptstyle \cong} & & \big\downarrow{\scriptstyle \cong} & & \big\| \\
(V'^{\,\mathrm{tor}}, D'^{\,\mathrm{tor}}) & \xleftarrow{\ \pi_e'\ } & (\wt{X}', \wt{D}') & \xrightarrow{\ \pi_c'\ } & (X, D),
\end{array}
\]
where the vertical arrows are isomorphisms of pairs.\footnote{On the tori, the left vertical arrow is thus a monomial change of coordinates, given by an element of $\mathrm{GL}_2(\Z)$, possibly followed by a translation. In particular we do not ask it to preserve the identity elements of the tori.}

Two toric models are \hl{equivalent} if they have iterated corner blowups which are isomorphic.
This is an equivalence relation, since any two iterated corner blowups of $(X,D)$ have a common further corner blowup (cf.\ \S\ref{sec:resolved_classes}).
Note that equivalent toric models have the same toric chart, as an open subset of $X \setminus D$, since corner blowups do not change it, and we will see below that for generic pairs the converse also holds (see Lemma~\ref{lem:toric_model_curves}).

Most of our results concern Looijenga pairs with the following property, which forces the centers of a toric model to be distinct.

\begin{definition}[{\cite[Def.~1.4]{gross2015moduli}}]\label{defn:generic}
A Looijenga pair $(X, D)$ is \hl{generic} if there is no smooth rational curve in $X$ with self-intersection number $-2$ which is disjoint from $D$.
\end{definition}

\NI Note that this depends only on the interior $X \setminus D$, and that $(X,D)$ is generic whenever $X$ is a del Pezzo surface, since then every curve meets $D$.
A uninodal pair $(X,\calN)$ is generic if and only if $X$ contains no smooth rational $(-2)$-curves, since such a curve $R$ satisfies $R \cdot \calN = c_1([R]) = 0$ and $R \neq \calN$, so it is disjoint from $\calN$.
If $(X,D)$ is generic, then in any toric model the centers of $\pi_e$ are distinct (see the discussion after \cite[Def.~1.4]{gross2015moduli}).
Otherwise the first infinitely near center would turn the exceptional curve of an earlier edge blowup into a smooth rational $(-2)$-curve disjoint from $\wt{D}$, whose image in $X$ would be disjoint from $D$.
In this case we will refer to the centers of $\pi_e$ as the edge blowup centers of $\tormod$, or simply as its \hl{centers}, and to the exceptional curves over them as the \hl{exceptional curves} of $\tormod$.

The following vectors give the quiver $Q_X$ of Theorem~\ref{thm:quiver} (see \S\ref{sec:y_functions}).

\begin{notation}\label{not:edge_directions}
Let $\tormod$ be a toric model of a generic Looijenga pair, and let $s_1,\dots,s_\ell$ be the centers of its edge blowups, which are distinct.
The \hl{edge blowup directions} of $\tormod$ are the primitive vectors $v_1,\dots,v_\ell \in \Z^2$, possibly with repetitions, such that $-v_i$ generates the ray of the fan of $V^{\mathrm{tor}}$ whose toric divisor contains $s_i$.\footnote{This is the sign of \cite[Not.~4.1.2]{sesqui}, which is also the usual one for scattering diagrams (see e.g. \cite[\S3.1]{gross2010tropical}). In \cite[\S3.3]{siegel_lesmarecottes} the vectors $\mathfrak{m}_i$ are instead the ray generators themselves, i.e. $\mathfrak{m}_i = -v_i$.}
\end{notation}

\NI We write $\mathbb{E}_i \subset \wt{X}$ for the exceptional curve over $s_i$.
In terms of a moment polygon of $V^{\mathrm{tor}}$, the edge blowup direction $v_i$ is the outward normal to the edge whose toric divisor contains $s_i$ (see Figure~\ref{fig:elementary_transformation}).

The next lemma shows that a toric model of a generic pair is determined up to equivalence by the curves which $\pi_e$ contracts, and in the uninodal case by the unitypes of their images in $X$ (cf.~\cite[Def.~2.2 and Rmk.~2.4]{gross2015moduli} for the classes of these curves).

\begin{lemma}\label{lem:toric_model_curves}
Let $\tormod$ and $\tormod'$ be toric models of a generic Looijenga pair $(X,D)$.
Then they are equivalent if and only if their exceptional curves have the same images in $X$, and also if and only if they have the same toric chart.
If moreover $(X,D)$ is a uninodal Looijenga pair $(X,\calN)$, then these images are well-placed unicurves.
In this case $\tormod$ and $\tormod'$ are equivalent if and only if these unicurves have the same set of unitypes.
\end{lemma}

\begin{proof}
The exceptional curves of a toric model are disjoint from the nodes of $\wt{D}$, so corner blowups of a toric model do not change their images in $X$, and hence we may assume that $\wt{X} = \wt{X}'$ as corner blowups of $(X,D)$.
Since $(X,D)$ is generic, $\pi_e$ contracts exactly the exceptional curves of $\tormod$, which are the proper transforms of their images in $X$, and similarly for $\tormod'$.
If these images agree, then each of $\pi_e$ and $\pi_e'$ is constant on the fibers of the other, and since toric surfaces are normal, $\pi_e' \circ \pi_e^{-1}$ is an isomorphism of pairs.
The converse is clear.
Moreover, since $\pi_e$ is an isomorphism away from the exceptional curves of $\tormod$, the toric chart of $\tormod$ is the complement in $X \setminus D$ of the images of these curves, and similarly for $\tormod'$, so the two toric models have the same toric chart if and only if their exceptional curves have the same images in $X$.

In the uninodal case $X$ has no smooth rational $(-2)$-curves, since $(X,\calN)$ is generic.
Since none of the exceptional curves of $\tormod$ is a component of $\wt{\calN}$, by Corollary~\ref{cor:unitypes_exceptional_curves} each of them is $Z_T$ for a unique unitype $T$, with image $C_T$ in $X$, and by the uniqueness in Lemma~\ref{lem:well_placed_representative}, the curve $C_T$ is determined by $T$.
\end{proof}

\NI The toric chart of a toric model carries the $2$-form
\begin{equation}\label{eq:Omega}
\Omega := \frac{dz_1}{z_1} \wedge \frac{dz_2}{z_2},
\end{equation}
where $z_1,z_2$ are the coordinates given by a basis of characters, and another basis changes $\Omega$ at most by a sign.
The following lemma says that, up to a constant factor, $\Omega$ depends only on the pair $(X,D)$ and not on the toric model.

\begin{lemma}[{cf.~\cite[\S0.1]{gross2015mirror}}]\label{lem:Omega}
Let $\tormod$ be a toric model of a Looijenga pair $(X,D)$.
The form $\Omega$ of \eqref{eq:Omega} extends to a rational $2$-form on $X$ with simple poles along $D$ and no other zeros or poles, and it is the unique such form up to a constant factor.
\end{lemma}

\begin{proof}
On $V^{\mathrm{tor}}$ the form $\Omega$ has a simple pole along each toric divisor and no other zeros or poles (cf.~\cite[Thm.~8.2.3]{cox2011toric}), and edge blowups and corner blowups preserve this property, which gives the first statement.
The ratio of two such forms is a rational function on $X$ without zeros or poles, and hence is constant.
\end{proof}

\NI We return to $\Omega$ in \S\ref{sec:y_functions}, where we check directly, and not only up to a constant factor, that elementary transformations preserve the expression \eqref{eq:Omega}, and use it to orient the lattice in the definition of the $y$-functions, which record the positions of the centers.

\begin{example}\label{ex:toric_models_del_pezzo}
In \cite[\S4.3 and Table~4.3.1]{sesqui} we gave a toric model of $(X,\calN)$ for each del Pezzo surface $X$ of degree at least $5$.
For example, the one for $\C P^2$ has $V^{\mathrm{tor}} = F_3$ and edge blowup directions $(1,0)$ and $(-1,-3)$, and the one for $\C P^1 \times \C P^1$ has $V^{\mathrm{tor}} = F_2$ and edge blowup directions $(-1,-2)$, $(1,0)$ and $(1,0)$, so that two of its three centers lie on the same toric divisor.
\end{example}

\begin{rmk}\label{rmk:positions_of_centers}
The edge blowup directions of a toric model do not in general determine the pair $(X,D)$, since the centers can also move along their toric divisors.
More precisely, translating all of the centers by an element of the torus of $V^{\mathrm{tor}}$ does not change $(X,D)$ up to isomorphism, whereas moving them independently in general does, so when the edge blowup directions span $\R^2$ the positions of the $\ell$ centers up to translation form a family of dimension $\ell - 2$.
For the toric model of $(\C P^2,\calN)$ in Example~\ref{ex:toric_models_del_pezzo} we have $\ell = 2$, so there is no parameter, in accordance with the fact that any two irreducible nodal cubics are projectively equivalent.
For that of $(\C P^1 \times \C P^1,\calN)$ we have $\ell = 3$, and the one parameter, the ratio of the two centers which lie on the same toric divisor, accounts for the one-parameter family of irreducible nodal curves of bidegree $(2,2)$ up to automorphisms of $\C P^1 \times \C P^1$.
By contrast, the toric model graph of a generic pair is determined up to isomorphism by the edge blowup directions of any of its toric models (see Corollary~\ref{cor:tm_is_ex_uninodal}).
\end{rmk}

\subsection{Elementary transformations}\label{sec:elementary}\label{sec:tm_graph}

The basic move from one toric model to another is an elementary transformation.
After suitable corner blowups, it keeps $\wt{X}$ and replaces one of the exceptional curves by another, and hence in the uninodal case one of the corresponding unicurves in $X$ by another.
This is a classical construction, which is used as a transformation between toric models in \cite[\S1 and \S3.1]{GHK_cluster} (see also e.g.~\cite[\S3.2]{hacking2018mirror} and \cite[\S3.4.4]{hacking_keating_2022}), and in the first part of this subsection we review it in the form we need.
We then state its effect on the characters of the torus and on the edge blowup directions, and we define the toric model graph.

\begin{figure}[!htbp]
\centering
\begin{tikzpicture}[line cap=round, line join=round, font=\small]
  \begin{scope}[shift={(4.55,2.35)}]
    \draw[thick] (-0.3,1.9) -- (3.3,1.9);
    \draw[thick] (-0.3,0) -- (3.3,0);
    \draw[thick] (0,-0.3) -- (0,2.2);
    \draw[thick] (3,-0.3) -- (3,2.2);
    \draw[semithick, densely dashed] (1.0,2.2) -- (1.4,0.7);
    \draw[semithick, densely dashed] (1.0,-0.3) -- (1.4,1.2);
    \draw[semithick, densely dashed] (-0.5,1.25) -- (0.5,1.25);
    \draw[semithick, densely dashed] (2.5,0.75) -- (3.5,0.75);
    \node[font=\footnotesize, right] at (1.3,1.45) {$\mathbb{E}_1$};
    \node[font=\footnotesize, right] at (1.3,0.42) {$\mathbb{E}_1'$};
    \node[font=\footnotesize, left] at (-0.5,1.25) {$\mathbb{E}_2$};
    \node[font=\footnotesize, right] at (3.5,0.75) {$\mathbb{E}_3$};
    \node[font=\footnotesize, above] at (2.2,1.9) {$-1$};
    \node[font=\footnotesize, below] at (2.2,0) {$0$};
    \node[font=\footnotesize, left] at (0,1.68) {$-1$};
    \node[font=\footnotesize, right] at (3,1.5) {$-1$};
    \node at (1.5,-0.75) {$\wt{X}$};
  \end{scope}
  \draw[-{Stealth[length=5pt]}, semithick] (4.25,2.45) -- node[above left] {$\pi_e$} (3.5,1.75);
  \draw[-{Stealth[length=5pt]}, semithick] (8.3,2.45) -- node[above right] {$\pi_e'$} (9.05,1.75);
  \begin{scope}[shift={(0.95,0)}, x=0.75cm, y=0.75cm]
    \draw[thick] (0,0) -- (3,0) -- (3,2) -- (0,2) -- cycle;
    \draw[semithick, densely dashed] (1.2,2) -- (1.2,0);
    \node[font=\footnotesize, right] at (1.2,0.55) {$\Fib_1$};
    \fill (1.2,2) circle (1.5pt) (0,1.3) circle (1.5pt) (3,0.8) circle (1.5pt);
    \draw[-{Stealth[length=4pt]}, semithick] (1.2,2) -- ++(0,0.6) node[right] {$v_1$};
    \draw[-{Stealth[length=4pt]}, semithick] (0,1.3) -- ++(-0.6,0) node[left] {$v_2$};
    \draw[-{Stealth[length=4pt]}, semithick] (3,0.8) -- ++(0.6,0) node[right] {$v_3$};
    \node at (1.5,-0.75) {$V^{\mathrm{tor}}$};
  \end{scope}
  \begin{scope}[shift={(8.35,0)}, x=0.75cm, y=0.75cm]
    \draw[thick] (0,0) -- (4,0) -- (2,2) -- (0,2) -- cycle;
    \draw[semithick, densely dashed] (1.2,0) -- (1.2,2);
    \fill (1.2,0) circle (1.5pt) (0,1.3) circle (1.5pt) (3,1) circle (1.5pt);
    \draw[-{Stealth[length=4pt]}, semithick] (1.2,0) -- ++(0,-0.6) node[right] {$v_1'$};
    \draw[-{Stealth[length=4pt]}, semithick] (0,1.3) -- ++(-0.6,0) node[left] {$v_2'$};
    \draw[-{Stealth[length=4pt]}, semithick] (3,1) -- ++(0.424,0.424) node[right] {$v_3'$};
    \node at (3.0,-0.75) {$V'^{\,\mathrm{tor}}$};
  \end{scope}
\end{tikzpicture}
\caption{The elementary transformation at $s_1$ of a toric model with $V^{\mathrm{tor}} = \C P^1 \times \C P^1$ and three centers, drawn as its moment polygon with the edge blowup directions as outward normals at the centers. The proper transform $\mathbb{E}_1'$ of the vertical fiber $\Fib_1$ through $s_1$ is contracted in place of $\mathbb{E}_1$, which turns $v_1 = (0,1)$, $v_2 = (-1,0)$, $v_3 = (1,0)$ into $v_1' = (0,-1)$, $v_2' = (-1,0)$, $v_3' = (1,1)$ and gives $V'^{\,\mathrm{tor}} = F_1$.}
\label{fig:elementary_transformation}
\end{figure}
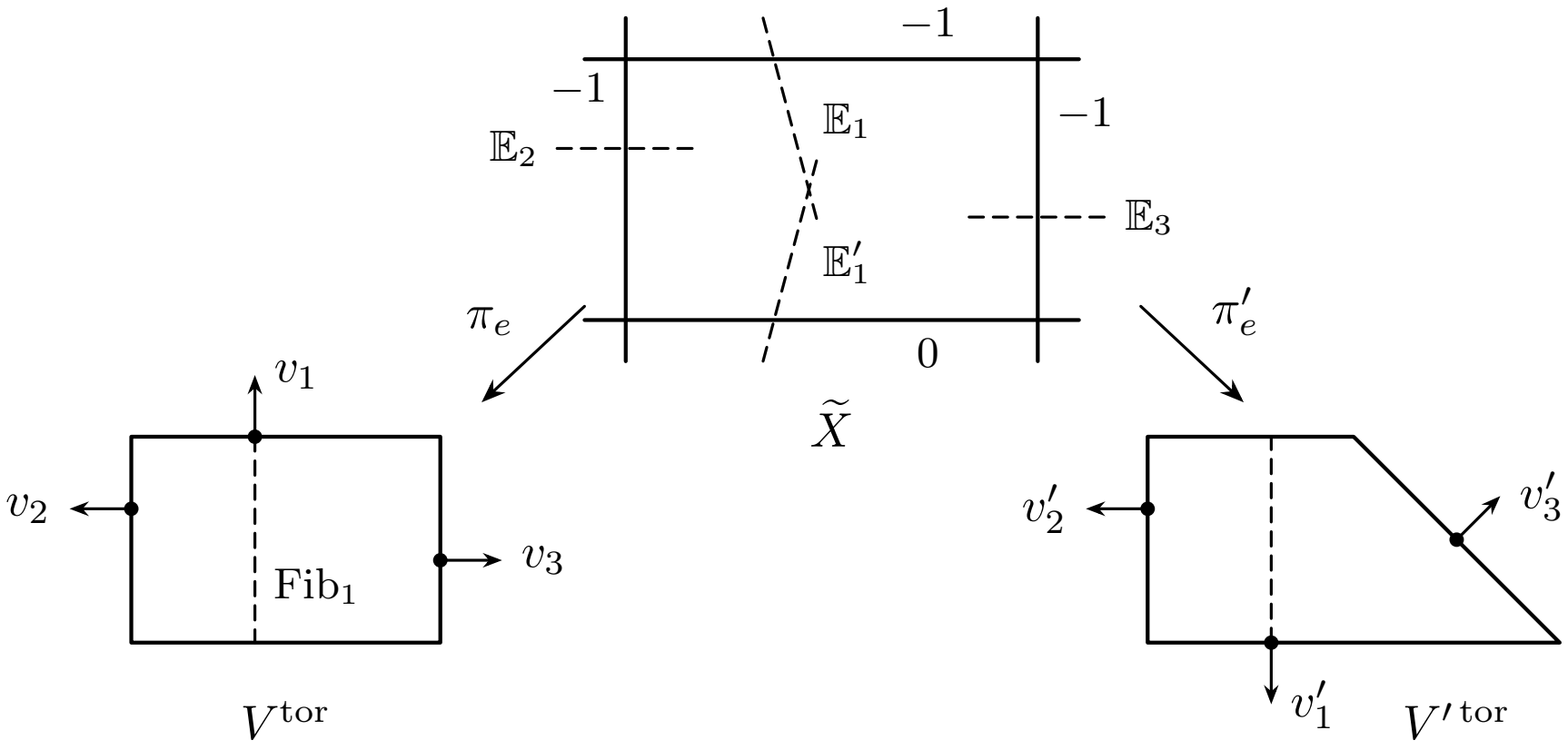

Let $\tormod$ be a toric model of a generic Looijenga pair $(X,D)$, as in Notation~\ref{not:edge_directions}, and fix an index $k$.
After corner blowups, we may assume that $v_k$ and $-v_k$ both generate rays of the fan of $V^{\mathrm{tor}}$, i.e. that its moment polygon has a second edge parallel to the one whose toric divisor contains $s_k$ (cf.\ \S\ref{sec:resolved_classes}).
The projection $\Z^2 \to \Z^2 / \Z v_k$ then gives a fibration
\begin{equation}\label{eq:fibration}
\pi_k \colon V^{\mathrm{tor}} \to \C P^1,
\end{equation}
for which the toric divisors of $\pm v_k$ are sections and the other toric divisors lie over $0$ and $\infty$.
Let $\Fib_k := \pi_k^{-1}(\pi_k(s_k))$ be the fiber through $s_k$, a smooth rational curve with self-intersection number $0$ which meets the toric boundary only on the two sections.
Since $(X,D)$ is generic, $s_k$ is the only center on $\Fib_k$ (a second one would make the proper transform of $\Fib_k$ a smooth rational $(-2)$-curve disjoint from $\wt{D}$), so the proper transform $\mathbb{E}_k'$ of $\Fib_k$ in $\wt{X}$ is an exceptional curve which is disjoint from $\mathbb{E}_i$ for $i \neq k$.
Contracting $\mathbb{E}_k'$ in place of $\mathbb{E}_k$ gives a new toric model of $(X,D)$ with the same corner blowup, the \hl{elementary transformation} of $\tormod$ at $s_k$ (see \cite[Def.~3.24]{hacking_keating_2022}, and Figure~\ref{fig:elementary_transformation} for an example).
Since further corner blowups do not change the proper transform of $\Fib_k$, it depends up to equivalence only on the class of $\tormod$ and on the curve $\mathbb{E}_k$, identified with its proper transforms.

The effect of the elementary transformation on the characters of the torus and on the edge blowup directions is well known, and to state it we need some notation.
The toric charts of the two toric models are open subsets of the same surface $\wt{X}$, namely the complements of $\wt{D}$ and of their exceptional curves, so we can regard the characters of both as rational functions on $\wt{X}$.
For a component $D_\rho$ of $\wt{D}$ we write $u_\rho \in \Z^2$ for the primitive generator of the ray of its image in $V^{\mathrm{tor}}$, i.e. the inward normal to the corresponding edge of the moment polygon.
For $m = (m_1,m_2) \in \op{Hom}(\Z^2,\Z)$, the character $z^m = z_1^{m_1} z_2^{m_2}$ of the torus $(\C^*)^2$ of $V^{\mathrm{tor}}$ vanishes to order $\langle m,u \rangle := m(u)$ along the toric divisor of the ray generated by a primitive vector $u \in \Z^2$ (see \cite[Prop.~4.1.2]{cox2011toric}), and it vanishes along $\mathbb{E}_i$ to the same order as along the toric divisor containing $s_i$, whose ray is generated by $-v_i$, so as a rational function on $\wt{X}$ it has divisor
\begin{equation}\label{eq:div_character}
\op{div}_{\wt{X}}(z^m) = \sum_\rho \langle m,u_\rho \rangle D_\rho - \sum_i \langle m,v_i \rangle \mathbb{E}_i.
\end{equation}
Since $\det(\cdot,v_k)$ vanishes on $v_k$, the character $z^{\det(\cdot,v_k)}$ is constant on the fibers of $\pi_k$, and we let $w$ be its multiple which equals $-1$ on $\Fib_k$.
The zero divisor of $1+w$ on $\wt{X}$ is the preimage $\mathbb{E}_k + \mathbb{E}_k'$ of $\Fib_k$, and its poles are those of $w$, which are given by \eqref{eq:div_character} with $m = \det(\cdot,v_k)$.
Writing $[a]_+ := \max(a,0)$, we therefore have
\begin{equation}\label{eq:div_one_plus_y}
\op{div}_{\wt{X}}(1+w) = \mathbb{E}_k + \mathbb{E}_k' - \sum_\rho [\det(v_k,u_\rho)]_+ D_\rho - \sum_{i \neq k} [\det(v_i,v_k)]_+ \mathbb{E}_i.
\end{equation}

\needspace{9\baselineskip}
\begin{lemma}[{cf.~\cite[\S3.1]{GHK_cluster} and \cite[(3.7) and Ex.~3.10]{hacking2018mirror}}]\label{lem:new_directions}
Up to constant factors, the characters of the torus of the elementary transformation of $\tormod$ at $s_k$ are the functions
\begin{equation}\label{eq:new_characters}
(z')^m := z^m (1+w)^{\langle m,v_k \rangle}, \qquad m \in \op{Hom}(\Z^2,\Z),
\end{equation}
and in these coordinates the edge blowup directions of the new toric model are
\begin{equation}\label{eq:new_directions}
v_k' = -v_k, \qquad v_i' = v_i + [\det(v_i,v_k)]_+ \, v_k \quad \text{for } i \neq k.
\end{equation}
\end{lemma}

\NI We omit the proof, which is a comparison of divisors using \eqref{eq:div_character} and \eqref{eq:div_one_plus_y}.
The exponent of $1+w$ in \eqref{eq:new_characters} is chosen so that $(z')^m$ has no zero or pole along $\mathbb{E}_k$, which is no longer contracted, while it has order $\langle m,v_k \rangle$ along $\mathbb{E}_k'$.
The same comparison shows that the rays of the new fan are generated by the vectors $\tau_k(u_\rho)$, where $\tau_k(u) := u - [\det(v_k,u)]_+ \, v_k$, in accordance with $-v_i' = \tau_k(-v_i)$ for $i \neq k$.

\begin{example}\label{ex:elementary_transformation}
In Figure~\ref{fig:elementary_transformation} we have $k = 1$ and $v_1 = (0,1)$, so that $\det(\cdot,v_1)$ is the first coordinate and $w = -z_1/\lambda$, where $z_1,z_2$ are the coordinates on the torus and $\lambda$ is the value of $z_1$ at $s_1$.
By Lemma~\ref{lem:new_directions}, the coordinates on the new torus are
\[
z_1' = z_1 \qquad \text{and} \qquad z_2' = z_2 \big( 1 - z_1/\lambda \big).
\]
The pole of $z_2$ along $\mathbb{E}_1$ cancels with the zero of $1 - z_1/\lambda$, which also has a zero along $\mathbb{E}_1'$ and simple poles along the toric divisor of the right edge and along $\mathbb{E}_3$.
Hence both $z_1'$ and $z_2'$ have simple poles along these two curves, and the outward normal $v_3 = (1,0)$ of the right edge becomes $v_3' = (1,1)$.
\end{example}

\NI In \cite[Def.~3.24]{hacking_keating_2022} the point blown up is a center of the given toric model, and for a generic pair it is the only center on its fiber, so their elementary transformations are the ones above.
Their Proposition~3.27, proved in detail by Lutz in the appendix to their paper (see \cite[Thm.~A.4]{hacking_keating_2022}), therefore gives the following.

\begin{thm}[{\cite[Prop.~3.27]{hacking_keating_2022}}]\label{thm:toric_models_connected}
Any two toric models of a generic Looijenga pair are related, up to equivalence, by a finite sequence of elementary transformations.
\end{thm}

\begin{definition}\label{defn:toric_model_graph}
The \hl{toric model graph} $\Gatm(X,D)$ of a generic Looijenga pair $(X,D)$ has the equivalence classes of toric models of $(X,D)$ as its vertices, with an edge between two classes whenever one is obtained from the other by an elementary transformation.
\end{definition}

\NI This graph is nonempty and connected by Theorems~\ref{thm:toric_models_exist} and~\ref{thm:toric_models_connected} (cf.~\cite[\S3.3]{siegel_lesmarecottes}, where it is called the mutation graph).
Note that each of the toric models of Example~\ref{ex:toric_models_del_pezzo} is only one vertex of the corresponding toric model graph, which is infinite for the surfaces of \S\ref{sec:intro_examples} (see Theorem~\ref{thm:ut_is_tm}).

In the approach of Gross, Hacking and Keel to cluster varieties, a seed is interpreted as the data of a toric model and a mutation as an elementary transformation (see the discussion after \cite[Def.~1.13]{GHK_cluster} and \cite[\S3.2]{hacking2018mirror}).
This dictionary does not by itself identify $\Gatm(X,D)$ with a cluster exchange graph, since for this we need to know that two sequences of elementary transformations lead to equivalent toric models exactly when the corresponding sequences of mutations lead to the same seed.
We prove this in \S\ref{sec:toric_vs_exchange} (see Theorem~\ref{thm:tm_is_ex} and Corollary~\ref{cor:tm_is_ex_uninodal}), using the synchronicity theorem recalled in \S\ref{sec:y_seeds} (cf.\ the end of \S\ref{sec:intro_outline}).

\subsection{Toric models from sets of exceptional curves}\label{sec:toric_models_from_curves}

In this subsection we describe the toric model graph of a generic Looijenga pair $(X,D)$ in terms of exceptional curves, which is the form in which we compare it with the unitype graph in \S\ref{sec:unitype_graph}.
We also prove a refinement of Theorem~\ref{thm:toric_models_connected} which is needed in \S\ref{sec:toric_vs_exchange} (see Lemma~\ref{lem:connected_fixing_curve}).

We begin with the sets of exceptional curves of toric models, which determine the toric models up to equivalence by Lemma~\ref{lem:toric_model_curves}.

\begin{prop}\label{prop:disjoint_curves_toric_model}
Let $(X,D)$ be a generic Looijenga pair, and put $\ell := \chi(X \setminus D)$.
Let $S$ be a set of pairwise disjoint exceptional curves in an iterated corner blowup $(\wt{X},\wt{D})$ of $(X,D)$, none of them a component of $\wt{D}$.
Then after further corner blowups, $S$ is contained in the set of exceptional curves of a toric model of $(X,D)$, which has exactly $\ell$ elements.
\end{prop}

\begin{proof}
Each edge blowup adds a copy of $\C$ to the interior, corner blowups do not change it, and a toric pair has interior $(\C^*)^2$, so every toric model of $(X,D)$ has exactly $\ell$ exceptional curves.
Each $E \in S$ satisfies $E \cdot \wt{D} = c_1([E]) = 1$, so it meets $\wt{D}$ once, transversely, at a smooth point.
Contracting the curves of $S$ is thus inverse to blowing up $|S|$ distinct smooth points of $\overline{D}$ on a Looijenga pair $(\overline{X},\overline{D})$, which is generic, since its interior is an open subset of $X \setminus D$.
By Theorem~\ref{thm:toric_models_exist}, $(\overline{X},\overline{D})$ has a toric model, whose corner blowups miss these points and lift to corner blowups of $\wt{X}$.
Blowing up the points on its corner blowup appends $|S|$ edge blowups, which gives a toric model of $(X,D)$ that contracts the curves of $S$.
Its centers are distinct, since $(X,D)$ is generic, so the curves of $S$ are among its exceptional curves.
\end{proof}

\begin{cor}\label{cor:maximal_sets_toric_models}
Let $(X,D)$ be a generic Looijenga pair, and put $\ell := \chi(X \setminus D)$.
If we identify a curve with its proper transforms under further corner blowups, then the maximal sets $S$ as in Proposition~\ref{prop:disjoint_curves_toric_model} are those with $\ell$ elements, and they correspond bijectively to the equivalence classes of toric models of $(X,D)$.
\end{cor}

\begin{proof}
The curves of such a set $S$ miss the nodes of $\wt{D}$, so their proper transforms in a further corner blowup form a set of the same kind.
By Proposition~\ref{prop:disjoint_curves_toric_model}, the maximal such sets are those with $\ell$ elements, which are exactly the sets of exceptional curves of toric models, and by Lemma~\ref{lem:toric_model_curves} these determine the toric models up to equivalence.
\end{proof}

The next lemma shows that only $\mathbb{E}_k'$ can replace $\mathbb{E}_k$ in a toric model.

\begin{lemma}\label{lem:unique_replacement}
Let $\tormod$ be a toric model of a generic Looijenga pair $(X,D)$, and fix an index $k$.
Up to further corner blowups, the only exceptional curves which are not components of $\wt{D}$ and are disjoint from $\mathbb{E}_i$ for all $i \neq k$ are $\mathbb{E}_k$ and the new exceptional curve $\mathbb{E}_k'$ of the elementary transformation of $\tormod$ at $s_k$.
\end{lemma}

\begin{proof}
The curve $\mathbb{E}_k'$ has these properties by \S\ref{sec:elementary}.
Conversely, let $E \neq \mathbb{E}_k$ be another such curve, and pass to corner blowups on which $E$ lies and $\pm v_k$ are rays.
Since $E \cdot \wt{D} = c_1([E]) = 1$, the curve $E$ meets a single component $D_\rho$ of $\wt{D}$, transversely, and since the divisor of a rational function has intersection number zero with every curve, intersecting \eqref{eq:div_character} with $E$ gives
\[
\langle m,\, u_\rho - (E \cdot \mathbb{E}_k)\, v_k \rangle = 0 \qquad \text{for all } m \in \op{Hom}(\Z^2,\Z).
\]
As $u_\rho$ and $v_k$ are primitive and $E \cdot \mathbb{E}_k \geq 0$, we must have $u_\rho = v_k$ and $E \cdot \mathbb{E}_k = 1$.
Now let $m$ generate the kernel of $\langle \cdot,v_k \rangle$, so that $z^m$ is a coordinate on the base of the fibration $\pi_k$ of \eqref{eq:fibration}.
By \eqref{eq:div_character}, $z^m$ has no zeros or poles on $E$, so it is constant on $E$, with the value $z^m(s_k)$ that it takes on $\mathbb{E}_k$.
Hence $E$ lies in the preimage $\mathbb{E}_k \cup \mathbb{E}_k'$ of the fiber $\Fib_k$ of $\pi_k$ through $s_k$, and $E = \mathbb{E}_k'$.
\end{proof}

\NI For the proof of Proposition~\ref{prop:curves_are_cluster_variables}, which matches exceptional curves with cluster variables, we will also need a version of Theorem~\ref{thm:toric_models_connected} in which one exceptional curve is kept throughout.

\begin{lemma}\label{lem:connected_fixing_curve}
Let $\tormod$ and $\tormod'$ be toric models of a generic Looijenga pair $(X,D)$, and let $E$ be an exceptional curve of $\tormod$ whose image in $X$ is also the image of an exceptional curve of $\tormod'$.
Then $\tormod$ and $\tormod'$ are related, up to equivalence, by a finite sequence of elementary transformations, none of which is at the center of $E$.
\end{lemma}

\begin{proof}
After corner blowups we may assume that $\wt{X} = \wt{X}'$, so that $E$ is an exceptional curve of both toric models.
Contracting $E$ to a point $s$ gives a generic Looijenga pair, as in the proof of Proposition~\ref{prop:disjoint_curves_toric_model}, and $\tormod$ and $\tormod'$ descend to toric models of it.
By Theorem~\ref{thm:toric_models_connected}, these are related, up to equivalence, by a finite sequence of elementary transformations.
As in the proof of Proposition~\ref{prop:disjoint_curves_toric_model}, blowing up $s$ lifts each toric model in this sequence to a toric model of $(X,D)$, whose exceptional curves are $E$ and the proper transforms of those of the toric model it lifts.
Consecutive lifts share $E$ and all but one further exceptional curve, so by Lemmas~\ref{lem:unique_replacement} and~\ref{lem:toric_model_curves} each is equivalent to an elementary transformation of the previous one at a center other than that of $E$.
The first and last lifts are equivalent to $\tormod$ and $\tormod'$ by Lemma~\ref{lem:toric_model_curves}.
\end{proof}

\section{The unitype graph}\label{sec:unitype_graph}

The main goal of this section is to show that the unitype graph $\Gaut(X)$ of a surface $X$ as in Theorem~\ref{thm:quiver} is isomorphic to the toric model graph $\Gatm(X,\calN)$ of \S\ref{sec:toric_model_graph}, for any uninodal anticanonical curve $\calN \subset X$.
In \S\ref{sec:ut_is_tm} we give the formal definition of the unitype graph and prove this isomorphism, and in \S\ref{sec:mutation_rule} we deduce from it the explicit mutation rule of Remark~\ref{rmk:intro_mutation}.

\subsection{Unitype graphs are toric model graphs}\label{sec:unitype_graphs}\label{sec:ut_is_tm}

We begin with the formal definition of the unitype graph, which was already described in \S\ref{sec:intro_results}.

\begin{definition}\label{defn:unitype_graph}
Let $X$ be a smooth complex projective surface without smooth rational $(-2)$-curves which admits a uninodal anticanonical curve, and put $\ell := b_2(X) + 1$.
The \hl{unitype graph} $\Gaut(X)$ has as its vertices the sets $\{T_1,\dots,T_\ell\}$ of pairwise distinct unitypes in $X$ such that $T_i \resprod T_j = 0$ for all $i \neq j$, and two vertices are joined by an edge if and only if they differ in exactly one element.
\end{definition}

\NI As in Proposition~\ref{prop:pairing_nonneg}, we regard $(p,q;A)$ and $(q,p;A)$ as distinct unitypes if $p \neq q$ and $p,q \geq 1$, and $(1,0;A)$ and $(0,1;A)$ as the same.
By Proposition~\ref{prop:disjoint_curves_toric_model}, any toric model of $(X,\calN)$, for any uninodal anticanonical curve $\calN \subset X$, has exactly $\chi(X \setminus \calN)$ centers.
Since $X$ is rational (recall the proof of Lemma~\ref{lem:classification}) and $\chi(\calN) = 1$, this number is $(b_2(X) + 2) - 1 = \ell$.

Corollary~\ref{cor:unitypes_exceptional_curves} translates the description of toric models by disjoint exceptional curves in \S\ref{sec:toric_models_from_curves} into the language of unitypes, as follows (recall from \S\ref{sec:resolved_classes} that the two branches of $\calN$ at its node are ordered).

\begin{thm}\label{thm:ut_is_tm}
Let $(X,\calN)$ be a uninodal Looijenga pair such that $X$ contains no smooth rational $(-2)$-curves.
Then taking the unitypes of the images in $X$ of the exceptional curves of a toric model gives an isomorphism of graphs
\[
\Gatm(X,\calN) \cong \Gaut(X).
\]
\end{thm}

\begin{proof}
The pair $(X,\calN)$ is generic, by the text after Definition~\ref{defn:generic}, and its toric models have $\ell = b_2(X) + 1$ exceptional curves, by the text after Definition~\ref{defn:unitype_graph}.
By Corollary~\ref{cor:unitypes_exceptional_curves}, $T \mapsto Z_T$ is a bijection from the unitypes in $X$ to the exceptional curves in iterated corner blowups of $(X,\calN)$ which are not components of $\wt{\calN}$, identified under proper transforms.
Moreover, for $T \neq T'$ we have $T \resprod T' = 0$ if and only if $Z_T$ and $Z_{T'}$ are disjoint, on a corner blowup which resolves $T$ and $T'$.
Hence the vertices of $\Gaut(X)$ correspond to the sets of $\ell$ pairwise disjoint such curves, and by Corollary~\ref{cor:maximal_sets_toric_models} these correspond to the vertices of $\Gatm(X,\calN)$.
An elementary transformation changes exactly one exceptional curve, and conversely, two toric models whose exceptional curves differ in exactly one curve are related by an elementary transformation, by Lemmas~\ref{lem:unique_replacement} and~\ref{lem:toric_model_curves}.
\end{proof}

\NI In particular, since $\Gaut(X)$ is defined without reference to $\calN$, the isomorphism class of $\Gatm(X,\calN)$ does not depend on $\calN$.

\subsection{An explicit mutation rule}\label{sec:mutation_rule}

Since an elementary transformation replaces one exceptional curve, Theorem~\ref{thm:ut_is_tm} and the divisor \eqref{eq:div_one_plus_y} give an explicit description of the edges of $\Gaut(X)$.
Throughout this subsection, $X$ is a smooth complex projective surface without smooth rational $(-2)$-curves which admits a uninodal anticanonical curve, $\{T_1,\dots,T_\ell\}$ is a vertex of $\Gaut(X)$ with $T_i = (p_i,q_i;A_i)$, and $j$ is a fixed index.
We write $[a]_+ := \max(a,0)$, we add types componentwise, and we write a type with $\{p,q\} = \{0,1\}$ as $(1,0;A)$.

\begin{lemma}\label{lem:primitive_relation}
Up to sign, the classes $A_i$ with $i \neq j$ and $-K_X$ satisfy a unique linear relation
\begin{equation}\label{eq:primitive_relation}
\sum_{i \neq j} b_i A_i = b_0 (-K_X)
\end{equation}
whose coefficient vector $(b_0,(b_i)_{i \neq j}) \in \Z^\ell$ is primitive.
\end{lemma}

\NI We fix the sign of this relation by $b_0 \geq 0$, and by $\sum_{i \neq j} b_i p_i > 0$ in case $b_0 = 0$ (we will see in the proof of Proposition~\ref{prop:mutation_formula} that this sum is nonzero in that case).

\begin{prop}\label{prop:mutation_formula}
There is exactly one unitype $T_j' = (p_j',q_j';A_j') \neq T_j$ such that replacing $T_j$ by $T_j'$ gives a vertex of $\Gaut(X)$, and it is determined by
\[
T_j + T_j' = \sum_{i \neq j} [b_i]_+ \, T_i.
\]
\end{prop}

\begin{example}\label{ex:mutation_rule}
Let $X = F_1$, with unitypes written as $(p,q;d,m)$ for the class $dL - mE$ (recall \S\ref{sec:sesquitypes}), and consider the vertex $\{T_1,T_2,T_3\} = \{(2,1;1,0),(1,1;1,1),(1,2;1,0)\}$ of $\Gaut(F_1)$, which is the center of Figure~\ref{fig:ex_F1} in \S\ref{sec:examples_F1}.
To replace $T_2$, note that $A_1 = A_3 = L$, so that the relation \eqref{eq:primitive_relation} is $A_1 - A_3 = 0$, with $b_0 = 0$ and with the sign fixed by $b_1 p_1 + b_3 p_3 = 2 - 1 > 0$.
The new unitype is therefore $T_1 - T_2 = (1,0;0,-1)$, the unitype of the exceptional curve $E$.
Similarly, let $X = \C P^1 \times \C P^1$, with unitypes written as $(p,q;a,b)$ for the class of bidegree $(a,b)$, and consider the vertex $\{T_1,T_2,T_3\} = \{(3,1;1,1),(1,1;1,0),(1,1;0,1)\}$ (see Figure~\ref{fig:ex_P1P1}).
To replace $T_2$, we use the relation $2 A_1 + 0 \cdot A_3 = -K_X$, with $b_0 = 1$, and the new unitype is $2\,T_1 - T_2 = (5,1;1,2)$.
\end{example}

\NI For the proofs, we fix a uninodal anticanonical curve $\calN \subset X$, an ordering of its branches, and a coordinate $t$ on the domain of its normalization
\begin{equation}\label{eq:normalization}
\nu \colon \C P^1 \to \calN \subset X,
\end{equation}
such that $t = 0$ and $t = \infty$ are the preimages of the node on the first and second branch respectively.
By Theorem~\ref{thm:ut_is_tm}, the $T_i$ are the unitypes of the images $C_i \subset X$ of the exceptional curves $\mathbb{E}_i$ of a toric model $\tormod$ of $(X,\calN)$, and after corner blowups we may assume that $\pm v_j$ generate rays.
Let $u_0$ generate the ray of the image in $V^{\mathrm{tor}}$ of the proper transform of $\calN$.

\begin{proof}[Proof of Lemma~\ref{lem:primitive_relation}]
By \eqref{eq:div_character} we have
\[
\op{div}_X(z^m) = \langle m,u_0 \rangle\, \calN - \sum_i \langle m,v_i \rangle\, C_i \qquad \text{for } m \in \op{Hom}(\Z^2,\Z).
\]
The complement of $\calN \cup C_1 \cup \dots \cup C_\ell$ is the toric chart of $\tormod$, on which every unit is a constant multiple of a character and every line bundle is trivial, so we have an exact sequence
\[
0 \longrightarrow \op{Hom}(\Z^2,\Z) \xrightarrow{\ m \,\mapsto\, \op{div}_X(z^m)\ } \Z[\calN] \oplus \bigoplus_{i=1}^{\ell} \Z[C_i] \longrightarrow \op{Pic}(X) \longrightarrow 0.
\]
Its middle term is free on the curves $\calN, C_1,\dots,C_\ell$, even if some of the classes $A_i$ coincide, and $\op{Pic}(X) \cong H_2(X;\Z)$ is torsion free, since $X$ is rational.
The relations among $-K_X = [\calN]$ and the $A_i$ with $i \neq j$ therefore form a saturated subgroup of rank one, i.e. one generated by a primitive relation, given by all $m \in \op{Hom}(\Z^2,\Z)$ with $\langle m,v_j \rangle = 0$.
A generator $m$ of this group gives the relation \eqref{eq:primitive_relation}, with
\begin{equation}\label{eq:relation_coefficients}
b_i = -\langle m,v_i \rangle \quad \text{for } i \neq j, \qquad b_0 = -\langle m,u_0 \rangle. \qedhere
\end{equation}
\end{proof}

\begin{proof}[Proof of Proposition~\ref{prop:mutation_formula}]
By Lemma~\ref{lem:unique_replacement}, as in the proof of Theorem~\ref{thm:ut_is_tm}, the unitype $T_j'$ exists and is unique, and it is the unitype of the image $C_j'$ of $\mathbb{E}_j'$.
Let $m$ be the generator for which \eqref{eq:relation_coefficients} gives the relation with the sign fixed above.

Now $h := z^m$ is a coordinate on the base of the fibration $\pi_j$ of \eqref{eq:fibration}, and we put $\lambda := h(s_j)$.
Since $b_0 \geq 0$, the zero divisor of $h$ on $X$ is $P := \sum_{i \neq j} [b_i]_+ C_i$, while the zero divisor of $h - \lambda$ on $X$ is $C_j + C_j'$, the image of the total transform $\mathbb{E}_j + \mathbb{E}_j'$ of the fiber through $s_j$, and its poles are those of $h$.
The function $f := 1 - \lambda/h$ then satisfies
\[
\op{div}_X(f) = C_j + C_j' - P.
\]
This corresponds to \eqref{eq:div_one_plus_y}, since in the notation of \S\ref{sec:elementary} for $k = j$ we have $w = -h/\lambda$ and $f = 1+w^{-1}$ if $m = \det(\cdot,v_j)$, and $w = -\lambda/h$ and $f = 1+w$ if $m = \det(v_j,\cdot)$.
Taking classes gives $A_j + A_j' = \sum_{i \neq j} [b_i]_+ A_i$, and since $c_1(A) = p + q$ for every type $(p,q;A)$, it remains to compare the first entries $p$.
For this we pull back $f$ by the normalization $\nu$ of \eqref{eq:normalization}, which is possible since $\calN$ is not a component of $\op{div}_X(f)$.
Recall from the proof of Proposition~\ref{lem:unicurves_are_exceptional} that a $(p,q)$-well-placed curve $C$ with $c_1([C]) = p+q$ meets $\calN$ only at its node if $p,q \geq 1$, with $\nu^*C$ of order $p$ at $t = 0$, and once, transversely, at a smooth point if $(p,q) = (1,0)$.
By Proposition~\ref{lem:unicurves_are_exceptional}, the latter holds for $C_i$ exactly when $\mathbb{E}_i$ meets the proper transform of $\calN$, i.e. when $-v_i = u_0$, and for $C_j'$ exactly when $v_j = u_0$.

If $b_0 > 0$, then $\langle m,u_0 \rangle < 0$ by \eqref{eq:relation_coefficients}, so $u_0 \neq \pm v_j$ and $-v_i \neq u_0$ whenever $b_i > 0$.
Hence none of $C_j$, $C_j'$ and the $C_i$ with $b_i > 0$ has type $(1,0)$.
Moreover, $1/h$ vanishes along $\calN$, so $\nu^* f = \nu^*(1 - \lambda/h) = 1$ has no zeros or poles, and the orders at $t = 0$ of $\nu^*(C_j + C_j') = \nu^* P$ give
\[
p_j + p_j' = \sum_{i \neq j} [b_i]_+\, p_i.
\]

If $b_0 = 0$, then $u_0 = \pm v_j$, so exactly one of $C_j$ and $C_j'$ has type $(1,0)$, while no $C_i$ with $b_i \neq 0$ does.
The proper transform of $\calN$ then maps onto a section of the fibration, on which $h$ is a coordinate with its zero and pole at the points over the node of $\calN$, so $\nu^* h = c\,t^{\pm 1}$ for some $c \in \C^*$.
Comparing orders at $t = 0$ gives $\sum_{i \neq j} b_i p_i = \pm 1$, and our choice of sign makes this $+1$, so that
\[
\op{div}(\nu^* f) = \op{div}\big( 1 - \tfrac{\lambda}{c\,t} \big) = [\lambda/c] - [0].
\]
The point $\lambda/c$ comes from the curve of type $(1,0)$ among $C_j$ and $C_j'$, and comparing the coefficients of $[0]$ gives $p + 1 = \sum_{i \neq j} [b_i]_+\, p_i$, where $p$ is the first entry of the type of the other curve.
This is the formula, with the curve of type $(1,0)$ written as $(1,0;A)$.
\end{proof}

\section{Cluster algebras and their exchange graphs}\label{sec:cluster}

We give here a quick review of the background on cluster algebras needed for Theorem~\ref{thm:quiver}.
We recall quivers, seeds and cluster algebras in \S\ref{sec:quivers} and their exchange graphs in \S\ref{sec:exchange_graphs}, and in \S\ref{sec:rank3} we describe the exchange graphs of quivers with three vertices.
In \S\ref{sec:y_seeds} we recall $Y$-seeds and the synchronicity theorem of Nakanishi, which says that seeds and $Y$-seeds repeat in the same way under mutation.

The main outcome of this section, as far as the rest of the paper is concerned, is Corollary~\ref{cor:y_seeds_independent}, a form of the synchronicity theorem which applies to $Y$-seeds in an arbitrary field of characteristic zero whose entries are algebraically independent over $\mathbb{Q}$.
In \S\ref{sec:thm_B} we will apply it to the field of rational functions on a surface, with $Y$-seeds formed by rational functions which record the positions of the centers of a toric model, in order to match toric models with seeds.
This corollary is an immediate consequence of the theorem and is likely known to experts, but for completeness we include its short proof, since we could not find it stated in this generality.
The rest of this section is a review of results from the literature.

\subsection{Quivers, seeds and cluster algebras}\label{sec:quivers}\label{sec:cluster_review}

We first recall quivers and their mutations, and then the cluster algebra of a quiver, following the conventions of \cite{fomin2016introduction}.
A \hl{quiver} is a finite directed graph, possibly with multiple arrows, which has no loops and no oriented $2$-cycles (see \cite[Def.~2.1.1]{fomin2016introduction}).
For a quiver with vertices $1,\dots,\ell$, the signed number of arrows from $i$ to $j$ is the number of arrows $i \to j$ minus the number of arrows $j \to i$.
Given a vertex $k$ of a quiver $Q$, the \hl{mutation} $\mu_k(Q)$ is obtained from $Q$ by the following three steps (see \cite[Def.~2.1.2]{fomin2016introduction}).
\begin{enumerate}
\item For each path $i \to k \to j$, add an arrow $i \to j$.
\item Reverse the direction of all arrows incident to $k$.
\item Remove any $2$-cycles that were created.
\end{enumerate}
\NI Mutation at $k$ is an involution, and it commutes with reversing all of the arrows.
Two quivers are \hl{mutation equivalent} if one can be transformed into a quiver isomorphic to the other by a sequence of mutations (see \cite[Def.~2.6.1]{fomin2016introduction}).

Equivalently, a quiver $Q$ with vertices $1,\dots,\ell$ is recorded by its skew-symmetric \hl{exchange matrix} $B = (b_{ij})$, where $b_{ij}$ is the signed number of arrows from $i$ to $j$ (see \cite[Def.~2.7.1]{fomin2016introduction}).
By \cite[Lem.~2.7.3]{fomin2016introduction}, the exchange matrix $(b_{ij}')$ of $\mu_k(Q)$ is given by
\begin{equation}\label{eq:matrix_mutation}
b_{ij}' =
\begin{cases}
-b_{ij} & \text{if } i = k \text{ or } j = k,\\
b_{ij} + b_{ik} b_{kj} & \text{if } b_{ik} > 0 \text{ and } b_{kj} > 0,\\
b_{ij} - b_{ik} b_{kj} & \text{if } b_{ik} < 0 \text{ and } b_{kj} < 0,\\
b_{ij} & \text{otherwise.}
\end{cases}
\end{equation}

We now recall the cluster algebra of a quiver, in the case without frozen variables (see \cite[\S3.1]{fomin2016introduction}).
Let $\mathcal{F}$ be the field of rational functions over $\C$ in $\ell$ independent variables.
A \hl{labeled seed} is a pair $(R,\mathbf{x})$, where $R$ is a quiver with vertices $1,\dots,\ell$ and $\mathbf{x} = (x_1,\dots,x_\ell)$ is a tuple of elements of $\mathcal{F}$ which are algebraically independent over $\C$ and satisfy $\mathcal{F} = \C(x_1,\dots,x_\ell)$ (see \cite[Def.~3.1.1]{fomin2016introduction}).
A \hl{seed} is a labeled seed up to simultaneous relabeling of the vertices of $R$ and the entries of $\mathbf{x}$.
The \hl{seed mutation} at $k$ replaces $(R,\mathbf{x})$ by $(\mu_k(R),\mathbf{x}')$, where $x_i' := x_i$ for $i \neq k$ and $x_k'$ is determined by the \hl{exchange relation}
\[
x_k' x_k = \prod_{i \to k} x_i + \prod_{k \to i} x_i,
\]
with one factor for each arrow of $R$ into $k$ and out of $k$ respectively (see \cite[Def.~3.1.3]{fomin2016introduction}).
Seed mutation at $k$ is again an involution.
Now fix a quiver $Q$ with vertices $1,\dots,\ell$, and write $\mathcal{F} = \C(x_1,\dots,x_\ell)$ for independent variables $x_1,\dots,x_\ell$.
The \hl{initial seed} is the labeled seed $(Q,(x_1,\dots,x_\ell))$.
For the labeled seeds $(R,\mathbf{x})$ obtained from it by sequences of mutations, we call $\mathbf{x}$, or the set of its entries, a \hl{cluster}, and its entries \hl{cluster variables}.
The \hl{cluster algebra} $\mathcal{A}(Q)$ is the $\C$-subalgebra of $\mathcal{F}$ generated by all of the cluster variables, and its \hl{rank} is $\ell$ (see \cite[Def.~3.1.9]{fomin2016introduction}).
A priori each cluster variable is only a rational function in $x_1,\dots,x_\ell$, but by the Laurent phenomenon of Fomin and Zelevinsky it is in fact a Laurent polynomial in $x_1,\dots,x_\ell$ (see \cite[Thm.~3.1]{fomin2002cluster}).

\begin{rmk}\label{rmk:skew_symmetrizable}
One can more generally associate a cluster algebra to any \hl{skew-symmetrizable} integer matrix $(b_{ij})$, i.e. one with $d_i b_{ij} = -d_j b_{ji}$ for some positive integers $d_1,\dots,d_\ell$, with mutation again given by \eqref{eq:matrix_mutation} (see \cite[Defs.~2.7.4, 2.7.6 and~3.1.1]{fomin2016introduction}).
We will not need this generality in this paper.
\end{rmk}

\subsection{Cluster exchange graphs}\label{sec:exchange_graphs}

We now organize the seeds of $Q$ into a graph.
The \hl{exchange graph} $\Gaex(Q)$ has as its vertices the seeds which are obtained from the initial seed by sequences of mutations.
It has an edge between each seed and each of its mutations, and by construction it is connected.
Every vertex has exactly $\ell$ neighbors (see \cite[Rem.~4.2]{warkentin}).
Mutation equivalent quivers have isomorphic exchange graphs, since any seed can serve as a new initial seed.
Reversing all of the arrows of $Q$ also gives an isomorphic exchange graph, since it exchanges the two terms of every exchange relation.

\begin{example}\label{ex:rank_2_exchange}
For the quiver $1 \to 2$, the cluster variables are
\[
x_1, \qquad x_2, \qquad \frac{1+x_2}{x_1}, \qquad \frac{1+x_1+x_2}{x_1x_2}, \qquad \frac{1+x_1}{x_2},
\]
and the clusters are the five pairs of cyclically consecutive ones, so that $\Gaex(Q)$ is a pentagon.
For the quiver with two vertices and no arrows, the exchange relations read $x_1' x_1 = 2$ and $x_2' x_2 = 2$, so the clusters are $\{x_1,x_2\}$, $\{2/x_1,x_2\}$, $\{2/x_1,2/x_2\}$ and $\{x_1,2/x_2\}$, and $\Gaex(Q)$ is a square (see \cite[Examples~3.2.3 and~3.2.4]{fomin2016introduction} for more details).
\end{example}

\NI More generally, the cycles of length four and five in exchange graphs arise as follows.

\begin{lemma}[{see e.g.~\cite[Lem.~7.4]{warkentin}, cf.~\cite[Thm.~7.7]{fomin2002cluster}}]\label{rmk:squares_pentagons}\label{lem:squares_pentagons}
Let $(R,\mathbf{x})$ be a labeled seed of $Q$, and let $i \neq j$ be two vertices of $R$.
Then the seeds obtained from $(R,\mathbf{x})$ by mutating alternately at $i$ and $j$, starting with either one, form
\begin{itemize}
\item a square in $\Gaex(Q)$ if there is no arrow between $i$ and $j$ in $R$,
\item a pentagon in $\Gaex(Q)$ if there is exactly one arrow between them, and
\item a bi-infinite path of pairwise distinct seeds if there are at least two arrows between them.
\end{itemize}
\end{lemma}

\NI In the first case the two mutations commute, since neither exchange relation involves the other variable and the matrix mutations commute (see \cite[Exercise~2.7.7(5)]{fomin2016introduction}).
In the second case the pentagon is the one of Example~\ref{ex:rank_2_exchange}, with the other variables of the seed playing the role of coefficients (cf.~\cite[Example~3.2.6]{fomin2016introduction}).
We refer to these as the square and pentagon relations.
For the third case see also \cite[Thm.~5.1.1]{fomin2017introduction}.

Fomin and Zelevinsky conjectured that within $\Gaex(Q)$ a seed is determined by its cluster, i.e. that the cluster determines the quiver on its variables, and that the edges can also be read off from the clusters (see \cite[Conj.~4.14(2)]{fomin2003cluster}).
This was proved by Gekhtman, Shapiro and Vainshtein for all cluster algebras of geometric type, which include those of quivers (see also \cite[Thm.~7.2]{warkentin}), and we will use it in \S\ref{sec:toric_vs_exchange} to pass from clusters to seeds.

\begin{thm}[{\cite[Thms.~4 and~5]{gekhtman2008properties}}]\label{thm:clusters_determine_seeds}
Let $Q$ be a quiver with $\ell$ vertices.
Then each vertex of $\Gaex(Q)$ is determined by its cluster, and two vertices are joined by an edge if and only if their clusters have exactly $\ell - 1$ elements in common.
\end{thm}

\NI A cluster variable typically lies in many clusters.
The following theorem, which is part~(3) of the same conjecture (see \cite[Conj.~4.14(3)]{fomin2003cluster}), says that any two of them are connected by mutations which do not change this cluster variable, and we will use it in \S\ref{sec:toric_vs_exchange} to match individual exceptional curves with cluster variables (see Proposition~\ref{prop:curves_are_cluster_variables}).

\begin{thm}[{\cite[Thm.~10]{cao2020enough}}]\label{thm:cao_li}
Let $Q$ be a quiver, and let $x$ be a cluster variable of $\mathcal{A}(Q)$.
Then the seeds whose clusters contain $x$ form a connected subgraph of $\Gaex(Q)$.
\end{thm}

\subsection{Exchange graphs in rank 3}\label{sec:rank3}

For quivers with three vertices the exchange graphs can be drawn explicitly, which gives a concrete illustration of the definition in \S\ref{sec:exchange_graphs}.
This is the case for the quivers of $F_1$ and $\C P^1 \times \C P^1$ in Examples~\ref{ex:intro_F1} and~\ref{ex:intro_P1P1}, so for these two surfaces Theorem~\ref{thm:quiver} identifies the unitype graph with a graph which we can picture.
The exchange graphs of quivers with three vertices were classified by Warkentin, as follows.

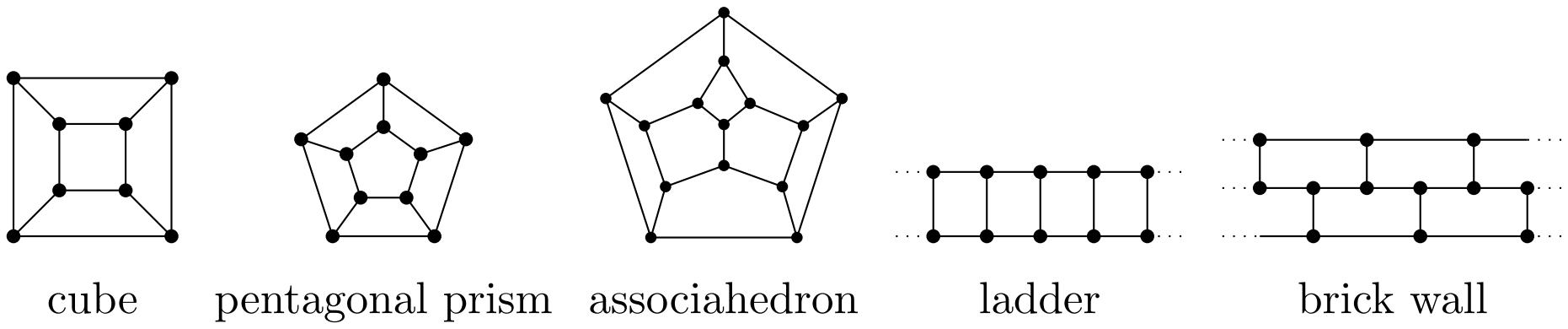
\begin{figure}[!htbp]
\centering
\setlength{\tabcolsep}{4pt}
\begin{tabular}{ccccc}
\begin{tikzpicture}[scale=0.62]
  \foreach \k/\x/\y in {1/-1/-1, 2/1/-1, 3/1/1, 4/-1/1} { \coordinate (o\k) at (\x,\y); \coordinate (i\k) at (0.42*\x,0.42*\y); }
  \draw (o1) -- (o2) -- (o3) -- (o4) -- cycle; \draw (i1) -- (i2) -- (i3) -- (i4) -- cycle;
  \foreach \k in {1,...,4} { \draw (o\k) -- (i\k); \node[dot] at (o\k) {}; \node[dot] at (i\k) {}; }
\end{tikzpicture}
&
\begin{tikzpicture}[scale=0.68]
  \foreach \k in {0,...,4} { \coordinate (o\k) at (90+72*\k:1); \coordinate (i\k) at (90+72*\k:0.45); }
  \draw (o0) -- (o1) -- (o2) -- (o3) -- (o4) -- cycle; \draw (i0) -- (i1) -- (i2) -- (i3) -- (i4) -- cycle;
  \foreach \k in {0,...,4} { \draw (o\k) -- (i\k); \node[dot] at (o\k) {}; \node[dot] at (i\k) {}; }
\end{tikzpicture}
&
\begin{tikzpicture}[scale=0.78]
  \foreach \k/\x/\y in {0/0/0.10, 1/-0.21/0.27, 2/0/-0.23, 3/0.21/0.27, 4/-0.64/0.09, 5/0/0.61, 6/-0.47/-0.40, 7/0.47/-0.40, 8/0.64/0.09, 9/-0.951/0.309, 10/0/1, 11/-0.588/-0.809, 12/0.588/-0.809, 13/0.951/0.309}
    { \coordinate (a\k) at (1.25*\x,1.25*\y); }
  \foreach \u/\v in {0/1, 0/2, 0/3, 1/4, 1/5, 2/6, 2/7, 3/5, 3/8, 4/6, 4/9, 5/10, 6/11, 7/8, 7/12, 8/13, 9/10, 9/11, 10/13, 11/12, 12/13}
    { \draw (a\u) -- (a\v); }
  \foreach \k in {0,...,13} { \node[dot, inner sep=0.9pt] at (a\k) {}; }
\end{tikzpicture}
&
\begin{tikzpicture}[scale=0.42]
  \foreach \x in {0,...,4} { \draw (\x,0) -- (\x,1.2); \node[dot] at (\x,0) {}; \node[dot] at (\x,1.2) {}; }
  \draw (0,0) -- (4,0); \draw (0,1.2) -- (4,1.2);
  \draw[dotted] (-0.7,0) -- (0,0); \draw[dotted] (-0.7,1.2) -- (0,1.2); \draw[dotted] (4,0) -- (4.7,0); \draw[dotted] (4,1.2) -- (4.7,1.2);
\end{tikzpicture}
&
\begin{tikzpicture}[scale=0.42]
  \draw (0,0) -- (5,0); \draw (0,0.9) -- (5,0.9); \draw (0,1.8) -- (5,1.8);
  \foreach \y in {0,0.9,1.8} { \draw[dotted] (-0.7,\y) -- (0,\y); \draw[dotted] (5,\y) -- (5.7,\y); }
  \foreach \x in {0,2,4} { \draw (\x,0.9) -- (\x,1.8); \node[dot] at (\x,0.9) {}; \node[dot] at (\x,1.8) {}; }
  \foreach \x in {1,3,5} { \draw (\x,0) -- (\x,0.9); \node[dot] at (\x,0) {}; \node[dot] at (\x,0.9) {}; }
\end{tikzpicture}
\\[2pt]
\small cube & \small pentagonal prism & \small associahedron & \small ladder & \small brick wall
\end{tabular}
\caption{The exchange graphs given by the edge graphs of the cube, the pentagonal prism and the $3$-dimensional associahedron, the doubly infinite ladder, and the two-layer brick wall.}
\label{fig:rank3_named}
\end{figure}

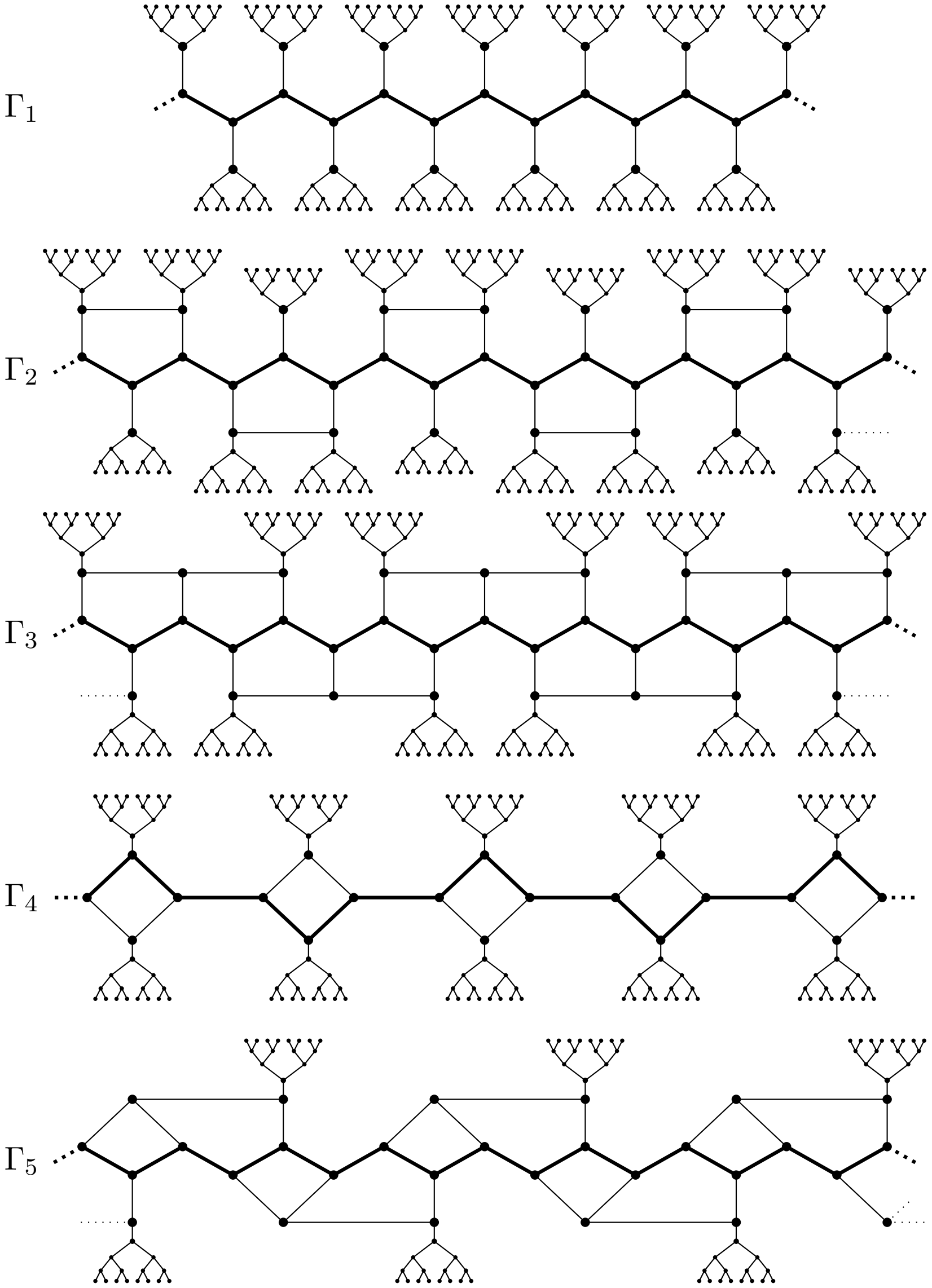
\begin{figure}[!htbp]
\centering
\begin{tikzpicture}[x=0.59cm, y=0.555cm]
  \path (0,-2.75) (0,2.75);
  \foreach \j in {-6,...,6} {
    \pgfmathsetmacro{\sy}{0.3*(1-2*mod(abs(\j),2))}
    \pgfmathsetmacro{\cy}{1.3*(1-2*mod(abs(\j),2))}
    \coordinate (s\j) at (\j,\sy);
    \coordinate (c\j) at (\j,\cy);
  }
  \draw[very thick] (s-6) \foreach \j in {-5,...,6} { -- (s\j) };
  \draw[very thick, dotted] (s-6) -- ++(-0.6,-0.36);
  \draw[very thick, dotted] (s6) -- ++(0.6,-0.36);
  \foreach \j in {-6,...,6} { \draw (s\j) -- (c\j); }
  \foreach \j/\s in {-6/1, -4/1, -2/1, 0/1, 2/1, 4/1, 6/1, -5/-1, -3/-1, -1/-1, 1/-1, 3/-1, 5/-1} {
    \pgfmathsetmacro{\yy}{1.3*\s}
    \btree{\j}{\yy}{\s}{3}{0.42}
  }
  \foreach \j in {-6,...,6} { \node[dot] at (s\j) {}; \node[dot] at (c\j) {}; }
  \node at (-9.2,0) {$\Gamma_1$};
  \node at (9.2,0) {\phantom{$\Gamma_1$}};
\end{tikzpicture}

\begin{tikzpicture}[x=0.59cm, y=0.555cm]
  \path (0,-2.75) (0,2.75);
  \foreach \j in {-8,...,8} {
    \pgfmathsetmacro{\sy}{0.3*(1-2*mod(abs(\j),2))}
    \pgfmathsetmacro{\cy}{1.3*(1-2*mod(abs(\j),2))}
    \coordinate (s\j) at (\j,\sy);
    \coordinate (c\j) at (\j,\cy);
  }
  \draw[very thick] (s-8) \foreach \j in {-7,...,8} { -- (s\j) };
  \draw[very thick, dotted] (s-8) -- ++(-0.6,-0.36);
  \draw[very thick, dotted] (s8) -- ++(0.6,-0.36);
  \foreach \j in {-8,...,8} { \draw (s\j) -- (c\j); }
  \foreach \a/\b in {-8/-6, -5/-3, -2/0, 1/3, 4/6} { \draw (c\a) -- (c\b); }
  \draw[dotted] (c7) -- ++(1.1,0);
  \foreach \j/\s in {-8/1, -6/1, -2/1, 0/1, 4/1, 6/1, -5/-1, -3/-1, 1/-1, 3/-1, 7/-1} {
    \pgfmathsetmacro{\yy}{1.3*\s}
    \pgfmathsetmacro{\yt}{\yy+0.4*\s}
    \draw (\j,\yy) -- (\j,\yt);
    \fill (\j,\yt) circle (0.9pt);
    \btree{\j}{\yt}{\s}{3}{0.42}
  }
  \foreach \j/\s in {-4/1, 2/1, 8/1, -7/-1, -1/-1, 5/-1} {
    \pgfmathsetmacro{\yy}{1.3*\s}
    \btree{\j}{\yy}{\s}{3}{0.42}
  }
  \foreach \j in {-8,...,8} { \node[dot] at (s\j) {}; \node[dot] at (c\j) {}; }
  \node at (-9.2,0) {$\Gamma_2$};
  \node at (9.2,0) {\phantom{$\Gamma_2$}};
\end{tikzpicture}

\begin{tikzpicture}[x=0.59cm, y=0.555cm]
  \path (0,-2.75) (0,2.75);
  \foreach \j in {-8,...,8} {
    \pgfmathsetmacro{\sy}{0.3*(1-2*mod(abs(\j),2))}
    \pgfmathsetmacro{\cy}{1.3*(1-2*mod(abs(\j),2))}
    \coordinate (s\j) at (\j,\sy);
    \coordinate (c\j) at (\j,\cy);
  }
  \draw[very thick] (s-8) \foreach \j in {-7,...,8} { -- (s\j) };
  \draw[very thick, dotted] (s-8) -- ++(-0.6,-0.36);
  \draw[very thick, dotted] (s8) -- ++(0.6,-0.36);
  \foreach \j in {-8,...,8} { \draw (s\j) -- (c\j); }
  \foreach \a/\b in {-8/-6, -6/-4, -2/0, 0/2, 4/6, 6/8, -5/-3, -3/-1, 1/3, 3/5} { \draw (c\a) -- (c\b); }
  \draw[dotted] (c-7) -- ++(-1.1,0);
  \draw[dotted] (c7) -- ++(1.1,0);
  \foreach \j/\s in {-8/1, -4/1, -2/1, 2/1, 4/1, 8/1, -7/-1, -5/-1, -1/-1, 1/-1, 5/-1, 7/-1} {
    \pgfmathsetmacro{\yy}{1.3*\s}
    \pgfmathsetmacro{\yt}{\yy+0.4*\s}
    \draw (\j,\yy) -- (\j,\yt);
    \fill (\j,\yt) circle (0.9pt);
    \btree{\j}{\yt}{\s}{3}{0.42}
  }
  \foreach \j in {-8,...,8} { \node[dot] at (s\j) {}; \node[dot] at (c\j) {}; }
  \node at (-9.2,0) {$\Gamma_3$};
  \node at (9.2,0) {\phantom{$\Gamma_3$}};
\end{tikzpicture}

\begin{tikzpicture}[x=0.59cm, y=0.555cm]
  \path (0,-2.75) (0,2.75);
  \foreach \k in {-2,...,2} {
    \pgfmathsetmacro{\xc}{3.5*\k}
    \coordinate (L\k) at (\xc-0.9,0);
    \coordinate (R\k) at (\xc+0.9,0);
    \coordinate (T\k) at (\xc,0.9);
    \coordinate (B\k) at (\xc,-0.9);
    \draw (L\k) -- (T\k) -- (R\k) -- (B\k) -- cycle;
    \pgfmathtruncatemacro{\pa}{mod(abs(\k),2)}
    \ifnum\pa=0 \draw[very thick] (L\k) -- (T\k) -- (R\k); \else \draw[very thick] (L\k) -- (B\k) -- (R\k); \fi
    \foreach \s in {1,-1} {
      \pgfmathsetmacro{\yy}{0.9*\s}
      \pgfmathsetmacro{\yt}{\yy+0.4*\s}
      \draw (\xc,\yy) -- (\xc,\yt);
      \fill (\xc,\yt) circle (0.9pt);
      \btree{\xc}{\yt}{\s}{3}{0.42}
    }
    \foreach \P in {L,R,T,B} { \node[dot] at (\P\k) {}; }
  }
  \foreach \k/\m in {-2/-1, -1/0, 0/1, 1/2} { \draw[very thick] (R\k) -- (L\m); }
  \draw[very thick, dotted] (L-2) -- ++(-0.7,0);
  \draw[very thick, dotted] (R2) -- ++(0.7,0);
  \node at (-9.2,0) {$\Gamma_4$};
  \node at (9.2,0) {\phantom{$\Gamma_4$}};
\end{tikzpicture}

\begin{tikzpicture}[x=0.59cm, y=0.555cm]
  \path (0,-2.75) (0,2.75);
  \foreach \j in {-8,...,8} {
    \pgfmathsetmacro{\sy}{0.3*(1-2*mod(abs(\j),2))}
    \pgfmathsetmacro{\cy}{1.3*(1-2*mod(abs(\j),2))}
    \coordinate (s\j) at (\j,\sy);
    \coordinate (c\j) at (\j,\cy);
  }
  \draw[very thick] (s-8) \foreach \j in {-7,...,8} { -- (s\j) };
  \draw[very thick, dotted] (s-8) -- ++(-0.6,-0.36);
  \draw[very thick, dotted] (s8) -- ++(0.6,-0.36);
  \foreach \j in {-7,-4,-1,2,5,8} { \draw (s\j) -- (c\j); }
  \foreach \a/\b/\d in {-8/-6/-4, -2/0/2, 4/6/8, -5/-3/-1, 1/3/5} {
    \coordinate (m) at ($(c\a)!0.5!(c\b)$);
    \draw (s\a) -- (m) -- (s\b);
    \draw (m) -- (c\d);
    \node[dot] at (m) {};
  }
  \draw (s7) -- (8,-1.3);
  \node[dot] at (8,-1.3) {};
  \draw[dotted] (8,-1.3) -- ++(0.8,0);
  \draw[dotted] (8,-1.3) -- ++(0.5,0.5);
  \draw[dotted] (c-7) -- ++(-1.1,0);
  \foreach \j/\s in {-4/1, 2/1, 8/1, -7/-1, -1/-1, 5/-1} {
    \pgfmathsetmacro{\yy}{1.3*\s}
    \pgfmathsetmacro{\yt}{\yy+0.4*\s}
    \draw (\j,\yy) -- (\j,\yt);
    \fill (\j,\yt) circle (0.9pt);
    \btree{\j}{\yt}{\s}{3}{0.42}
  }
  \foreach \j in {-8,...,8} { \node[dot] at (s\j) {}; }
  \foreach \j in {-7,-4,-1,2,5,8} { \node[dot] at (c\j) {}; }
  \node at (-9.2,0) {$\Gamma_5$};
  \node at (9.2,0) {\phantom{$\Gamma_5$}};
\end{tikzpicture}
\caption{The exchange graphs $\Gamma_1,\dots,\Gamma_5$, where $\Gamma_1$ is the $3$-regular tree (cf.~\cite[Figs.~10.1 to~10.5]{warkentin}). In $\Gamma_2,\dots,\Gamma_5$ the bold path is the chain of canonical transjectives, to which squares or pentagons and then rooted binary trees are attached, as explained in the text.}
\label{fig:rank3_gamma}
\end{figure}

\begin{thm}[{\cite[Thms.~10.1 and~10.3 and Cor.~10.4]{warkentin}}]\label{thm:warkentin}
Let $Q$ be a quiver with three vertices.
Then $\Gaex(Q)$ is isomorphic to exactly one of the ten graphs in Figures~\ref{fig:rank3_named} and~\ref{fig:rank3_gamma}.
\end{thm}

\NI The exchange graphs of the quivers in Examples~\ref{ex:intro_F1} and~\ref{ex:intro_P1P1} are $\Gamma_3$ and $\Gamma_4$ respectively.

For the reader's convenience, we briefly recall how the graphs $\Gamma_2,\dots,\Gamma_5$ arise, referring to \cite[\S\S2, 9 and~10]{warkentin} for the details.
Each of them is the exchange graph of a quiver $Q$ without oriented cycles, and we number its vertices $1,2,3$ so that every arrow goes from a larger to a smaller number.
Mutating repeatedly at $1,2,3$ in this order, each time at a vertex with no outgoing arrows, and in the other direction at $3,2,1$, each time at a vertex with no incoming arrows, gives a bi-infinite path of pairwise distinct seeds, along which the quiver comes back to $Q$ after every three steps (see \cite[Lem.~9.1]{warkentin}, where these seeds are called canonical transjective).
We call this path the \hl{chain of canonical transjectives}, and it is the bold path in Figure~\ref{fig:rank3_gamma}.
At each seed of this path, two vertices of its quiver which are joined by at most one arrow give a square or a pentagon through this seed, by Lemma~\ref{lem:squares_pentagons}.
Finally, every mutation which leaves the part of the graph obtained so far leads to a quiver of a special kind, called a fork (see the proof of \cite[Thm.~10.3]{warkentin}).
In a fork any two vertices are joined by at least two arrows, and one vertex, its point of return, is singled out by inequalities between the numbers of arrows (see \cite[Def.~2.1]{warkentin}).
Mutating a fork at any other vertex gives a fork with more arrows, whose point of return is the vertex just mutated (see \cite[Lem.~2.5]{warkentin}).
Hence along a path which starts at a fork and never mutates at the current point of return the number of arrows increases at every step, and the part of the exchange graph beyond a fork is a rooted binary tree (see \cite[Lem.~2.8 and Cor.~4.3]{warkentin}).

\subsection{\texorpdfstring{$Y$-seeds and synchronicity}{Y-seeds and synchronicity}}\label{sec:y_seeds}

We now recall $Y$-seeds, following \cite[\S3.5]{fomin2016introduction}, and the synchronicity theorem, which says that seeds and $Y$-seeds repeat in the same way under mutation.
In \S\ref{sec:y_functions} we will attach to a toric model rational functions which specify its centers and obey the mutation rule for $Y$-seeds (see Lemma~\ref{lem:y_mutation}), and in \S\ref{sec:toric_vs_exchange} we will use synchronicity to identify the corresponding seed and its cluster variables.

\needspace{7\baselineskip}
\begin{definition}[{\cite[Def.~3.5.2]{fomin2016introduction}}]\label{defn:y_seed}
A \hl{$Y$-seed} in a field $\mathcal{K}$ is a pair $(R,Y)$, where $R$ is a quiver with vertices $1,\dots,\ell$ and $Y = (Y_1,\dots,Y_\ell)$ is a tuple of elements of $\mathcal{K}$.
If $Y_k \neq 0,-1$, the \hl{$Y$-seed mutation} $\mu_k$ at $k$ replaces $(R,Y)$ by $(\mu_k(R),Y')$, where
\begin{equation}\label{eq:y_seed_mutation}
Y_j' =
\begin{cases}
Y_k^{-1} & \text{if } j = k,\\
Y_j \big( Y_k^{-\op{sgn}(b_{kj})} + 1 \big)^{-b_{kj}} & \text{if } j \neq k,
\end{cases}
\end{equation}
and $b_{ij}$ is the signed number of arrows from $i$ to $j$ in $R$.
\end{definition}

\NI As for seeds, mutating $(\mu_k(R),Y')$ at $k$ recovers $(R,Y)$.

Given a labeled seed $(R,\mathbf{x})$, with $b_{ij}$ the signed number of arrows from $i$ to $j$ in $R$, put $\wh{y}_j := \prod_i x_i^{b_{ij}}$, so that $\wh{y}_k$ is the ratio of the two terms of the exchange relation at $k$.
If $\wh{y}'$ denotes the corresponding tuple for the mutated seed $(\mu_k(R),\mathbf{x}')$, then by \cite[Thm.~3.5.1]{fomin2016introduction} we have
\begin{equation}\label{eq:y_hat_mutation}
\mu_k(R,\wh{y}) = (\mu_k(R),\wh{y}'),
\end{equation}
so that the new ratios depend only on the old ratios and the exchange matrix.

We now index the labeled seeds of a quiver $Q$ with vertices $1,\dots,\ell$ by a tree, as follows.

\begin{notation}\label{not:tree}
Let $\mathbb{T}_\ell$ be the $\ell$-regular tree whose edges are labeled by $1,\dots,\ell$, so that the edges at each vertex have different labels (see \cite[Def.~3.1.7]{fomin2016introduction}), and fix a vertex $t_0 \in \mathbb{T}_\ell$.
Assigning the initial seed to $t_0$, and mutation at $k$ to each edge labeled $k$, gives a labeled seed $(R(t),\mathbf{x}(t))$ for each $t \in \mathbb{T}_\ell$, and we write $\mathbf{x}(t) = (x_1(t),\dots,x_\ell(t))$.
\end{notation}

\NI Thus $\Gaex(Q)$ is the quotient of $\mathbb{T}_\ell$ which identifies $t$ and $t'$ when $(R(t),\mathbf{x}(t))$ and $(R(t'),\mathbf{x}(t'))$ agree up to simultaneous relabeling.
Similarly, the \hl{universal $Y$-seeds} $(R(t),Y(t))$ of $Q$ are obtained from $(Q,(y_1,\dots,y_\ell))$ at $t_0$, where $y_1,\dots,y_\ell$ are independent variables, and $Y(t)$ has entries in $\mathbb{Q}(y_1,\dots,y_\ell)$.
These entries are subtraction-free rational expressions in $y_1,\dots,y_\ell$, so they are nonzero and different from $-1$, and hence all of these mutations are defined (see \cite[Rem.~3.5.3]{fomin2016introduction}).

The synchronicity theorem says that seeds and universal $Y$-seeds repeat at the same vertices of $\mathbb{T}_\ell$, with the same permutation of the labels.
It goes back to a conjecture of Fock and Goncharov (see \cite[\S1.2.5, footnote~3]{fock2009cluster}) and is proved in \cite{nakanishi2021synchronicity}.
The implication from seeds to $Y$-seeds, as well as the last statement, were proved earlier by Cao and Li (see \cite[Prop.~3]{cao2020enough}), and for the converse see also \cite[Thm.~5.1]{inoue2013periodicities}.

\begin{thm}[{\cite[Ex.~5.10 and Thm.~5.11]{nakanishi2021synchronicity}}]\label{thm:nakanishi}
Let $Q$ be a quiver with vertices $1,\dots,\ell$, with labeled seeds $(R(t),\mathbf{x}(t))$ and universal $Y$-seeds $(R(t),Y(t))$ for $t \in \mathbb{T}_\ell$.
Let $t,t' \in \mathbb{T}_\ell$ and let $\sigma$ be a permutation of $\{1,\dots,\ell\}$.
Then $x_i(t) = x_{\sigma(i)}(t')$ for all $i$ if and only if $Y_i(t) = Y_{\sigma(i)}(t')$ for all $i$.
In this case, $\sigma$ is an isomorphism of quivers from $R(t)$ to $R(t')$.
\end{thm}

\NI In the language of \cite{nakanishi2021synchronicity}, $\mathbf{x}(t)$ and $Y(t)$ are the $x$-variables of a cluster pattern without coefficients and the $y$-variables of a cluster pattern with universal coefficients (see \cite[Ex.~2.5(3) and~(1)]{nakanishi2021synchronicity}).

\begin{rmk}\label{rmk:a_x_mutation}\label{cor:exchange_graph_y_seeds}\label{rmk:exchange_graph_y_seeds}
In the notation of \cite[\S2]{GHK_cluster}, with $d_i = 1$ and $\epsilon_{ij} := b_{ji}$, the exchange relation and \eqref{eq:y_seed_mutation} are the mutation formulas for the cluster coordinates $x_i$ and $Y_i$ on the cluster varieties $\mathcal{A}$ and $\mathcal{X}$ (see \cite[(2.8) and (2.7)]{GHK_cluster}).
Moreover, $\wh{y}_j$ is the pullback of the $j$th coordinate on $\mathcal{X}$ under their map from $\mathcal{A}$ to $\mathcal{X}$.
Accordingly, we call $\Gaex(Q)$ the exchange graph of $\mathcal{A}$-type.
The exchange graph of $\mathcal{X}$-type has as its vertices the universal $Y$-seeds of $Q$ up to simultaneous relabeling, with an edge between each $Y$-seed and each of its mutations.
Both graphs are quotients of $\mathbb{T}_\ell$, and by Theorem~\ref{thm:nakanishi} they identify the same vertices of $\mathbb{T}_\ell$, so the identity of $\mathbb{T}_\ell$ induces an isomorphism between them.
\end{rmk}

\begin{rmk}\label{rmk:y_seeds_not_formal}
By \eqref{eq:y_hat_mutation}, the substitution $y_j \mapsto \prod_i x_i^{b_{ij}}$, with $b_{ij}$ taken from $Q$, takes $Y(t)$ to $\wh{y}(t)$, and is compatible with mutations (see \cite[Cor.~3.5.5]{fomin2016introduction}).
However, Theorem~\ref{thm:nakanishi} is not a formal consequence of this, since a substitution can lose information.
For instance, for the quiver with two vertices and no arrows this substitution is $(y_1,y_2) \mapsto (1,1)$, which collapses the four $Y$-seeds to a single tuple, while $(y_1,y_2) \mapsto (2,3)$ still distinguishes all four.
If $(b_{ij})$ has determinant $\pm 1$, then the substitution identifies $\mathbb{Q}(y_1,\dots,y_\ell)$ with $\mathbb{Q}(x_1,\dots,x_\ell)$ (cf.~\cite[\S1]{nakanishi2021synchronicity}).
The theorem then follows quickly for those $t$, $t'$ and $\sigma$ for which $\sigma$ is already known to be an isomorphism from $R(t)$ to $R(t')$.
Since mutation preserves the determinant, $\mathbf{x}(t)$ and $\wh{y}(t)$ then determine each other in the same way as $\mathbf{x}(t')$ and $\wh{y}(t')$.
For the quivers of toric models in \S\ref{sec:y_functions}, with $b_{ij} = \det(v_i,v_j)$ for vectors $v_i \in \Z^2$, this matrix has rank at most $2$.
The proof in \cite{nakanishi2021synchronicity} uses sign-coherence and Laurent positivity instead (see its Theorems~4.1 and~4.6).
\end{rmk}

\NI A substitution loses no information, however, when the new entries are algebraically independent over $\mathbb{Q}$ (cf.~\cite[(3.12)]{fomin2007cluster} and \cite[Ex.~2.5(1)]{nakanishi2021synchronicity}).
This gives the following form of Theorem~\ref{thm:nakanishi}.

\begin{cor}\label{cor:y_seeds_independent}
Let $Q$ be a quiver with vertices $1,\dots,\ell$, let $\mathcal{K}$ be a field containing $\mathbb{Q}$, and let $f_1,\dots,f_\ell \in \mathcal{K}$ be algebraically independent over $\mathbb{Q}$.
Then the $Y$-seeds $(R(t),f(t))$ for $t \in \mathbb{T}_\ell$ obtained from $(Q,(f_1,\dots,f_\ell))$ at $t_0$ by sequences of mutations are all defined.
Moreover, for $t,t' \in \mathbb{T}_\ell$ and a permutation $\sigma$ of $\{1,\dots,\ell\}$, we have $f_i(t) = f_{\sigma(i)}(t')$ for all $i$ if and only if the clusters $\mathbf{x}(t)$ and $\mathbf{x}(t')$ of $\mathcal{A}(Q)$ satisfy $x_i(t) = x_{\sigma(i)}(t')$ for all $i$.
\end{cor}

\begin{proof}
By algebraic independence, $y_i \mapsto f_i$ defines an embedding of fields $\phi \colon \mathbb{Q}(y_1,\dots,y_\ell) \hookrightarrow \mathcal{K}$.
It commutes with \eqref{eq:y_seed_mutation}, and it preserves and reflects equality of elements (in particular with $0$ and $-1$), so by induction along paths from $t_0$ the $Y$-seeds $(R(t),f(t))$ are defined, with $f_i(t) = \phi(Y_i(t))$.
Hence $f_i(t) = f_{\sigma(i)}(t')$ for all $i$ if and only if $Y_i(t) = Y_{\sigma(i)}(t')$ for all $i$, and Theorem~\ref{thm:nakanishi} applies.
\end{proof}

\begin{rmk}\label{rmk:independence_over_Q}
In \S\ref{sec:thm_B} we will apply Corollary~\ref{cor:y_seeds_independent} to the field $\mathcal{K} = \C(X)$ of rational functions on a surface $X$, which is $\C(z_1,z_2)$ for coordinates $z_1,z_2$ on the toric chart of a toric model.
Any three elements of this field satisfy a nontrivial polynomial relation with complex coefficients, whereas the corollary needs $\ell$ entries which are algebraically independent, and $\ell$ may be larger than $2$ (for instance $\ell = 3$ for $F_1$).
For this reason it is important that the entries are only required to be algebraically independent over $\mathbb{Q}$, i.e. to satisfy no nontrivial polynomial relation with rational coefficients.
This is a much weaker condition, since $\C$ contains infinitely many elements which are algebraically independent over $\mathbb{Q}$.
For example, the functions $z_1$ and $\pi z_1$ are algebraically independent over $\mathbb{Q}$, since $\pi$ is transcendental.
\end{rmk}

\section{\texorpdfstring{Theorem~\ref{thm:quiver}: unitype graphs are cluster exchange graphs}{Theorem B: unitype graphs are cluster exchange graphs}}\label{sec:thm_B}

The goal of this section is to prove Theorem~\ref{thm:quiver}, and its main step is Theorem~\ref{thm:tm_is_ex}, which identifies the toric model graph of a generic edge toric pair $(X,D)$ (recall \S\ref{sec:toric_models}) with a cluster exchange graph.
By Theorem~\ref{thm:toric_models_connected}, every toric model of $(X,D)$ is obtained from a fixed one by a sequence of elementary transformations, up to equivalence, just as every seed is obtained from the initial seed by a sequence of mutations.
The main content of Theorem~\ref{thm:tm_is_ex} is therefore that two such sequences lead to equivalent toric models if and only if the corresponding sequences of mutations lead to the same seed.
We prove this using the following basic outline.
\begin{enumerate}
\item[\textup{(1)}] We attach to a toric model a quiver and a tuple of rational functions on $X$, its $y$-functions, which record the positions of its centers (see \S\ref{sec:y_functions}).
Elementary transformations act on these by mutation of quivers and of $Y$-seeds, and the $y$-functions essentially determine the toric model up to equivalence (see \S\ref{sec:et_as_mutations}).
\item[\textup{(2)}] By the synchronicity theorem (Theorem~\ref{thm:nakanishi}), $Y$-seeds and seeds repeat in the same way under mutation, provided that the initial $y$-variables are algebraically independent over $\mathbb{Q}$ (see Corollary~\ref{cor:y_seeds_independent}).
\item[\textup{(3)}] This independence can fail for the given pair, but it holds after moving the centers along their toric divisors, which does not change which sequences of elementary transformations lead to equivalent toric models (see \S\ref{sec:moving_centers}).
\end{enumerate}
\NI We put these steps together in \S\ref{sec:toric_vs_exchange}, where we also deduce Theorem~\ref{thm:quiver}.
In \S\ref{sec:denominators} we show that the denominator vectors of cluster variables are given by the resolution pairing.
This is not needed for the proof of Theorem~\ref{thm:quiver}, but it is an appealing observation which will be used in a sequel.
Finally, in \S\ref{sec:arbitrary_position} we deduce from Theorem~\ref{thm:quiver} a version for symplectic four-manifolds, namely Corollary~\ref{cor:symplectic_B}.

Throughout \S\ref{sec:y_functions} to \S\ref{sec:toric_vs_exchange}, up to and including Example~\ref{ex:dP5}, the pair $(X,D)$ is only assumed to be generic, and $D$ may have several components.
Uninodal pairs and unitypes enter only where we define $Q_X$ and prove Theorem~\ref{thm:quiver}, and in \S\ref{sec:denominators} and \S\ref{sec:arbitrary_position}.

\subsection{\texorpdfstring{The quiver and the $y$-functions of a toric model}{The quiver and the y-functions of a toric model}}\label{sec:y_functions}

We first attach to a toric model of a generic Looijenga pair a quiver and a tuple of rational functions, its $y$-functions.
The quivers come from the edge blowup directions of Notation~\ref{not:edge_directions}, as follows.

\begin{notation}\label{not:quiv}
Given primitive vectors $v_1,\dots,v_\ell \in \Z^2$, we denote by $\Quiv(v_1,\dots,v_\ell)$ the quiver with vertices $1,\dots,\ell$ whose signed number of arrows from $i$ to $j$ is $\det(v_i,v_j)$.
\end{notation}

\NI For the edge blowup directions of a toric model, if they span $\Z^2$, this is the quiver of the seed data of Gross, Hacking and Keel, up to the choice of orientation (cf.~\cite[Constr.~5.3]{GHK_cluster}).
Elementary transformations act on these quivers by mutation.
More precisely, if we fix an index $k$ and let $v_1',\dots,v_\ell'$ be the primitive vectors given by \eqref{eq:new_directions}, then we have
\begin{equation}\label{eq:quiv_mutation}
\Quiv(v_1',\dots,v_\ell') = \mu_k(\Quiv(v_1,\dots,v_\ell)).
\end{equation}
To see this, put $b_{ij} := \det(v_i,v_j)$, so that $\det(v_i',v_j') = -b_{ij}$ if $i = k$ or $j = k$, and otherwise
\[
\det(v_i',v_j') = b_{ij} + [b_{ik}]_+ b_{kj} + [b_{jk}]_+ b_{ik}.
\]
Since $b_{jk} = -b_{kj}$, this agrees with \eqref{eq:matrix_mutation} in each of the cases.

We now explain how a toric model also gives rational functions which record the positions of its centers.
Let $\tormod$ be a toric model of a generic Looijenga pair $(X,D)$, with centers $s_1,\dots,s_\ell$ and edge blowup directions $v_1,\dots,v_\ell$, and put $m_i := \det(v_i,\cdot)$.
Since $\langle m_i,v_i \rangle = 0$ and $m_i$ is primitive, the character $z^{m_i}$ restricts to a coordinate on the toric divisor containing $s_i$, whence $z^{m_i}(s_i) \in \C^*$, and on $\wt{X}$ it is constant with this value on the exceptional curve $\mathbb{E}_i$ over $s_i$.
We call the rational functions
\[
y_i := -\frac{z^{m_i}}{z^{m_i}(s_i)} \in \C(X), \qquad i = 1,\dots,\ell,
\]
the \hl{$y$-functions} of $\tormod$.
In other words, $s_i$ is the point of its toric divisor at which $y_i = -1$.

The $y$-functions depend on the orientation of $\Z^2$, since reversing it replaces each $y_i$ by $y_i^{-1}$, and we fix this orientation as follows.
Fix one toric model of $(X,D)$, and let $\Omega$ be the rational $2$-form on $X$ which is given by \eqref{eq:Omega} on its toric chart (recall Lemma~\ref{lem:Omega}).
To see that an elementary transformation preserves this expression for $\Omega$, we may assume that $v_k = (0,1)$ after a change of coordinates in $\mathrm{SL}_2(\Z)$, as in Example~\ref{ex:elementary_transformation}.
Then $w$ is a constant multiple of $z_1$, and the coordinates $z_1' = z_1$ and $z_2' = z_2(1+w)$ on the new torus given by \eqref{eq:new_characters} satisfy
\[
\frac{dz_1'}{z_1'} \wedge \frac{dz_2'}{z_2'} = \frac{dz_1}{z_1} \wedge \Big( \frac{dz_2}{z_2} + \frac{dw}{1+w} \Big) = \frac{dz_1}{z_1} \wedge \frac{dz_2}{z_2},
\]
since $dw$ is a constant multiple of $dz_1$.
Hence, by Theorem~\ref{thm:toric_models_connected}, every toric model of $(X,D)$ has an identification of its toric chart with $(\C^*)^2$ in which $\Omega$ has this expression.
It is unique up to $\mathrm{SL}_2(\Z)$ and translations of the torus, and we always use such an identification.
This ambiguity does not affect the $y$-functions, since $\mathrm{SL}_2(\Z)$ preserves $\det$, and a translation multiplies $z^{m_i}$ and $z^{m_i}(s_i)$ by the same constant.

\subsection{Elementary transformations as mutations}\label{sec:et_as_mutations}

We now show that elementary transformations act on the $y$-functions by mutation of $Y$-seeds (see Lemma~\ref{lem:y_mutation}), and that the $y$-functions determine the exceptional curves of a toric model whose edge blowup directions are not all parallel (see Lemma~\ref{lem:y_functions_determine}).
The first of these lemmas reformulates Lemma~\ref{lem:new_directions} in terms of the $y$-functions.

\begin{lemma}\label{lem:y_mutation}
Let $\tormod$ be a toric model of a generic Looijenga pair, with edge blowup directions $v_1,\dots,v_\ell$ and $y$-functions $y_1,\dots,y_\ell$, and put $b_{ij} := \det(v_i,v_j)$.
Then the $y$-functions $y_1',\dots,y_\ell'$ of the elementary transformation of $\tormod$ at $s_k$, with its edge blowup directions given by \eqref{eq:new_directions}, are
\begin{equation}\label{eq:y_function_mutation}
y_j' =
\begin{cases}
y_k^{-1} & \text{if } j = k,\\
y_j \big( y_k^{-\op{sgn}(b_{kj})} + 1 \big)^{-b_{kj}} & \text{if } j \neq k.
\end{cases}
\end{equation}
\end{lemma}

\begin{proof}
The function $w$ of \S\ref{sec:elementary} is $y_k^{-1}$, since both are multiples of $z^{\det(\cdot,v_k)} = z^{-m_k}$ which equal $-1$ on the fiber $\Fib_k$ through $s_k$.
By \eqref{eq:new_characters}, the characters of the new torus are therefore $(z')^m = z^m (1 + y_k^{-1})^{\langle m,v_k \rangle}$, and in particular $(z')^m = z^m$ if $\langle m,v_k \rangle = 0$.

For $j = k$, we have $\det(v_k',\cdot) = -\det(v_k,\cdot)$, so $y_k'$ is a multiple of $y_k^{-1}$.
Since $y_k^{-1} = -1$ on the new exceptional curve $\mathbb{E}_k'$, which is the proper transform of $\Fib_k$, we get $y_k' = y_k^{-1}$.

For $j \neq k$, \eqref{eq:new_directions} gives $\det(v_j',\cdot) = \det(v_j,\cdot) + [b_{jk}]_+ \det(v_k,\cdot)$, and we have $\langle \det(v_j,\cdot),v_k \rangle = b_{jk}$.
Hence $y_j'$ is a multiple of
\[
y_j \, y_k^{[b_{jk}]_+} (1 + y_k^{-1})^{b_{jk}} = y_j \big( y_k^{-\op{sgn}(b_{kj})} + 1 \big)^{-b_{kj}},
\]
where for the equality we use that $b_{kj} = -b_{jk}$ and check the cases $b_{jk} > 0$, $b_{jk} < 0$ and $b_{jk} = 0$.
It remains to see that this multiple is $1$.
Both $y_j'$ and $y_j$ equal $-1$ on $\mathbb{E}_j$, and by \eqref{eq:div_character} the function $y_k$ has order $-b_{kj}$ along $\mathbb{E}_j$.
If $b_{kj} \neq 0$, it follows that $y_k^{-\op{sgn}(b_{kj})}$ vanishes on $\mathbb{E}_j$, and hence the last factor above equals $1$ on $\mathbb{E}_j$, as it does everywhere if $b_{kj} = 0$.
\end{proof}

\NI In other words, the $y$-functions mutate by the rule \eqref{eq:y_seed_mutation} for $Y$-seeds in the field $\mathcal{K} = \C(X)$, with $\Quiv(v_1,\dots,v_\ell)$ as the quiver (see Definition~\ref{defn:y_seed}).

The following lemma, whose proof uses only \eqref{eq:div_character} and the distinctness of the centers, shows that when the edge blowup directions are not all parallel, the $y$-functions determine the exceptional curves together with their labels.

\begin{lemma}\label{lem:y_functions_determine}
Let $\tormod$ and $\tormod'$ be toric models of a generic Looijenga pair $(X,D)$, such that the edge blowup directions of $\tormod$ are not all parallel, and let $\sigma$ be a permutation of $\{1,\dots,\ell\}$.
Then the $i$th exceptional curve of $\tormod$ is the $\sigma(i)$th exceptional curve of $\tormod'$ for all $i$ if and only if the $i$th $y$-function of $\tormod$ is the $\sigma(i)$th $y$-function of $\tormod'$ for all $i$.
\end{lemma}

\begin{proof}
In this proof we write $\mathbb{E}_i$, $v_i$, $y_i$ and $\check{\mathbb{E}}_i$, $\check{v}_i$, $\check{y}_i$ for the exceptional curves, edge blowup directions and $y$-functions of $\tormod$ and $\tormod'$, and we identify the curves with their images in $X$.
Let $V, \check{V} \subset X \setminus D$ be the two toric charts, which are the complements of these curves (see the proof of Lemma~\ref{lem:toric_model_curves}).

On $V$, each curve $\mathbb{E}_i$ determines its $y$-function, since the units on $V$ modulo constants form the character lattice of $\tormod$, and by \eqref{eq:div_character} their orders of vanishing along $\mathbb{E}_i$ recover $-v_i$ as a functional on this lattice.
Since $\Omega$ fixes the orientation, this determines the character $z^{\det(v_i,\cdot)}$ up to a constant, and the constant is fixed by $y_i = -1$ on $\mathbb{E}_i$.
Distinct curves $\mathbb{E}_h \neq \mathbb{E}_i$ also have distinct $y$-functions, since their characters differ unless $v_h = v_i$, and in that case their centers are distinct points of one toric divisor, on which $z^{\det(v_i,\cdot)}$ is a coordinate.

If $\mathbb{E}_i = \check{\mathbb{E}}_{\sigma(i)}$ for all $i$, then $V = \check{V}$, and hence $y_i = \check{y}_{\sigma(i)}$ for all $i$.
Conversely, suppose that $y_i = \check{y}_{\sigma(i)}$ for all $i$.
By \eqref{eq:div_character}, each $y_i$ is a unit on $V$ with order $-\det(v_i,v_j)$ along $\mathbb{E}_j$, and for each $j$ some $v_i$ is not parallel to $v_j$, so that this $y_i$ has a zero or a pole along $\mathbb{E}_j$.
Thus $V$ is the set of points of $X \setminus D$ at which all of the $y_i$ are regular and nonzero.
The directions of $\tormod'$ are not all parallel either, since the $y_i$ generate a field of transcendence degree two over $\C$, while multiples of characters with parallel exponents generate one of transcendence degree at most one.
Hence $\check{V}$ is the same set, so that the two toric models have the same exceptional curves, and $\mathbb{E}_i = \check{\mathbb{E}}_{\sigma(i)}$ for all $i$, since these two curves have the same $y$-function.

\end{proof}

\subsection{Moving the centers}\label{sec:moving_centers}

We now show that moving the centers of a toric model along their toric divisors does not change which sequences of elementary transformations give equivalent toric models, as long as the pair stays generic.

Fix a smooth compact toric surface $V^{\mathrm{tor}}$ and primitive vectors $v_1,\dots,v_\ell \in \Z^2$ such that each $-v_i$ generates a ray of its fan.
For $a \in (\C^*)^\ell$, let $s_i(a)$ be the point of the toric divisor of this ray at which $a_i z^{\det(v_i,\cdot)} = -1$.
If these points are distinct, let $(X_a,D_a)$ be the edge toric pair obtained by blowing them up, which is a Looijenga pair since smooth compact toric surfaces are projective.
We put
\begin{equation}\label{eq:positions}
\mathcal{P} := \big\{ a \in (\C^*)^\ell \;\big|\; \text{the } s_i(a) \text{ are distinct and } (X_a,D_a) \text{ is generic} \big\}.
\end{equation}
For $a \in \mathcal{P}$ and a sequence of indices $\mathbf{k} = (k_1,\dots,k_r)$, let $\tormod_{\mathbf{k}}(a)$ be the toric model of $(X_a,D_a)$ obtained from the given one by elementary transformations at $k_1,\dots,k_r$ in order (see \S\ref{sec:elementary}), where at each step the new center keeps the label of the old one.
We write $\mathbb{E}_i^{\mathbf{k}}(a)$ for the $i$th exceptional curve of $\tormod_{\mathbf{k}}(a)$, and we identify an exceptional curve with its proper transforms under corner blowups, or equivalently with its image in $X_a$.

In order to compare the classes of these curves for different $a \in \mathcal{P}$, we now identify the second homology groups of corner blowups of the $X_a$.
For a smooth fan $\Sigma$ which refines the fan of $V^{\mathrm{tor}}$, so that its toric surface $V_\Sigma$ is obtained from $V^{\mathrm{tor}}$ by blowing up torus fixed points, the blowup $X_{a,\Sigma}$ of $V_\Sigma$ at the points $s_i(a)$ is a corner blowup of $X_a$.
Its second homology is generated by the pullbacks of the classes of $V_\Sigma$ and by the classes of the curves $\mathbb{E}_i$, which identifies $H_2(X_{a,\Sigma};\Z)$ for all $a \in \mathcal{P}$ with one lattice $\Lambda_\Sigma$.
A component $D_\rho$ of the reduced total transform $\wt{D}_a \subset X_{a,\Sigma}$ of $D_a$ has the class of the pullback of its toric divisor minus the classes of the $\mathbb{E}_i$ over it, so its class in $\Lambda_\Sigma$ does not depend on $a$ either.

\begin{lemma}\label{lem:classes_fixed}
Let $\mathbf{k}$ and $\mathbf{k}'$ be sequences of indices.
Then there is a smooth refinement $\Sigma$ of the fan of $V^{\mathrm{tor}}$ such that for every $a \in \mathcal{P}$, the toric models $\tormod_{\mathbf{k}}(a)$ and $\tormod_{\mathbf{k}'}(a)$ have representatives with corner blowup $X_{a,\Sigma}$.
Moreover, the class in $\Lambda_\Sigma$ of each curve $\mathbb{E}_i^{\mathbf{k}}(a)$ and $\mathbb{E}_i^{\mathbf{k}'}(a)$ does not depend on $a$.
\end{lemma}

\begin{proof}
If $\Sigma$ has these properties then so does any smooth refinement of it, since further corner blowups miss the exceptional curves.
As two smooth refinements of a fan have a common smooth refinement, it therefore suffices to treat one sequence $\mathbf{k}$, and we induct on its length, the case of length zero being clear.

Suppose that $\Sigma$ works for $\mathbf{k}$, with the elementary transformations along $\mathbf{k}$ performed on toric models with corner blowup $X_{a,\Sigma}$, and let $k$ be a further index.
The elementary transformation at $k_j$ changes the fan by the map $\tau_{k_j}$ of \S\ref{sec:elementary}, which is linear with determinant one on each cone, since the fan contains the corresponding rays $\pm v_{k_j}$.
Hence a corner blowup of the current toric model, which inserts the sum of two adjacent rays, is the corner blowup of $X_{a,\Sigma}$ given by inserting the sum of their preimages.
In this way we can refine $\Sigma$, independently of $a$, until $\pm v_k$ generate rays of the current fan.
The elementary transformation at $k$ then keeps the other exceptional curves.
By \eqref{eq:div_one_plus_y}, the class of the new one is a combination of the classes of $\mathbb{E}_k$, of the $D_\rho$ and of the other $\mathbb{E}_i$, with coefficients given by the vectors $u_\rho$ and $v_i$ of the current toric model.
By \eqref{eq:new_directions} and the formula for these maps, these vectors depend only on $\mathbf{k}$ and not on $a$, which completes the induction.

\end{proof}

\begin{cor}\label{cor:rigidity}
Let $\mathbf{k}$ and $\mathbf{k}'$ be sequences of indices, and let $\sigma$ be a permutation of $\{1,\dots,\ell\}$.
Then whether $\mathbb{E}_i^{\mathbf{k}}(a) = \mathbb{E}_{\sigma(i)}^{\mathbf{k}'}(a)$ for all $i$ is the same for all $a \in \mathcal{P}$.
In particular, whether $\tormod_{\mathbf{k}}(a)$ and $\tormod_{\mathbf{k}'}(a)$ are equivalent is the same for all $a \in \mathcal{P}$.
\end{cor}

\begin{proof}
Take $\Sigma$ as in Lemma~\ref{lem:classes_fixed}, so that the curves in question are exceptional curves in $X_{a,\Sigma}$.
Two of them coincide if and only if they have the same class in $\Lambda_\Sigma$, since an irreducible curve $C$ with $C \cdot C < 0$ is the only irreducible curve in its class (another such curve $C'$ would give $0 \leq C \cdot C' = C \cdot C < 0$).
By Lemma~\ref{lem:classes_fixed} this does not depend on $a$, and Lemma~\ref{lem:toric_model_curves} gives the last claim.

\end{proof}

The following lemma provides positions of the centers at which the $y$-functions satisfy no algebraic relations over $\mathbb{Q}$.
Its proof uses a multiplicative relation between the points at which a curve in a toric surface meets the toric boundary (cf.~\cite[Prop.~5.3]{mikhalkin2017quantum}), which we derive directly.

\begin{lemma}\label{lem:free_position}
Let $b \in (\C^*)^\ell$ have coordinates which are algebraically independent over $\mathbb{Q}$.
Then $b \in \mathcal{P}$, and the $y$-functions $b_i z^{\det(v_i,\cdot)}$ of the given toric model of $(X_b,D_b)$ are algebraically independent over $\mathbb{Q}$.
\end{lemma}

\begin{proof}
Put $m_i := \det(v_i,\cdot)$.
For the second claim, if a polynomial $P$ with rational coefficients satisfies $P(b_1 z^{m_1},\dots,b_\ell z^{m_\ell}) = 0$, then evaluating at the identity element of the torus gives $P(b_1,\dots,b_\ell) = 0$, and hence $P = 0$.

To see that $b$ lies in the set $\mathcal{P}$ of \eqref{eq:positions}, note first that two centers on the same toric divisor can only coincide if $b_i = b_j$, so the centers are distinct.
It remains to show that $(X_b,D_b)$ is generic.
In fact we will show that $X_b \setminus D_b$ contains no irreducible compact curve, since the intersection numbers of such a curve with the $\mathbb{E}_i$ would give a nontrivial multiplicative relation between the $b_i$.
Let $C \subset X_b$ be an irreducible compact curve disjoint from $D_b$, and put $n_i := C \cdot \mathbb{E}_i$.
Since $C$ is not one of the $\mathbb{E}_i$, which meet $D_b$, its image $\bar{C} \subset V^{\mathrm{tor}}$ is a curve which meets the toric boundary only at the centers.
At $s_i(b)$ its intersection multiplicity with the toric divisor is $n_i$, since after blowing up $s_i(b)$ the two proper transforms are disjoint.
Let $f$ be a Laurent polynomial defining $\bar{C}$ on the torus, and let $\rho_1,\dots,\rho_r$ be the primitive generators of the rays of the fan of $V^{\mathrm{tor}}$, in counterclockwise order and with indices modulo $r$.
In the affine chart of the cone spanned by $\rho_j$ and $\rho_{j+1}$, dividing $f$ by a suitable monomial $z^{e_j}$ gives a regular function which is divisible by neither coordinate.
Its constant term $c_j$ is nonzero, since $\bar{C}$ misses the fixed point of this cone.
On the toric divisor of $\rho_j$, the function $f/z^{e_{j-1}}$ then restricts to a polynomial in the coordinate $T := z^{\det(-\rho_j,\cdot)}$, with constant term $c_{j-1}$ and leading coefficient $c_j$.
Its roots are the values $T = -1/b_i$ at the centers $s_i(b)$ on this divisor, i.e. those with $-v_i = \rho_j$, with multiplicities $n_i$, and hence we have
\[
\frac{c_j}{c_{j-1}} = \prod_{-v_i = \rho_j} b_i^{n_i}.
\]
Multiplying over all $j$ gives $\prod_i b_i^{n_i} = 1$.
Since a compact curve cannot lie in the affine torus, some $n_i$ is positive, which contradicts algebraic independence, and hence $(X_b,D_b)$ is generic.

\end{proof}

\subsection{Toric model graphs are cluster exchange graphs}\label{sec:toric_vs_exchange}\label{sec:proof_thm_B}

We now prove Theorem~\ref{thm:tm_is_ex}, we extend it from edge toric pairs to all generic Looijenga pairs (see Corollary~\ref{cor:tm_is_ex_uninodal}), and we refine it to a bijection between the exceptional curves of toric models and the cluster variables (see Proposition~\ref{prop:curves_are_cluster_variables}), which gives Theorem~\ref{thm:quiver}.
Recall that an edge toric pair, i.e. a toric pair blown up at smooth points of its divisor, has a toric model without corner blowups (see \S\ref{sec:toric_models}).
We fix one, and by the edge blowup directions of the pair we mean those of this toric model, which define the quiver $\Quiv(v_1,\dots,v_\ell)$ of Notation~\ref{not:quiv}.

\begin{thm}\label{thm:tm_is_ex}
Let $(X,D)$ be a generic edge toric pair with edge blowup directions $v_1,\dots,v_\ell$.
Then there is an isomorphism of graphs
\[
\Gatm(X,D) \cong \Gaex(\Quiv(v_1,\dots,v_\ell))
\]
which sends the class of the given toric model to the initial seed and sends elementary transformations to seed mutations.
\end{thm}

\NI More explicitly, given a sequence of indices $\mathbf{k} = (k_1,\dots,k_r)$, let $\tormod_{\mathbf{k}}$ be the toric model obtained from the given one by elementary transformations at $k_1,\dots,k_r$ in order, with labels as in \S\ref{sec:moving_centers}.
The isomorphism sends the class of $\tormod_{\mathbf{k}}$ to the seed obtained from the initial seed by mutations at the same indices.
Since every toric model of $(X,D)$ is equivalent to some $\tormod_{\mathbf{k}}$ by Theorem~\ref{thm:toric_models_connected}, the main content of the theorem is that two sequences give equivalent toric models if and only if they give the same seed.
Note also that by \eqref{eq:new_directions} and \eqref{eq:quiv_mutation}, the quiver of this seed is the quiver of the edge blowup directions of $\tormod_{\mathbf{k}}$.

\begin{proof}[Proof of Theorem~\ref{thm:tm_is_ex}]
We use the notation of \S\ref{sec:moving_centers}, with $V^{\mathrm{tor}}$ and $v_1,\dots,v_\ell$ those of the given toric model of $(X,D)$, which we also use to fix the orientation of $\Z^2$.
Then $(X,D) = (X_{a_0},D_{a_0})$ for some $a_0 \in \mathcal{P}$ (recall \eqref{eq:positions}), and we put $Q := \Quiv(v_1,\dots,v_\ell)$, $\tormod_{\mathbf{k}} := \tormod_{\mathbf{k}}(a_0)$ and $\mathbb{E}_i^{\mathbf{k}} := \mathbb{E}_i^{\mathbf{k}}(a_0)$.
If $\ell = 0$, then all toric models of $(X,D)$ are equivalent by Lemma~\ref{lem:toric_model_curves}, since they have no exceptional curves, and $\Gaex(Q)$ has the empty seed as its only vertex, so we may assume that $\ell \geq 1$.
For a sequence of indices $\mathbf{k}$, let $t(\mathbf{k})$ be the vertex of the tree $\mathbb{T}_\ell$ of Notation~\ref{not:tree} which is reached from $t_0$ along the edges labeled by the entries of $\mathbf{k}$, and recall that $\mathbf{x}(t)$ is the cluster of the labeled seed at $t$.
We first show that for sequences $\mathbf{k}$ and $\mathbf{k}'$, with $t := t(\mathbf{k})$ and $t' := t(\mathbf{k}')$, and for a permutation $\sigma$ of $\{1,\dots,\ell\}$, we have
\begin{equation}\label{eq:labels_match}
\mathbb{E}_i^{\mathbf{k}} = \mathbb{E}_{\sigma(i)}^{\mathbf{k}'} \text{ for all } i
\iff
x_i(t) = x_{\sigma(i)}(t') \text{ for all } i.
\end{equation}

Suppose first that the $v_i$ are not all parallel, and fix $b$ as in Lemma~\ref{lem:free_position}.
Let $(R(t),f(t))$ be the $Y$-seeds obtained from $(Q,(b_i z^{\det(v_i,\cdot)})_i)$ at $t_0$, which are defined by Lemma~\ref{lem:free_position} and Corollary~\ref{cor:y_seeds_independent} with $\mathcal{K} = \C(X_b) = \C(z_1,z_2)$.
By \eqref{eq:quiv_mutation} and Lemma~\ref{lem:y_mutation}, the quiver of the edge blowup directions of $\tormod_{\mathbf{k}}(b)$ is $R(t(\mathbf{k}))$, and its $y$-functions are the entries of $f(t(\mathbf{k}))$, in order.
This quiver has an arrow, since $Q$ has one and matrix mutation is an involution which fixes the zero matrix, so the directions of $\tormod_{\mathbf{k}}(b)$ are not all parallel.
We now have
\begin{align*}
\mathbb{E}_i^{\mathbf{k}}(a_0) = \mathbb{E}_{\sigma(i)}^{\mathbf{k}'}(a_0) \text{ for all } i
&\iff \mathbb{E}_i^{\mathbf{k}}(b) = \mathbb{E}_{\sigma(i)}^{\mathbf{k}'}(b) \text{ for all } i\\
&\iff f_i(t) = f_{\sigma(i)}(t') \text{ for all } i\\
&\iff x_i(t) = x_{\sigma(i)}(t') \text{ for all } i,
\end{align*}
by Corollary~\ref{cor:rigidity}, Lemma~\ref{lem:y_functions_determine} and Corollary~\ref{cor:y_seeds_independent}, which proves \eqref{eq:labels_match} in this case.

Now suppose that the $v_i$ are all parallel, so that $Q$ has no arrows.
Every exchange relation then reads $x_k' x_k = 2$, so $x_i(t)$ is $x_i$ or $2/x_i$ according to whether $i$ occurs an even or an odd number of times in $\mathbf{k}$.
On the toric side, let $m$ be a primitive character with $\langle m,v_i \rangle = 0$ for all $i$.
By \eqref{eq:new_directions} the directions stay parallel, so that $(z')^m = z^m$ at every step (see \S\ref{sec:elementary}), and all of the toric models along $\mathbf{k}$ have the fibration given by $z^m$ on a common corner blowup.
After corner blowups, which do not change the exceptional curves, we may assume that this fibration is defined on the toric surface of the given toric model, as in \S\ref{sec:elementary}, and we let $\Fib_i$ be its fiber through $s_i$.
These fibers are distinct, since two centers on one fiber would lie on its two sections, which genericity excludes, and on the common corner blowup the fiber over the same point of the base is $\mathbb{E}_i \cup \mathbb{E}_i'$.
An elementary transformation at $k$ exchanges $\mathbb{E}_k$ and $\mathbb{E}_k'$ and keeps the curves over the other fibers.
Thus $\mathbb{E}_i^{\mathbf{k}}$ is $\mathbb{E}_i$ or $\mathbb{E}_i'$ according to the same parity, and these $2\ell$ curves are distinct.
Hence both sides of \eqref{eq:labels_match} say that $\sigma$ is the identity and that each index occurs in $\mathbf{k}$ and $\mathbf{k}'$ with the same parity.

By Lemma~\ref{lem:toric_model_curves}, the toric models $\tormod_{\mathbf{k}}$ and $\tormod_{\mathbf{k}'}$ are equivalent if and only if the left side of \eqref{eq:labels_match} holds for some $\sigma$.
By Theorem~\ref{thm:nakanishi}, the right side holds for some $\sigma$ if and only if $t(\mathbf{k})$ and $t(\mathbf{k}')$ give the same vertex of $\Gaex(Q)$.
Hence $t(\mathbf{k}) \mapsto [\tormod_{\mathbf{k}}]$ induces a well defined injective map from the vertices of $\Gaex(Q)$ to those of $\Gatm(X,D)$, which sends the initial seed to the class of the given toric model and sends seed mutations to elementary transformations.
An elementary transformation depends up to equivalence only on the class of the toric model and on the curve being replaced (see \S\ref{sec:elementary}).
By Theorem~\ref{thm:toric_models_connected}, the map is therefore surjective, and every edge of $\Gatm(X,D)$ is the image of an edge of $\Gaex(Q)$, so that the map is an isomorphism of graphs.

\end{proof}

\NI The next corollary removes the assumption that $(X,D)$ is an edge toric pair, by comparing its toric models with those of a corner blowup.

\begin{cor}\label{cor:tm_is_ex_uninodal}
Let $(X,D)$ be a generic Looijenga pair, and let $v_1,\dots,v_\ell$ be the edge blowup directions of a toric model of $(X,D)$.
Then there is an isomorphism of graphs $\Gatm(X,D) \cong \Gaex(\Quiv(v_1,\dots,v_\ell))$ which sends the class of this toric model to the initial seed and sends elementary transformations to seed mutations.
\end{cor}

\begin{proof}
Let $(V^{\mathrm{tor}},D^{\mathrm{tor}}) \leftarrow (\wt{X},\wt{D}) \rightarrow (X,D)$ be the toric model.
Its left half presents $(\wt{X},\wt{D})$ as an edge toric pair with edge blowup directions $v_1,\dots,v_\ell$, which is generic, since it has the same interior as $(X,D)$, so that Theorem~\ref{thm:tm_is_ex} applies to it.
Composing with $\wt{X} \to X$ turns a toric model of $(\wt{X},\wt{D})$ into one of $(X,D)$.
Conversely, a toric model of $(X,D)$ becomes one of $(\wt{X},\wt{D})$ after corner blowups, since its middle surface and $\wt{X}$ have a common corner blowup (see \S\ref{sec:toric_models}).
As the two pairs have the same interior, Lemma~\ref{lem:toric_model_curves} gives the same equivalence classes over either base, and Lemma~\ref{lem:unique_replacement} the same elementary transformations, so that $\Gatm(\wt{X},\wt{D}) = \Gatm(X,D)$.

\end{proof}

\NI If $(X,\calN)$ is a uninodal Looijenga pair such that $X$ contains no smooth rational $(-2)$-curves, then it is generic (see the text after Definition~\ref{defn:generic}).
For such a pair we put $Q_X := \Quiv(v_1,\dots,v_\ell)$, where $v_1,\dots,v_\ell$ are the edge blowup directions of a toric model, as in the introduction.
By Theorem~\ref{thm:toric_models_connected} and \eqref{eq:quiv_mutation}, another toric model gives a mutation equivalent quiver, possibly with all of its arrows reversed by the choice of orientation, and hence an isomorphic exchange graph (see \S\ref{sec:exchange_graphs}).

In the notation of its proof, we now refine Theorem~\ref{thm:tm_is_ex} to individual exceptional curves, using \eqref{eq:labels_match}, Lemma~\ref{lem:connected_fixing_curve} and Theorem~\ref{thm:cao_li}.
The last two provide paths of toric models keeping a given curve and paths of seeds keeping a given cluster variable.

\begin{prop}\label{prop:curves_are_cluster_variables}
Let $(X,D)$ be a generic edge toric pair, and let $\mathbf{k}$ and $\mathbf{k}'$ be sequences of indices, with $t := t(\mathbf{k})$ and $t' := t(\mathbf{k}')$.
Then for any indices $i$ and $j$, we have $\mathbb{E}_i^{\mathbf{k}} = \mathbb{E}_j^{\mathbf{k}'}$ if and only if $x_i(t) = x_j(t')$.
\end{prop}

\NI Thus $\mathbb{E}_i^{\mathbf{k}} \mapsto x_i(t(\mathbf{k}))$ is a well defined bijection from the set of exceptional curves of the toric models of $(X,D)$ to the set of cluster variables of $\mathcal{A}(Q)$.
It takes the exceptional curves of each toric model to the cluster of the corresponding seed, so it induces the isomorphism of Theorem~\ref{thm:tm_is_ex}.

\begin{proof}[Proof of Proposition~\ref{prop:curves_are_cluster_variables}]
Elementary transformations and mutations at indices other than $i$ change neither the $i$th exceptional curve nor the $i$th cluster variable.
If $\mathbb{E}_i^{\mathbf{k}} = \mathbb{E}_j^{\mathbf{k}'}$, then by Lemma~\ref{lem:connected_fixing_curve} there is a sequence $\mathbf{n}$ of indices different from $i$ such that $\tormod_{\mathbf{k}\mathbf{n}}$ is equivalent to $\tormod_{\mathbf{k}'}$, where $\mathbf{k}\mathbf{n}$ denotes $\mathbf{k}$ followed by $\mathbf{n}$.
If instead $x_i(t) = x_j(t')$, then by Theorem~\ref{thm:cao_li} there is such a sequence $\mathbf{n}$ for which $t(\mathbf{k}\mathbf{n})$ and $t'$ give the same seed, since a path in $\Gaex(Q)$ along which every seed contains $x_i(t)$ never mutates at its index.
In either case, \eqref{eq:labels_match} gives a permutation $\sigma$ with $\mathbb{E}_h^{\mathbf{k}\mathbf{n}} = \mathbb{E}_{\sigma(h)}^{\mathbf{k}'}$ and $x_h(t(\mathbf{k}\mathbf{n})) = x_{\sigma(h)}(t')$ for all $h$.
Since $\mathbb{E}_i^{\mathbf{k}\mathbf{n}} = \mathbb{E}_i^{\mathbf{k}}$ and $x_i(t(\mathbf{k}\mathbf{n})) = x_i(t)$, while the exceptional curves of a toric model and the entries of a cluster are distinct, the hypothesis gives $\sigma(i) = j$, and hence both $\mathbb{E}_i^{\mathbf{k}} = \mathbb{E}_j^{\mathbf{k}'}$ and $x_i(t) = x_j(t')$.

\end{proof}

\NI The following example shows a case in which this bijection can be seen directly.

\begin{example}\label{ex:dP5}
Let $X$ be the del Pezzo surface of degree $5$, which contains ten exceptional curves, and let $D$ be an anticanonical cycle formed by five of them.
Then $X \setminus D$ is an affine surface, and its ring of regular functions can be identified with the cluster algebra of the quiver $1 \to 2$ in such a way that the other five exceptional curves are the closures of the zero loci of the five cluster variables of Example~\ref{ex:rank_2_exchange} (see \cite[\S3.1]{ducat2021lyness}).
\end{example}

\begin{proof}[Proof of Theorem~\ref{thm:quiver}]
Fix a uninodal anticanonical curve $\calN \subset X$, an ordering of the branches of $\calN$ at its node, and a toric model $\tormod$ of $(X,\calN)$, so that $Q_X$ is the quiver of its edge blowup directions.
It has $\ell = b_2(X) + 1$ vertices, one for each exceptional curve of $\tormod$ (see the proof of Theorem~\ref{thm:ut_is_tm}).
By Corollary~\ref{cor:unitypes_exceptional_curves}, $T \mapsto Z_T$ is a bijection from the unitypes in $X$ to the exceptional curves in iterated corner blowups of $(X,\calN)$ which are not components of $\wt{\calN}$, identified under proper transforms.
Each of these curves is an exceptional curve of a toric model of $(X,\calN)$, by Proposition~\ref{prop:disjoint_curves_toric_model} applied to the set $\{Z_T\}$.
By the proof of Corollary~\ref{cor:tm_is_ex_uninodal}, the toric models of $(X,\calN)$ correspond to those of the edge toric pair $(\wt{X},\wt{\calN})$ given by $\tormod$, with the same exceptional curves.
Hence Proposition~\ref{prop:curves_are_cluster_variables} gives a bijection $Z_T \mapsto x_T$ onto the cluster variables of $\mathcal{A}(Q_X)$.
By construction it sends the $i$th exceptional curve of $\tormod$ to the initial cluster variable $x_i$.

We claim that the bijection $T \mapsto x_T$ has the property of Theorem~\ref{thm:quiver}.
By Theorem~\ref{thm:ut_is_tm} and Corollary~\ref{cor:tm_is_ex_uninodal}, we have isomorphisms of graphs
\[
\Gaut(X) \cong \Gatm(X,\calN) \cong \Gaex(Q_X),
\]
where the first sends a vertex $\{T_1,\dots,T_\ell\}$ to the class of the toric model with the exceptional curves $Z_{T_1},\dots,Z_{T_\ell}$.
By Proposition~\ref{prop:curves_are_cluster_variables}, the second sends this class to the seed whose cluster is $\{x_{T_1},\dots,x_{T_\ell}\}$, which is unique by Theorem~\ref{thm:clusters_determine_seeds}.

\end{proof}

\NI We illustrate these isomorphisms in the simplest case.

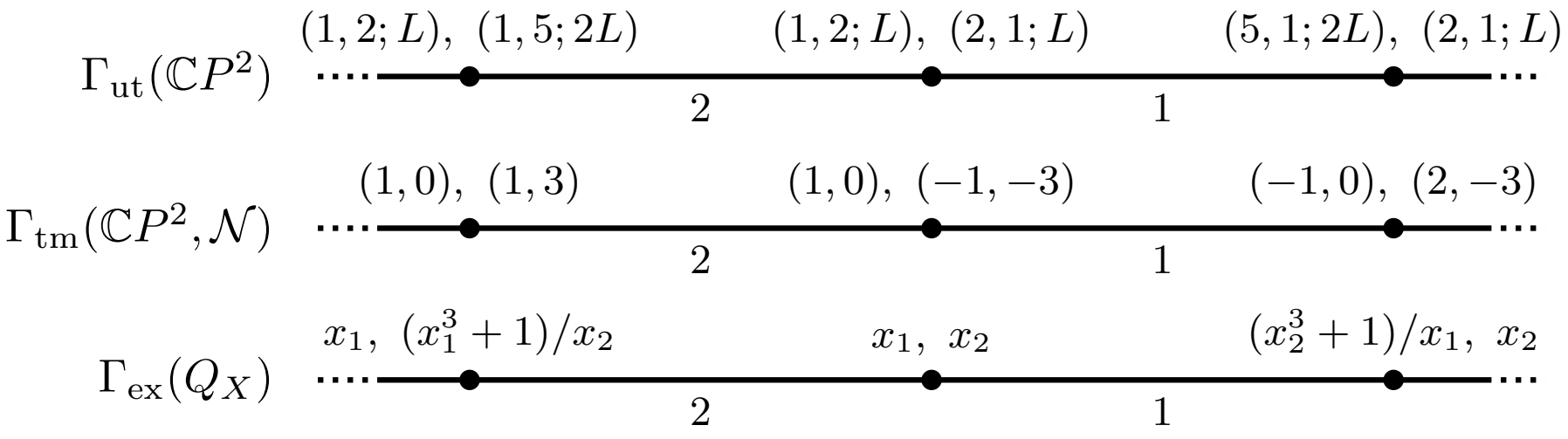
\begin{figure}[!htbp]
\centering
\begin{tikzpicture}[x=1cm, y=1cm, font=\footnotesize]
  \foreach \y/\name in {2.3/{$\Gaut(\C P^2)$}, 1.15/{$\Gatm(\C P^2,\calN)$}, 0/{$\Gaex(Q_X)$}} {
    \draw[very thick] (-0.7,\y) -- (7.7,\y);
    \draw[very thick, dotted] (-1.15,\y) -- (-0.7,\y) (7.7,\y) -- (8.15,\y);
    \fill (0,\y) circle (2.2pt) (3.5,\y) circle (2.2pt) (7,\y) circle (2.2pt);
    \node[left, font=\small] at (-1.35,\y) {\name};
    \node[below] at (1.75,\y) {$2$};
    \node[below] at (5.25,\y) {$1$};
  }
  \node[above] at (0,2.35)   {$(1,2;L),\ (1,5;2L)$};
  \node[above] at (3.5,2.35) {$(1,2;L),\ (2,1;L)$};
  \node[above] at (7,2.35)   {$(5,1;2L),\ (2,1;L)$};
  \node[above] at (0,1.2)   {$(1,0),\ (1,3)$};
  \node[above] at (3.5,1.2) {$(1,0),\ (-1,-3)$};
  \node[above] at (7,1.2)   {$(-1,0),\ (2,-3)$};
  \node[above] at (0,0.05)   {$x_1,\ (x_1^3+1)/x_2$};
  \node[above] at (3.5,0.05) {$x_1,\ x_2$};
  \node[above] at (7,0.05)   {$(x_2^3+1)/x_1,\ x_2$};
\end{tikzpicture}
\caption{Three vertices of each of the graphs in $\Gaut(\C P^2) \cong \Gatm(\C P^2,\calN) \cong \Gaex(Q_X)$, labeled by the unitypes of the images in $\C P^2$ of the exceptional curves $\mathbb{E}_1, \mathbb{E}_2$ of the toric models, by the edge blowup directions $v_1, v_2$, and by the clusters $\mathbf{x}(t)$. The middle vertex is the toric model of \cite[Fig.~4.3.1]{sesqui}, the outer directions are given by \eqref{eq:new_directions} in its coordinates, and each edge is labeled by the index of its mutation.}
\label{fig:three_graphs}
\end{figure}

\begin{example}\label{ex:three_graphs_P2}
Figure~\ref{fig:three_graphs} shows three neighboring vertices of each of the three graphs for $X = \C P^2$, around the toric model of \cite[Fig.~4.3.1]{sesqui}.
Note that the edge blowup directions, which label the middle graph, do not determine a vertex of $\Gatm(\C P^2,\calN)$.
For instance, by \eqref{eq:new_directions}, four steps to the left of the middle vertex they are again $(1,0)$ and $(-1,-3)$, while the unitypes there are $(13,89;34L)$ and $(5,34;13L)$.
\end{example}

\subsection{Denominator vectors}\label{sec:denominators}

We now show that under the bijection $T \mapsto x_T$ of Theorem~\ref{thm:quiver}, the resolution pairing with the unitypes of a fixed vertex of $\Gaut(X)$ becomes a classical invariant of cluster variables, namely their denominator vectors.
This is not needed for the proofs of our main results, but it gives the resolution pairing a simple meaning on the cluster side of Theorem~\ref{thm:quiver}, and it will be used in a sequel to relate the unitypes in $X$ to the representations of the quiver $Q_X$.
We first recall the definition of denominator vectors (see \cite[\S7]{fomin2007cluster}).
Let $Q$ be a quiver, and let $\{x_1,\dots,x_\ell\}$ be any cluster of $\mathcal{A}(Q)$.
Since any seed can serve as the initial seed, by the Laurent phenomenon every cluster variable $x$ is a Laurent polynomial in $x_1,\dots,x_\ell$ (recall \S\ref{sec:quivers}).
Thus there is a unique way to write
\begin{equation}\label{eq:denominator_vector}
x = \frac{N(x_1,\dots,x_\ell)}{x_1^{d_1} \cdots x_\ell^{d_\ell}},
\end{equation}
where $N$ is a polynomial which is not divisible by any of the variables $x_i$, and $d_1,\dots,d_\ell$ are integers.
The \hl{denominator vector} of $x$ with respect to the cluster $\{x_1,\dots,x_\ell\}$ is $(d_1,\dots,d_\ell)$.
For instance, in Example~\ref{ex:rank_2_exchange} the denominator vectors of $(1+x_1+x_2)/(x_1x_2)$ and of $x_1$ with respect to $\{x_1,x_2\}$ are $(1,1)$ and $(-1,0)$ respectively.

\begin{prop}\label{prop:denominators}
Let $X$ be a smooth complex projective surface without smooth rational $(-2)$-curves which admits a uninodal anticanonical curve, and let $\{T^0_1,\dots,T^0_\ell\}$ be a vertex of $\Gaut(X)$.
Then for every unitype $T$ in $X$, the denominator vector of its cluster variable $x_T$ with respect to the cluster $\{x_{T^0_1},\dots,x_{T^0_\ell}\}$ is
\[
\big( T \resprod T^0_1,\ \dots,\ T \resprod T^0_\ell \big).
\]
\end{prop}
\NI In particular, let $T_1,\dots,T_\ell$ be the unitypes of the toric model which is used to define $Q_X$ and the bijection $T \mapsto x_T$, so that $x_{T_i} = x_i$ for all $i$ (recall the proof of Theorem~\ref{thm:quiver}).
Then for every unitype $T$ the denominator vector of $x_T$ with respect to the initial cluster is $(T \resprod T_1,\dots,T \resprod T_\ell)$.
\begin{example}\label{ex:denominators_P2}
Let $X = \C P^2$, with the initial cluster given by the middle vertex of Figure~\ref{fig:three_graphs}, so that $x_1$ and $x_2$ are the cluster variables of the unitypes $(1,2;L)$ and $(2,1;L)$.
The cluster variable of the unitype $(1,5;2L)$ at the left vertex of the figure is $(x_1^3+1)/x_2$, with denominator vector $(0,1)$, and we have
\begin{align*}
(1,5;2L) \resprod (1,2;L) &= 2 - \min(2,5) = 0,\\
(1,5;2L) \resprod (2,1;L) &= 2 - \min(1,10) = 1.
\end{align*}
One step further to the left, the unitype $(1,2;L)$ is replaced by $(2,13;5L)$, whose cluster variable is
\[
\frac{(x_1^3+1)^3 + x_2^3}{x_1 x_2^3},
\]
with denominator vector $(1,3)$, and we have
\begin{align*}
(2,13;5L) \resprod (1,2;L) &= 5 - \min(4,13) = 1,\\
(2,13;5L) \resprod (2,1;L) &= 5 - \min(2,26) = 3.
\end{align*}
\end{example}

\begin{example}\label{ex:denominators_F1}
Let $X = F_1$, with unitypes written as $(p,q;d,m)$ for the class $dL - mE$, and with the initial cluster $\{x_1,x_2,x_3\}$ given by the vertex $\{T^0_1,T^0_2,T^0_3\} = \{(2,1;1,0),(1,1;1,1),(1,2;1,0)\}$ at the center of Figure~\ref{fig:ex_F1}, whose unitypes sit at the vertices $1,2,3$ of the quiver of Example~\ref{ex:intro_F1}.
Table~\ref{tab:ex_F1} lists the unitypes $T$ on the faces around the pentagon of $T^0_1$ in that figure, with their cluster variables $x_T$.
The vertices of the pentagon are the sets $\{T^0_1,T,T'\}$ for consecutive rows $T,T'$, cyclically, with clusters $\{x_1,x_T,x_{T'}\}$, and the $i$th entry of the denominator vector of $x_T$ is $T \resprod T^0_i$.
\end{example}

\begin{table}[!htbp]
\centering
\begin{tabular}{ccc}
$T$ & $x_T$ & $(T \resprod T^0_1,\ T \resprod T^0_2,\ T \resprod T^0_3)$ \\
\hline
$(1,2;1,0)$ & $x_3$ & $(0,0,-1)$ \\
$(1,1;1,1)$ & $x_2$ & $(0,-1,0)$ \\
$(4,1;2,1)$ & $(1 + x_1^2 x_2)/x_3$ & $(0,0,1)$ \\
$(5,1;2,0)$ & $(x_1 + x_3 + x_1^3 x_2)/(x_2 x_3)$ & $(0,1,1)$ \\
$(1,0;0,-1)$ & $(x_1 + x_3)/x_2$ & $(0,1,0)$ \\
\end{tabular}
\caption{The faces around the pentagon $(2,1;1,0) \leftrightarrow x_1$ of Figure~\ref{fig:ex_F1}, with their cluster variables and their resolution pairings with the center.}
\label{tab:ex_F1}
\end{table}

\begin{proof}[Proof of Proposition~\ref{prop:denominators}]
We fix an index $h$, and we show that the $h$th entry $d(x_T)$ of the denominator vector of $x_T$ is $T \resprod T^0_h$, by comparing how the two sides change under mutation.

We begin with the cluster variables.
To distinguish the fixed cluster from the other ones, we put $a_i := x_{T^0_i}$, and for a nonzero rational function $f$ in $a_1,\dots,a_\ell$ we denote by $-d(f)$ its order of vanishing along $a_h = 0$.
If $f$ is a Laurent polynomial then $-d(f)$ is the smallest exponent of $a_h$ in it, so for a cluster variable $x$ the number $d(x)$ is indeed the $h$th entry of its denominator vector.
Consider the exchange relation $x_k x_k' = M_+ + M_-$ at a seed with cluster $\{x_1,\dots,x_\ell\}$ and exchange matrix $(b_{ij})$, where $M_\pm := \prod_i x_i^{[\pm b_{ik}]_+}$.
All cluster variables are obtained from $a_1,\dots,a_\ell$ by additions, multiplications and divisions, without any subtractions, so each of $M_\pm$ is a quotient $F/G$ of nonzero polynomials in $a_1,\dots,a_\ell$ with nonnegative coefficients.
The lowest order terms of $F$ and $G$ in $a_h$ again have nonnegative coefficients.
Hence the leading coefficient of $F/G$ at $a_h = 0$ is a rational function of the other $a_i$ which takes positive values whenever these are positive.
It follows that the leading coefficients of $M_+$ and $M_-$ cannot cancel, and we have $d(M_+ + M_-) = \max(d(M_+),d(M_-))$.
Since $d$ is additive on products, it follows that
\begin{equation}\label{eq:denominator_recursion}
d(x_k) + d(x_k') = \max\Big( \sum_i [b_{ik}]_+ \, d(x_i),\ \sum_i [-b_{ik}]_+ \, d(x_i) \Big)
\end{equation}
(cf.~\cite[(7.6) and~(7.7)]{fomin2007cluster}).

We now turn to the intersection numbers.
Let $\calN \subset X$ be the uninodal anticanonical curve chosen in the proof of Theorem~\ref{thm:quiver}, with the ordering of its branches, and let $Z := Z_{T^0_h}$ be the exceptional curve of $T^0_h$ (see Corollary~\ref{cor:unitypes_exceptional_curves}).
Let $\tormod$ be a toric model of $(X,\calN)$ with edge blowup directions $v_1,\dots,v_\ell$, and consider its elementary transformation at $s_k$ as in \S\ref{sec:elementary}, on a corner blowup $\wt{X}$ which also resolves $T^0_h$, so that $Z \subset \wt{X}$.
We put $n_i := Z \cdot \mathbb{E}_i$, $n_k' := Z \cdot \mathbb{E}_k'$ and $b_{ij} := \det(v_i,v_j)$.
Since $Z \cdot \wt{\calN} = c_1([Z]) = 1$, the curve $Z$ meets exactly one component $D_\rho$ of $\wt{\calN}$, with $Z \cdot D_\rho = 1$, and we put $r := \det(v_k,u_\rho)$.
Principal divisors have intersection number zero with $Z$, so from \eqref{eq:div_character} with $m = \det(v_k,\cdot)$ and from \eqref{eq:div_one_plus_y} we have
\[
r + \sum_i b_{ik} \, n_i = 0 \qquad \text{and} \qquad n_k + n_k' = [r]_+ + \sum_i [b_{ik}]_+ \, n_i.
\]
Since $b_{ik} = [b_{ik}]_+ - [-b_{ik}]_+$, we conclude that
\begin{equation}\label{eq:intersection_recursion}
n_k + n_k' = \max\Big( \sum_i [b_{ik}]_+ \, n_i,\ \sum_i [-b_{ik}]_+ \, n_i \Big).
\end{equation}

It remains to compare the two recursions.
By Theorem~\ref{thm:ut_is_tm}, the curves $Z_{T^0_1},\dots,Z_{T^0_\ell}$ are the exceptional curves of a toric model $\tormod^0$ of $(X,\calN)$, which we label so that its $i$th exceptional curve is $Z_{T^0_i}$.
Here we have $Z \cdot Z = -1 = d(a_h)$, and $Z \cdot Z_{T^0_i} = T^0_h \resprod T^0_i = 0 = d(a_i)$ for $i \neq h$.
Recall from the proof of Theorem~\ref{thm:quiver} that an elementary transformation at the center of $Z_T$ corresponds to the mutation at $x_T$.
More precisely, let $\mathbb{E}_1,\dots,\mathbb{E}_\ell$ be the exceptional curves of a toric model of $(X,\calN)$ obtained from $\tormod^0$ by a sequence of elementary transformations, where at each step the new curve keeps the label of the one which it replaces, and let $v_1,\dots,v_\ell$ be its edge blowup directions.
Then the same sequence of mutations takes the labeled seed with cluster $(a_1,\dots,a_\ell)$ to one whose $i$th cluster variable is $x_T$ for the unitype $T$ with $Z_T = \mathbb{E}_i$ (see Proposition~\ref{prop:curves_are_cluster_variables} and the proof of Corollary~\ref{cor:tm_is_ex_uninodal}), and whose exchange matrix is $(\det(v_i,v_j))$, up to a common sign (see \eqref{eq:quiv_mutation}).
Changing this sign exchanges the two sums in \eqref{eq:denominator_recursion}, so \eqref{eq:denominator_recursion} and \eqref{eq:intersection_recursion} are the same recursion, and by induction on the length of the sequence we have $Z \cdot Z_T = d(x_T)$ for all of these $T$.
This includes every unitype $T$ in $X$, since $Z_T$ is an exceptional curve of some toric model of $(X,\calN)$ (see Proposition~\ref{prop:disjoint_curves_toric_model}), which is equivalent to one obtained from $\tormod^0$ by a sequence of elementary transformations (see Theorem~\ref{thm:toric_models_connected}).
Finally, we have $Z \cdot Z_T = T \resprod T^0_h$, by Corollary~\ref{cor:unitypes_exceptional_curves} if $T \neq T^0_h$, and since both sides are $-1$ if $T = T^0_h$.
\end{proof}

\begin{rmk}\label{rmk:denominators_surfaces}
Proposition~\ref{prop:denominators} is analogous to a result of Fomin, Shapiro and Thurston for the cluster algebras associated with triangulated surfaces.
There the cluster variables are indexed by tagged arcs on the surface, in place of exceptional curves, and the entries of their denominator vectors are suitably modified intersection numbers with the arcs of the initial triangulation (see \cite[Def.~8.4 and Thm.~8.6]{fomin2008cluster} for the precise statement and its hypotheses).
In our case the corresponding numbers are intersection numbers of algebraic curves, since $T \resprod T' = Z_T \cdot Z_{T'}$ for $T \neq T'$ (recall Corollary~\ref{cor:unitypes_exceptional_curves}), while both sides are $-1$ for $T = T'$.
\end{rmk}

\subsection{Blowups in arbitrary position}\label{sec:arbitrary_position}

We end this section by proving Corollary~\ref{cor:symplectic_B}, which says that Theorem~\ref{thm:quiver} also computes the graph of symplectic unitypes for any symplectic form on $\C P^1 \times \C P^1$ or on a blowup of $\C P^2$, whatever the positions and the sizes of the blowups.
Recall that for a closed symplectic four-manifold $(M,\omega)$, the graph $\Gaut(M,\omega)$ is defined as in Definition~\ref{defn:unitype_graph}, with $\ell := b_2(M) + 1$ and with the symplectic unitypes in $(M,\omega)$ in place of the unitypes in $X$.
The proof combines Theorem~\ref{thm:quiver} with the deformation invariance of symplectic unitypes (see Proposition~\ref{prop:deformation_invariance}) and a theorem of Li on the space of symplectic forms.

\begin{proof}[Proof of Corollary~\ref{cor:symplectic_B}]
Let $(M,\omega)$ be diffeomorphic to $\C P^1 \times \C P^1$, respectively to the blowup of $\C P^2$ at $k \geq 0$ points, so that $X$ is $\C P^1 \times \C P^1$, respectively the blowup of $\C P^2$ at $k$ very general smooth points of an irreducible nodal cubic.
This surface contains no smooth rational $(-2)$-curves and admits a uninodal anticanonical curve.
If $X = \C P^1 \times \C P^1$, then the first claim holds since such a curve $R$ would have $c_1([R]) = 0$ by the adjunction formula, while $-K_X$ is ample, and the second then follows from Lemma~\ref{lem:classification}(1).
Otherwise the proper transform of the cubic is a uninodal anticanonical curve, and the first claim holds by Remark~\ref{rmk:classification_cases}.
Let $\eta$ be a K\"ahler form on $X$.
Since $M$ and $X$ are diffeomorphic, there is a diffeomorphism $f \colon M \to X$ such that $f_*\omega$ and $\eta$ are joined by a path of symplectic forms (see \cite[Thm.~3.5]{li2008space}).\footnote{Strictly speaking, \cite{li2008space} uses diffeomorphisms which preserve the orientations given by $\omega$ and $\eta$, but here this is no restriction, since $\C P^1 \times \C P^1$ and the blowup of $\C P^2$ at one point have orientation-reversing diffeomorphisms. For the other surfaces every diffeomorphism $M \to X$ preserves these orientations, since $X$ with the reversed orientation is $\overline{\C P}{}^2$, which has $b^+ = 0$, or $\#_k \C P^2 \# \overline{\C P}{}^2$ with $k \geq 2$, which has no symplectic form inducing this orientation (see \cite{taubes1994seiberg}).}

The isomorphism $f_*$ on second homology then preserves the intersection form and takes the first Chern class of $\omega$ to that of $\eta$, so it preserves candidate sesquitypes and the resolution pairing.
By Proposition~\ref{prop:deformation_invariance}, it also identifies the symplectic unitypes in $(M,\omega)$ with those in $(X,\eta)$, which are the unitypes in $X$ by Theorem~\ref{thm:uni_are_wp}.
Since $b_2(M) = b_2(X)$, we conclude that $\Gaut(M,\omega) \cong \Gaut(X)$, and the claim follows from Theorem~\ref{thm:quiver}.
\end{proof}

\begin{rmk}\label{rmk:algebraic_unitypes_positions}
In contrast with Corollary~\ref{cor:symplectic_B}, algebraic unitypes do depend on the positions of the blown up points, which is why Theorem~\ref{thm:uni_are_wp} needs a hypothesis on $X$ (see Example~\ref{ex:collinear}).
\end{rmk}

\section{Unitypes in degree $8$ del Pezzo surfaces}\label{sec:examples}

In this section we describe the unitype graphs of the two surfaces for which $Q_X$ has three vertices, namely $F_1$ in \S\ref{sec:examples_F1} and $\C P^1 \times \C P^1$ in \S\ref{sec:examples_P1P1}.
By Theorem~\ref{thm:quiver}, these are the graphs $\Gamma_3$ and $\Gamma_4$ of Warkentin's classification, which we met in \S\ref{sec:intro_examples} and \S\ref{sec:rank3}, and we now label selected faces by their unitypes and describe the symmetries of the two pictures.

\subsection{\texorpdfstring{The surface $F_1$}{The surface F1}}\label{sec:examples_F1}

\begin{figure}[!htbp]
\centering
\begin{tikzpicture}[x=1.33cm, y=0.82cm]
  \draw[very thick] (-4.00,0.30) -- (-3.00,-0.30);
  \draw[very thick] (-3.00,-0.30) -- (-2.00,0.30);
  \draw[very thick] (-2.00,0.30) -- (-1.00,-0.30);
  \draw[very thick] (-1.00,-0.30) -- (0.00,0.30);
  \draw[very thick] (0.00,0.30) -- (1.00,-0.30);
  \draw[very thick] (1.00,-0.30) -- (2.00,0.30);
  \draw[very thick] (2.00,0.30) -- (3.00,-0.30);
  \draw[very thick] (3.00,-0.30) -- (4.00,0.30);
  \draw[very thick, dotted] (-4.60,-0.18) -- (-4.00,0.30);
  \draw[very thick, dotted] (4.00,0.30) -- (4.60,-0.18);
  \draw (-4.00,0.30) -- (-4.00,1.30);
  \draw (-3.00,-0.30) -- (-3.00,-1.30);
  \draw (-2.00,0.30) -- (-2.00,1.30);
  \draw (-1.00,-0.30) -- (-1.00,-1.30);
  \draw (0.00,0.30) -- (0.00,1.30);
  \draw (1.00,-0.30) -- (1.00,-1.30);
  \draw (2.00,0.30) -- (2.00,1.30);
  \draw (3.00,-0.30) -- (3.00,-1.30);
  \draw (4.00,0.30) -- (4.00,1.30);
  \draw[dotted] (-4.00,1.30) -- (-4.60,1.30);
  \draw[dotted] (-3.00,-1.30) -- (-3.60,-1.30);
  \draw (-3.00,-1.30) -- (-1.00,-1.30);
  \draw (-2.00,1.30) -- (0.00,1.30);
  \draw (0.00,1.30) -- (2.00,1.30);
  \draw (1.00,-1.30) -- (3.00,-1.30);
  \draw[dotted] (3.00,-1.30) -- (3.60,-1.30);
  \draw[dotted] (4.00,1.30) -- (4.60,1.30);
  \draw (-4.00,1.30) -- (-4.00,1.75);
  \draw (-4.00,1.75) -- (-4.40,2.30);
  \draw (-4.00,1.75) -- (-3.60,2.30);
  \draw[dotted] (-4.40,2.30) -- (-4.62,2.71);
  \draw[dotted] (-4.40,2.30) -- (-4.18,2.71);
  \draw[dotted] (-3.60,2.30) -- (-3.82,2.71);
  \draw[dotted] (-3.60,2.30) -- (-3.38,2.71);
  \draw (-2.00,1.30) -- (-2.00,1.75);
  \draw (-2.00,1.75) -- (-2.40,2.30);
  \draw (-2.00,1.75) -- (-1.60,2.30);
  \draw[dotted] (-2.40,2.30) -- (-2.62,2.71);
  \draw[dotted] (-2.40,2.30) -- (-2.18,2.71);
  \draw[dotted] (-1.60,2.30) -- (-1.82,2.71);
  \draw[dotted] (-1.60,2.30) -- (-1.38,2.71);
  \draw (-1.00,-1.30) -- (-1.00,-1.75);
  \draw (-1.00,-1.75) -- (-1.40,-2.30);
  \draw (-1.00,-1.75) -- (-0.60,-2.30);
  \draw[dotted] (-1.40,-2.30) -- (-1.62,-2.71);
  \draw[dotted] (-1.40,-2.30) -- (-1.18,-2.71);
  \draw[dotted] (-0.60,-2.30) -- (-0.82,-2.71);
  \draw[dotted] (-0.60,-2.30) -- (-0.38,-2.71);
  \draw (1.00,-1.30) -- (1.00,-1.75);
  \draw (1.00,-1.75) -- (0.60,-2.30);
  \draw (1.00,-1.75) -- (1.40,-2.30);
  \draw[dotted] (0.60,-2.30) -- (0.38,-2.71);
  \draw[dotted] (0.60,-2.30) -- (0.82,-2.71);
  \draw[dotted] (1.40,-2.30) -- (1.18,-2.71);
  \draw[dotted] (1.40,-2.30) -- (1.62,-2.71);
  \draw (2.00,1.30) -- (2.00,1.75);
  \draw (2.00,1.75) -- (1.60,2.30);
  \draw (2.00,1.75) -- (2.40,2.30);
  \draw[dotted] (1.60,2.30) -- (1.38,2.71);
  \draw[dotted] (1.60,2.30) -- (1.82,2.71);
  \draw[dotted] (2.40,2.30) -- (2.18,2.71);
  \draw[dotted] (2.40,2.30) -- (2.62,2.71);
  \draw (4.00,1.30) -- (4.00,1.75);
  \draw (4.00,1.75) -- (3.60,2.30);
  \draw (4.00,1.75) -- (4.40,2.30);
  \draw[dotted] (3.60,2.30) -- (3.38,2.71);
  \draw[dotted] (3.60,2.30) -- (3.82,2.71);
  \draw[dotted] (4.40,2.30) -- (4.18,2.71);
  \draw[dotted] (4.40,2.30) -- (4.62,2.71);
  \fill (-4.00,0.30) circle (1.3pt);
  \fill (-4.00,1.30) circle (1.3pt);
  \fill (-3.00,-0.30) circle (1.3pt);
  \fill (-3.00,-1.30) circle (1.3pt);
  \fill (-2.00,0.30) circle (1.3pt);
  \fill (-2.00,1.30) circle (1.3pt);
  \fill (-1.00,-0.30) circle (1.3pt);
  \fill (-1.00,-1.30) circle (1.3pt);
  \fill (0.00,0.30) circle (1.3pt);
  \fill (0.00,1.30) circle (1.3pt);
  \fill (1.00,-0.30) circle (1.3pt);
  \fill (1.00,-1.30) circle (1.3pt);
  \fill (2.00,0.30) circle (1.3pt);
  \fill (2.00,1.30) circle (1.3pt);
  \fill (3.00,-0.30) circle (1.3pt);
  \fill (3.00,-1.30) circle (1.3pt);
  \fill (4.00,0.30) circle (1.3pt);
  \fill (4.00,1.30) circle (1.3pt);
  \fill (-4.00,1.75) circle (1.3pt);
  \fill (-4.40,2.30) circle (1.3pt);
  \fill (-3.60,2.30) circle (1.3pt);
  \fill (-2.00,1.75) circle (1.3pt);
  \fill (-2.40,2.30) circle (1.3pt);
  \fill (-1.60,2.30) circle (1.3pt);
  \fill (-1.00,-1.75) circle (1.3pt);
  \fill (-1.40,-2.30) circle (1.3pt);
  \fill (-0.60,-2.30) circle (1.3pt);
  \fill (1.00,-1.75) circle (1.3pt);
  \fill (0.60,-2.30) circle (1.3pt);
  \fill (1.40,-2.30) circle (1.3pt);
  \fill (2.00,1.75) circle (1.3pt);
  \fill (1.60,2.30) circle (1.3pt);
  \fill (2.40,2.30) circle (1.3pt);
  \fill (4.00,1.75) circle (1.3pt);
  \fill (3.60,2.30) circle (1.3pt);
  \fill (4.40,2.30) circle (1.3pt);
  \node[font=\scriptsize, inner sep=0.5pt, fill=white] at (-2.00,-0.58) {$(1,4;2,1)$};
  \node[font=\scriptsize, inner sep=0.5pt, fill=white] at (-1.00,0.58) {$(1,2;1,0)$};
  \node[font=\scriptsize, inner sep=0.5pt, fill=white] at (0.00,-0.85) {$(1,1;1,1)$};
  \node[font=\scriptsize, inner sep=0.5pt, fill=white] at (1.00,0.58) {$(2,1;1,0)$};
  \node[font=\scriptsize, inner sep=0.5pt, fill=white] at (2.00,-0.58) {$(4,1;2,1)$};
  \node[font=\scriptsize, inner sep=0.5pt, fill=white] at (-3.00,0.80) {$(1,5;2,0)$};
  \node[font=\scriptsize, inner sep=0.5pt, fill=white] at (3.00,0.80) {$(5,1;2,0)$};
  \node[font=\tiny, inner sep=0.5pt, fill=white] at (-3.65,-0.80) {$(2,11;5,2)$};
  \node[font=\tiny, inner sep=0.5pt, fill=white] at (3.65,-0.80) {$(11,2;5,2)$};
  \node[font=\scriptsize, inner sep=0.5pt, fill=white] at (0.00,1.95) {$(1,0;0,-1)$};
  \node[font=\scriptsize, inner sep=0.5pt, fill=white] at (-3.00,-1.95) {$(1,6;3,2)$};
  \node[font=\scriptsize, inner sep=0.5pt, fill=white] at (3.00,-1.95) {$(6,1;3,2)$};
  \node[font=\tiny, inner sep=0.5pt, fill=white] at (-4.00,2.90) {$(8,47;20,5)$};
  \node[font=\tiny, inner sep=0.5pt, fill=white] at (-2.00,2.90) {$(2,13;5,0)$};
  \node[font=\tiny, inner sep=0.5pt, fill=white] at (-1.00,-2.90) {$(1,8;4,3)$};
  \node[font=\tiny, inner sep=0.5pt, fill=white] at (1.00,-2.90) {$(8,1;4,3)$};
  \node[font=\tiny, inner sep=0.5pt, fill=white] at (2.00,2.90) {$(13,2;5,0)$};
  \node[font=\tiny, inner sep=0.5pt, fill=white] at (4.00,2.90) {$(47,8;20,5)$};
\end{tikzpicture}
\caption{Part of the unitype graph of $F_1$, with selected faces labeled by their unitypes $(p,q;d,m)$. Each vertex is the set of the three unitypes on the faces around it, and dotted edges continue the picture.}
\label{fig:ex_F1}
\end{figure}
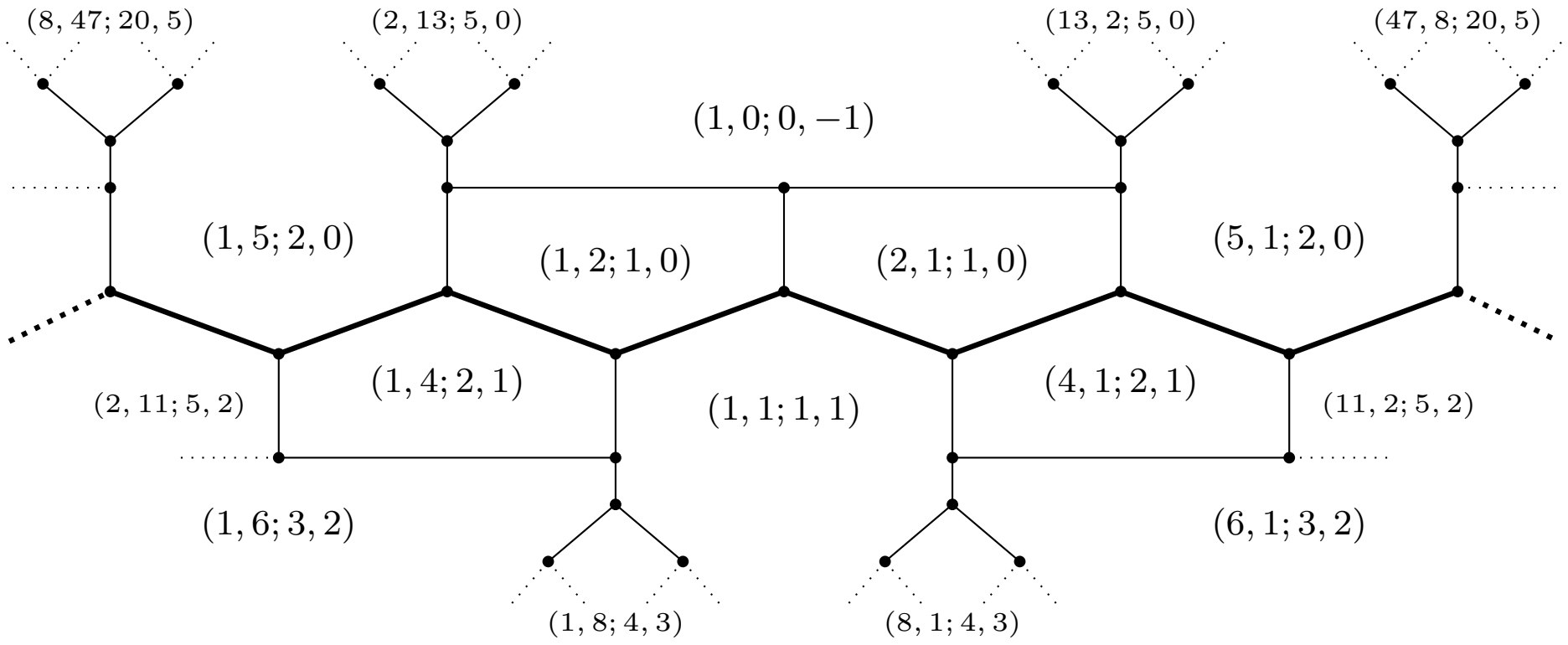

For $F_1$, we write $(p,q;d,m)$ for the unitype $(p,q;dL - mE)$, as in \S\ref{sec:sesquitypes}.
Figure~\ref{fig:ex_F1} shows part of the unitype graph of $F_1$, drawn as in \cite[Fig.~10.3]{warkentin}.

The main features of this picture are the following.
\begin{itemize}
\item Each face carries a unitype, and each vertex is the set of the three unitypes on the faces around it (recall Remark~\ref{rmk:intro_faces}, and cf.~the discussion after \cite[Thm.~10.9]{warkentin}).
\item Two distinct unitypes have resolution pairing zero if and only if their faces have a common vertex (see Proposition~\ref{prop:disjoint_curves_toric_model} and Theorem~\ref{thm:ut_is_tm}).
\item The bold line is the chain of canonical transjectives of \S\ref{sec:rank3}, and to the right of the center the unitypes along it give the outer corners of the infinite staircase of $F_1$ with its monotone symplectic form.
\item The only bounded faces are pentagons, which lie along the bold line, and beyond them the graph consists of trees.
\item The symmetries of the picture are generated by a reflection, which exchanges $p$ and $q$, and a glide reflection along the bold line, and they are closely related to the automorphisms of $F_1 \setminus \calN$.
\end{itemize}

\NI In more detail, the figure is centered at the vertex $\{(2,1;1,0),(1,1;1,1),(1,2;1,0)\}$, whose unitypes are those of the two lines tangent to the branches of $\calN$ at its node and, in the middle, of the line through the node and the blown up point (cf.~Example~\ref{ex:intro_F1}).
The faces along the bold line, alternately above and below it, carry the unitypes
\[
\dots,(1,2;1,0),(1,1;1,1),(2,1;1,0),(4,1;2,1),(5,1;2,0),(11,2;5,2),\dots,
\]
which we denote by $U_t$ for $t \in \Z$, from left to right, with $U_0 = (1,1;1,1)$.
The face of $U_t$ is a pentagon if $3 \nmid t$ and unbounded if $3 \mid t$, and for $t \geq 1$ the unitypes $U_t$ correspond to the perfect exceptional classes which give the outer corners of the infinite staircase of $F_1$ with its monotone symplectic form (see \cite[Thm.~1.19 and Table~1.18]{cristofaro2020infinite}, \cite[Lem.~4.3.1]{magill2022staircase} and Remark~\ref{rmk:intro_F1_history}).

To make this precise, we call a bijection of the set of unitypes in $X$ which preserves the resolution pairing a \hl{unitype symmetry} of $X$.
It induces an automorphism of the unitype graph which permutes its faces.\footnote{As an abstract graph, $\Gaut(F_1)$ has many more automorphisms, which exchange the two subtrees below a vertex of one of its trees. These do not respect the faces, so they do not come from unitype symmetries.}
One unitype symmetry is the exchange $\sigma(p,q;A) := (q,p;A)$ of the two branches of $\calN$ (recall Remark~\ref{rmk:pq_swap}).
Another is the \hl{shift}, which for $X = F_1$ or $\C P^1 \times \C P^1$ is given by
\begin{equation}\label{eq:shift}
S(p,q;A) := (6p-q,\ p;\ -pK_X - A) \qquad \text{for } q \leq 6p,
\end{equation}
i.e. $S(p,q;d,m) = (6p-q,\, p;\, 3p-d,\, p-m)$ in the case of $F_1$.\footnote{For $q > 6p$ we put $S(p,q;A) := (p+6r,\ r;\ -(p+r)K_X - A)$ with $r := q - 6p$, for instance $S(2,13;5,0) = (8,1;4,3)$ in Figure~\ref{fig:ex_F1}. With this definition $S$ is a bijection on types, whose inverse is its conjugate by the exchange of $p$ and $q$.}
Note that the composite $S \circ \sigma$ has order $2$, since $S^{-1} = \sigma \circ S \circ \sigma$, and that for $p > 6q$ it is given by
\[
S \circ \sigma(p,q;A) = (6p-35q,\ p-6q;\ -(p-5q)K_X - A).
\]
For $X = F_1$ this agrees with the reflection $R$ of \cite[(2.1.6) and Def.~2.2.3]{magillmcd2021}.
In Figure~\ref{fig:ex_F1}, for instance, $S \circ \sigma$ exchanges the faces labeled $(8,1;4,3)$ and $(13,2;5,0)$.

\begin{prop}\label{prop:symmetries_F1}
The unitype symmetries of $F_1$ form an infinite dihedral group, generated by $\sigma$ and $S$.
\end{prop}

\NI In Figure~\ref{fig:ex_F1}, $\sigma$ is the reflection in the vertical line through the center, and $S$ is the glide reflection which moves three steps to the right along the bold line and exchanges its two sides, so that $\sigma(U_t) = U_{-t}$ and $S(U_t) = U_{t+3}$.
For instance, $S$ takes the face of $(1,0;0,-1)$ at the top of the figure to that of $(6,1;3,2)$ at the bottom.
We omit the proof of Proposition~\ref{prop:symmetries_F1}, and we leave it to the reader to check the other features of the picture with the mutation rule of Proposition~\ref{prop:mutation_formula}.

These unitype symmetries have a geometric origin, which is best seen in terms of automorphisms.
For a del Pezzo surface $X$ of degree at least $4$ with a uninodal anticanonical curve $\calN$, Koll\'ar constructed two involutions $\iota_+$ and $\iota_-$ of $X \setminus \calN$ from Geiser involutions (see \cite[(23)]{Kol}, where they are denoted by $\sigma_+$ and $\sigma_-$), and proved the following.

\begin{thm}[{\cite[Cor.~37]{Kol}}]\label{thm:kollar_automorphisms}
The automorphism group of $X \setminus \calN$ is generated by $\iota_+$, $\iota_-$ and the automorphisms of the pair $(X,\calN)$.
\end{thm}

\NI The involutions $\iota_+$ and $\iota_-$ are closely related to the generalized Orevkov twist of \cite[\S2.2]{mcduff2024singular}.
They take well-placed unicurves to well-placed unicurves (see \cite[Cor.~31]{Kol}), and on unitypes in $F_1$ we have $S = \sigma \circ \iota_+ = \iota_- \circ \sigma$ for a suitable labeling of the two involutions (cf.~\cite[\S3]{sesqui}).
For a general $\calN$ the pair $(F_1,\calN)$ has no automorphisms (see \cite[(26)]{Kol}), so that $\iota_+$ and $\iota_-$ generate the automorphism group of $F_1 \setminus \calN$.
The unitype symmetries which they induce form a subgroup of index two of the group of Proposition~\ref{prop:symmetries_F1}, which contains neither $\sigma$ nor $S$.

\needspace{0.45\textheight}
\subsection{\texorpdfstring{The surface $\C P^1 \times \C P^1$}{The surface CP1 x CP1}}\label{sec:examples_P1P1}

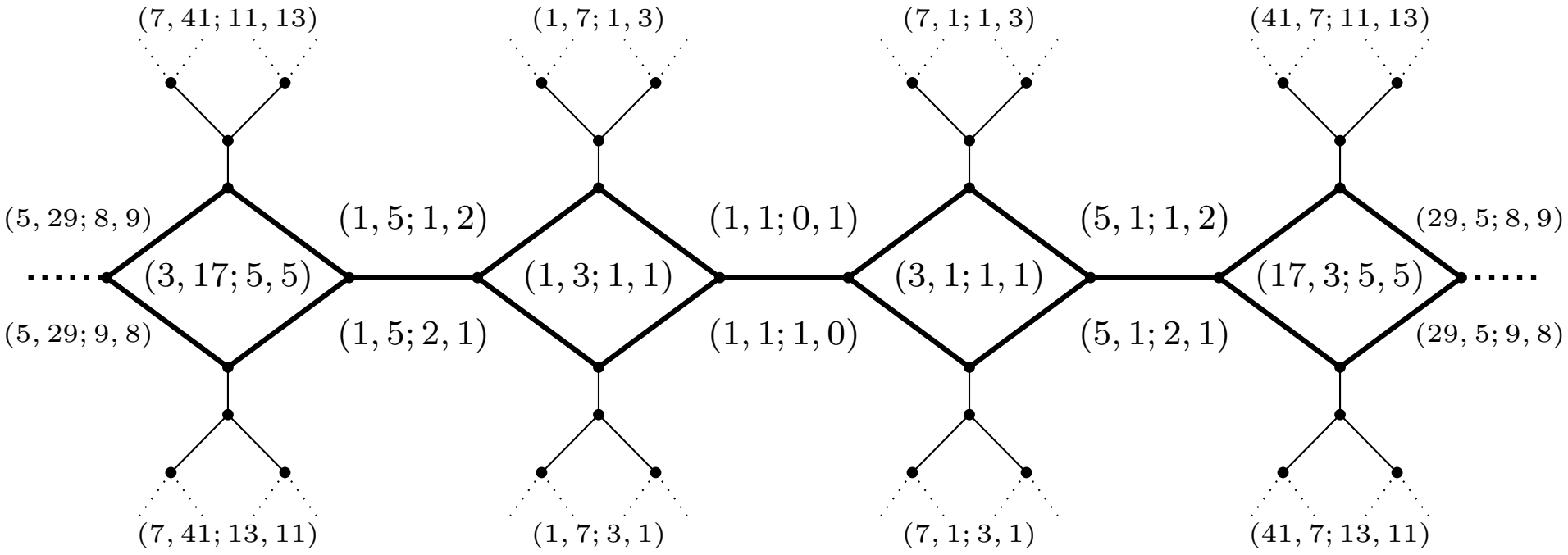
\begin{figure}[!htbp]
\centering
\begin{tikzpicture}[x=1.15cm, y=0.85cm]
  \draw[very thick] (-4.75,0.00) -- (-3.90,0.85);
  \draw[very thick] (-3.90,0.85) -- (-3.05,0.00);
  \draw[very thick] (-3.05,0.00) -- (-3.90,-0.85);
  \draw[very thick] (-3.90,-0.85) -- (-4.75,0.00);
  \draw[very thick] (-2.15,0.00) -- (-1.30,0.85);
  \draw[very thick] (-1.30,0.85) -- (-0.45,0.00);
  \draw[very thick] (-0.45,0.00) -- (-1.30,-0.85);
  \draw[very thick] (-1.30,-0.85) -- (-2.15,0.00);
  \draw[very thick] (0.45,0.00) -- (1.30,0.85);
  \draw[very thick] (1.30,0.85) -- (2.15,0.00);
  \draw[very thick] (2.15,0.00) -- (1.30,-0.85);
  \draw[very thick] (1.30,-0.85) -- (0.45,0.00);
  \draw[very thick] (3.05,0.00) -- (3.90,0.85);
  \draw[very thick] (3.90,0.85) -- (4.75,0.00);
  \draw[very thick] (4.75,0.00) -- (3.90,-0.85);
  \draw[very thick] (3.90,-0.85) -- (3.05,0.00);
  \draw[very thick] (-3.05,0.00) -- (-2.15,0.00);
  \draw[very thick] (-0.45,0.00) -- (0.45,0.00);
  \draw[very thick] (2.15,0.00) -- (3.05,0.00);
  \draw[very thick, dotted] (-5.30,0.00) -- (-4.75,0.00);
  \draw[very thick, dotted] (4.75,0.00) -- (5.30,0.00);
  \draw (-3.90,0.85) -- (-3.90,1.30);
  \draw (-3.90,1.30) -- (-4.30,1.85);
  \draw (-3.90,1.30) -- (-3.50,1.85);
  \draw[dotted] (-4.30,1.85) -- (-4.52,2.26);
  \draw[dotted] (-4.30,1.85) -- (-4.08,2.26);
  \draw[dotted] (-3.50,1.85) -- (-3.72,2.26);
  \draw[dotted] (-3.50,1.85) -- (-3.28,2.26);
  \draw (-3.90,-0.85) -- (-3.90,-1.30);
  \draw (-3.90,-1.30) -- (-4.30,-1.85);
  \draw (-3.90,-1.30) -- (-3.50,-1.85);
  \draw[dotted] (-4.30,-1.85) -- (-4.52,-2.26);
  \draw[dotted] (-4.30,-1.85) -- (-4.08,-2.26);
  \draw[dotted] (-3.50,-1.85) -- (-3.72,-2.26);
  \draw[dotted] (-3.50,-1.85) -- (-3.28,-2.26);
  \draw (-1.30,0.85) -- (-1.30,1.30);
  \draw (-1.30,1.30) -- (-1.70,1.85);
  \draw (-1.30,1.30) -- (-0.90,1.85);
  \draw[dotted] (-1.70,1.85) -- (-1.92,2.26);
  \draw[dotted] (-1.70,1.85) -- (-1.48,2.26);
  \draw[dotted] (-0.90,1.85) -- (-1.12,2.26);
  \draw[dotted] (-0.90,1.85) -- (-0.68,2.26);
  \draw (-1.30,-0.85) -- (-1.30,-1.30);
  \draw (-1.30,-1.30) -- (-1.70,-1.85);
  \draw (-1.30,-1.30) -- (-0.90,-1.85);
  \draw[dotted] (-1.70,-1.85) -- (-1.92,-2.26);
  \draw[dotted] (-1.70,-1.85) -- (-1.48,-2.26);
  \draw[dotted] (-0.90,-1.85) -- (-1.12,-2.26);
  \draw[dotted] (-0.90,-1.85) -- (-0.68,-2.26);
  \draw (1.30,0.85) -- (1.30,1.30);
  \draw (1.30,1.30) -- (0.90,1.85);
  \draw (1.30,1.30) -- (1.70,1.85);
  \draw[dotted] (0.90,1.85) -- (0.68,2.26);
  \draw[dotted] (0.90,1.85) -- (1.12,2.26);
  \draw[dotted] (1.70,1.85) -- (1.48,2.26);
  \draw[dotted] (1.70,1.85) -- (1.92,2.26);
  \draw (1.30,-0.85) -- (1.30,-1.30);
  \draw (1.30,-1.30) -- (0.90,-1.85);
  \draw (1.30,-1.30) -- (1.70,-1.85);
  \draw[dotted] (0.90,-1.85) -- (0.68,-2.26);
  \draw[dotted] (0.90,-1.85) -- (1.12,-2.26);
  \draw[dotted] (1.70,-1.85) -- (1.48,-2.26);
  \draw[dotted] (1.70,-1.85) -- (1.92,-2.26);
  \draw (3.90,0.85) -- (3.90,1.30);
  \draw (3.90,1.30) -- (3.50,1.85);
  \draw (3.90,1.30) -- (4.30,1.85);
  \draw[dotted] (3.50,1.85) -- (3.28,2.26);
  \draw[dotted] (3.50,1.85) -- (3.72,2.26);
  \draw[dotted] (4.30,1.85) -- (4.08,2.26);
  \draw[dotted] (4.30,1.85) -- (4.52,2.26);
  \draw (3.90,-0.85) -- (3.90,-1.30);
  \draw (3.90,-1.30) -- (3.50,-1.85);
  \draw (3.90,-1.30) -- (4.30,-1.85);
  \draw[dotted] (3.50,-1.85) -- (3.28,-2.26);
  \draw[dotted] (3.50,-1.85) -- (3.72,-2.26);
  \draw[dotted] (4.30,-1.85) -- (4.08,-2.26);
  \draw[dotted] (4.30,-1.85) -- (4.52,-2.26);
  \fill (-4.75,0.00) circle (1.3pt);
  \fill (-3.90,0.85) circle (1.3pt);
  \fill (-3.05,0.00) circle (1.3pt);
  \fill (-3.90,-0.85) circle (1.3pt);
  \fill (-2.15,0.00) circle (1.3pt);
  \fill (-1.30,0.85) circle (1.3pt);
  \fill (-0.45,0.00) circle (1.3pt);
  \fill (-1.30,-0.85) circle (1.3pt);
  \fill (0.45,0.00) circle (1.3pt);
  \fill (1.30,0.85) circle (1.3pt);
  \fill (2.15,0.00) circle (1.3pt);
  \fill (1.30,-0.85) circle (1.3pt);
  \fill (3.05,0.00) circle (1.3pt);
  \fill (3.90,0.85) circle (1.3pt);
  \fill (4.75,0.00) circle (1.3pt);
  \fill (3.90,-0.85) circle (1.3pt);
  \fill (-3.90,1.30) circle (1.3pt);
  \fill (-4.30,1.85) circle (1.3pt);
  \fill (-3.50,1.85) circle (1.3pt);
  \fill (-3.90,-1.30) circle (1.3pt);
  \fill (-4.30,-1.85) circle (1.3pt);
  \fill (-3.50,-1.85) circle (1.3pt);
  \fill (-1.30,1.30) circle (1.3pt);
  \fill (-1.70,1.85) circle (1.3pt);
  \fill (-0.90,1.85) circle (1.3pt);
  \fill (-1.30,-1.30) circle (1.3pt);
  \fill (-1.70,-1.85) circle (1.3pt);
  \fill (-0.90,-1.85) circle (1.3pt);
  \fill (1.30,1.30) circle (1.3pt);
  \fill (0.90,1.85) circle (1.3pt);
  \fill (1.70,1.85) circle (1.3pt);
  \fill (1.30,-1.30) circle (1.3pt);
  \fill (0.90,-1.85) circle (1.3pt);
  \fill (1.70,-1.85) circle (1.3pt);
  \fill (3.90,1.30) circle (1.3pt);
  \fill (3.50,1.85) circle (1.3pt);
  \fill (4.30,1.85) circle (1.3pt);
  \fill (3.90,-1.30) circle (1.3pt);
  \fill (3.50,-1.85) circle (1.3pt);
  \fill (4.30,-1.85) circle (1.3pt);
  \node[font=\scriptsize, inner sep=0.5pt, fill=white] at (-3.90,0.00) {$(3,17;5,5)$};
  \node[font=\scriptsize, inner sep=0.5pt, fill=white] at (-1.30,0.00) {$(1,3;1,1)$};
  \node[font=\scriptsize, inner sep=0.5pt, fill=white] at (1.30,0.00) {$(3,1;1,1)$};
  \node[font=\scriptsize, inner sep=0.5pt, fill=white] at (3.90,0.00) {$(17,3;5,5)$};
  \node[font=\tiny, inner sep=0.5pt, fill=white] at (-4.95,0.55) {$(5,29;8,9)$};
  \node[font=\tiny, inner sep=0.5pt, fill=white] at (-4.95,-0.55) {$(5,29;9,8)$};
  \node[font=\scriptsize, inner sep=0.5pt, fill=white] at (-2.60,0.55) {$(1,5;1,2)$};
  \node[font=\scriptsize, inner sep=0.5pt, fill=white] at (-2.60,-0.55) {$(1,5;2,1)$};
  \node[font=\scriptsize, inner sep=0.5pt, fill=white] at (0.00,0.55) {$(1,1;0,1)$};
  \node[font=\scriptsize, inner sep=0.5pt, fill=white] at (0.00,-0.55) {$(1,1;1,0)$};
  \node[font=\scriptsize, inner sep=0.5pt, fill=white] at (2.60,0.55) {$(5,1;1,2)$};
  \node[font=\scriptsize, inner sep=0.5pt, fill=white] at (2.60,-0.55) {$(5,1;2,1)$};
  \node[font=\tiny, inner sep=0.5pt, fill=white] at (4.95,0.55) {$(29,5;8,9)$};
  \node[font=\tiny, inner sep=0.5pt, fill=white] at (4.95,-0.55) {$(29,5;9,8)$};
  \node[font=\tiny, inner sep=0.5pt, fill=white] at (-3.90,-2.45) {$(7,41;13,11)$};
  \node[font=\tiny, inner sep=0.5pt, fill=white] at (-3.90,2.45) {$(7,41;11,13)$};
  \node[font=\tiny, inner sep=0.5pt, fill=white] at (-1.30,-2.45) {$(1,7;3,1)$};
  \node[font=\tiny, inner sep=0.5pt, fill=white] at (-1.30,2.45) {$(1,7;1,3)$};
  \node[font=\tiny, inner sep=0.5pt, fill=white] at (1.30,-2.45) {$(7,1;3,1)$};
  \node[font=\tiny, inner sep=0.5pt, fill=white] at (1.30,2.45) {$(7,1;1,3)$};
  \node[font=\tiny, inner sep=0.5pt, fill=white] at (3.90,-2.45) {$(41,7;13,11)$};
  \node[font=\tiny, inner sep=0.5pt, fill=white] at (3.90,2.45) {$(41,7;11,13)$};
\end{tikzpicture}
\caption{Part of the unitype graph of $\C P^1 \times \C P^1$, with selected faces labeled by their unitypes $(p,q;a,b)$. Each vertex is the set of the three unitypes on the faces around it, and dotted edges continue the picture.}
\label{fig:ex_P1P1}
\end{figure}

For $\C P^1 \times \C P^1$, we write $(p,q;a,b)$ for the unitype whose class has bidegree $(a,b)$, so that $c_1 = 2a+2b$.
Figure~\ref{fig:ex_P1P1} shows part of the unitype graph of $\C P^1 \times \C P^1$, drawn as in \cite[Fig.~10.4]{warkentin}.

The picture is read in the same way as Figure~\ref{fig:ex_F1}, and the main differences are the following.
\begin{itemize}
\item The bounded faces are squares, which form a chain in which consecutive squares are joined by an edge.
\item This chain is bold in the figure, and it contains the chain of canonical transjectives of \S\ref{sec:rank3} (cf.~Figure~\ref{fig:rank3_gamma}, where only the latter is bold).
\item The figure is centered at the edge which separates the faces of $(1,1;1,0)$ and $(1,1;0,1)$, the unitypes of the two rulings through the node of $\calN$ (cf.~Example~\ref{ex:intro_P1P1}).
\item There is a further unitype symmetry $\kappa(p,q;a,b) := (p,q;b,a)$, which exchanges the two factors of $\C P^1 \times \C P^1$.
\end{itemize}

\begin{prop}\label{prop:symmetries_P1P1}
The unitype symmetries of $\C P^1 \times \C P^1$ form the product of the infinite dihedral group generated by $\sigma$ and $S$ and the group of order two generated by $\kappa$.
\end{prop}

\NI In Figure~\ref{fig:ex_P1P1}, $\sigma$ is the reflection which exchanges the two ends of the central edge, $\kappa$ is the reflection in the axis of the chain, and $S$ is the glide reflection which moves each square to the next one on its right and exchanges the two sides of the chain.
We again omit the proof.

\needspace{8\baselineskip}
\section*{Statement on AI usage}\label{sec:ai_statement}
\addcontentsline{toc}{section}{Statement on AI usage}

This project benefited strongly from AI usage, including various commercial model versions of Claude, ChatGPT, and Gemini.
The main questions and basic ideas go back several years (as a natural followup on our previous paper \cite{sesqui}) and mostly predate powerful AI for mathematics.
The gist of the proofs of Theorems~\ref{thm:uni_are_wp} and~\ref{thm:quiver} was already in place by around Spring 2026 and was sketched with some limited assistance from AI.
Subsequently, various AI models (primarily Claude) proved indispensable for helping us better crystallize, understand, and reformulate these results, and also played a major role in drafting the paper itself, although we deliberately asserted strong control over the structure and style of the paper and its proofs, and we carefully checked and revised all of its text.

\printbibliography

\end{document}